\documentclass[
    a4paper,
    11pt,
    DIV=14,
    toc=bibliography,
    headsepline,
    parskip=half-,
    abstract=true,
]{scrartcl}

\usepackage[utf8]{inputenc}
\usepackage[T1]{fontenc}
\usepackage{lmodern}
\usepackage[english]{babel}
\usepackage[centertags]{amsmath}
\usepackage{amsfonts,amsthm,amssymb}
\usepackage{xcolor,url}
\usepackage{enumerate,cite}
\usepackage{etoolbox}
\usepackage{mathtools}
\mathtoolsset{showonlyrefs}
\usepackage{microtype}
\usepackage{graphicx}

\definecolor{citegreen}{rgb}{0,0.6,0}
\definecolor{refred}{rgb}{0.8,0,0}
\usepackage[colorlinks,citecolor=citegreen,linkcolor=refred,urlcolor=black]{hyperref}

\theoremstyle{plain}
\newtheorem{theorem}{Theorem}
\newtheorem{lemma}[theorem]{Lemma}
\newtheorem{corollary}[theorem]{Corollary}
\newtheorem{proposition}[theorem]{Proposition}
\theoremstyle{definition}
\newtheorem{remark}[theorem]{Remark}
\newtheorem{example}[theorem]{Example}
\newtheorem{definition}[theorem]{Definition}
\numberwithin{equation}{section}
\numberwithin{theorem}{section}
\allowdisplaybreaks

\providecommand{\RR}{\mathbb{R}}
\providecommand{\NN}{\mathbb{N}}
\providecommand{\Disc}{\mathbb{D}}
\providecommand{\WW}{W^{2,2}_{\mathrm{conf,loc}}}
\providecommand{\Ncal}{\mathcal{N}}
\providecommand{\Mcal}{\mathcal{M}}
\providecommand{\Hcal}{\mathcal{H}}
\providecommand{\Qcal}{\mathcal{Q}}

\makeatletter
\newcommand{\restrict}{\mathord{\mspace{1mu}\mathpalette\restrict@\relax\mspace{1mu}}}
\newcommand{\restrict@}[2]{\scalebox{1.4}{$\m@th#1\llcorner$}}
\makeatother

\ProvideDocumentCommand{\abs}{s m}{%
    \IfBooleanTF{#1}{\left\vert #2\right\vert}{\vert #2\vert}%
}
\ProvideDocumentCommand{\norm}{s m}{%
    \IfBooleanTF{#1}{\left\Vert #2\right\Vert}{\Vert #2\Vert}%
}

\date{}

\title{Singularities in Mean Curvature Flow of\\ Immersed Surfaces}
\author{Reto Buzano and Huy The Nguyen}

\makeatletter
\AtBeginEnvironment{thebibliography}{%
    \fontsize{10}{11}\selectfont
    \def\@listi{\itemsep=0pt\parsep=1pt\topsep=1pt}%
}
\makeatother

\newcommand{\printaddress}{{%
    \setlength{\parindent}{15pt}
    \footnotesize
    \par\bigskip
    {\scshape Reto Buzano}\newline
    Dipartimento di Matematica,
    Universit\`a degli Studi di Torino,
    Via Carlo Alberto 10,
    10123 Torino, Italy\newline
    \emph{E-mail address:} \texttt{reto.buzano@unito.it}
    \par
    {\scshape Huy The Nguyen}\newline
    School of Mathematical Sciences,
    Queen Mary University of London,
    Mile End Road,
    London E1 4NS, UK\newline
    \emph{E-mail address:} \texttt{h.nguyen@qmul.ac.uk}
    \par
}}
\AtEndDocument{\printaddress}

\begin{document}

\maketitle
\thispagestyle{empty}

\begin{center}
    \itshape Dedicated to the memory of Tom Ilmanen
\end{center}

\begin{abstract}
We investigate the geometry of finite-time singularities of mean curvature flows of immersed surfaces in arbitrary codimension beyond the information captured by tangent flows. Strengthening Ilmanen's convergence theorem on selected time slices, we show that the total curvature lost in the formation of a tangent flow is entirely accounted for by complete minimal surfaces of finite total curvature arising at finer blow-up scales. We establish a local curvature energy identity and its global Gaussian-weighted counterpart, together with a joint genus bound for the tangent shrinker and the bubbles. We prove that curvature concentration can occur only at points of spatial density at least two and classify the bubbles at density-two concentration points: they are catenoids in $\RR^3$ and, up to Euclidean similarities, Lawlor necks or complex parabolas for Lagrangian flows in $\mathbb C^2$. The main ingredients are a new local compactness theory in conformal coordinates and a quantisation of curvature concentration, proved before the bubbling analysis, which rules out curvature loss on the neck regions.
\end{abstract}

\tableofcontents
\section{Introduction and main results}

Mean curvature flow is the negative gradient flow of the area functional. Apart from its interest in pure mathematics, it has wide-ranging applications in areas as diverse as physics, materials science, image processing, or computer-aided design. In modelling problems, for example for droplets, bubbles, cells, or grain boundaries, the mean curvature flow of two-dimensional surfaces is particularly important.

Surfaces in $\RR^n$ evolving by mean curvature flow may develop singularities in finite time, and this always occurs if the initial surface is compact. Understanding the geometry of finite-time singularities is therefore one of the central problems in the study of mean curvature flow. A fundamental approach to this problem is to analyse tangent flows, obtained as limits of parabolic rescalings about a singularity. While tangent flows capture the geometry at the parabolic scale, they need not detect geometric features that develop at finer spatial scales. In particular, even when the limiting parametrisation of a tangent flow is unbranched, total curvature may concentrate at isolated points. The aim of this article is to describe precisely the geometry responsible for this concentration.

In his foundational manuscript, written in 1993--1994 and now available on arXiv \cite{Ilmanen2026}, Ilmanen proved that, under suitable area and genus bounds, central blow-up sequences admit subsequential limits in the sense of Brakke flows and that the resulting tangent flows admit proper branched conformal parametrisations. Away from a locally finite exceptional set, the support of the tangent flow at time $-1$ is the image of a smoothly immersed surface. For closed embedded surfaces in codimension one, Bamler and Kleiner have since shown that all tangent flows have multiplicity one \cite{BamlerKleiner2024}, thereby resolving Ilmanen's multiplicity-one conjecture. Here we consider immersed surfaces in arbitrary codimension, for which tangent flows need not have multiplicity one, even for closed embedded surfaces in codimension at least two; see Appendix~\ref{sec.examples} for a variety of examples.

We develop a bubbling theory that complements Ilmanen's description of tangent flows by accounting for the total curvature lost in the limiting process. First, we obtain strong $\WW$ convergence away from a locally finite concentration set $\Qcal$, in the sense of Definition~\ref{def.convergence} (see Theorem~\ref{thm.main1}). Second, by analysing the geometry at finer spatial scales near each point of $\Qcal$, we extract finitely many complete minimal bubbles whose total curvatures add up precisely to the curvature concentrated at that point (see Theorem~\ref{thm.main2}). Thus, on suitably selected time slices, the tangent shrinker together with these minimal bubbles accounts for the entire local total curvature of the rescaled surfaces.

In order to state our results precisely, let us first fix some notation. We denote by $\imath_t : \Mcal^2 \to \RR^n$ a smooth one-parameter family of proper immersions of an oriented surface without boundary and of finite genus, where $n \geq 3$ and $t \in [0, T)$ for some $0 < T < \infty$. For a disconnected surface, the genus is defined as the sum of the genera of its connected components. We also write $\imath : \Mcal^2 \times [0, T) \to \RR^n$, with $\imath(p, t) = \imath_t(p)$. We assume that the family is proper in space-time, meaning that the map $(p, t) \mapsto (\imath_t(p), t)$ is proper from $\Mcal \times [0, T)$ to $\RR^n \times [0, T)$. We say that $\{M_t = \imath_t(\Mcal)\}_{t \in [0, T)}$ evolves by \emph{mean curvature flow} if
\begin{equation*}
	\frac{\partial}{\partial t}\imath(p, t) = \vec H(p, t), \qquad (p, t) \in \Mcal \times [0, T).
\end{equation*}
Here $\vec H = \operatorname{tr}_g A$ is the \emph{mean curvature vector} along the immersion. In local computations, we often write $x$ for the immersion and express the mean curvature flow equation as
\begin{equation*}
	\frac{\partial x}{\partial t} = \vec H.
\end{equation*}
We equip $\Mcal$ with the evolving induced metric $g(t) = \imath_t^*g_{\RR^n}$, so that $\imath_t : (\Mcal, g(t)) \to (\RR^n, g_{\RR^n})$ is an isometric immersion for every $t \in [0, T)$. We denote by $d \mu_t = d \mu_{g(t)}$ the induced area measure on $\Mcal$. Throughout this article, integrals of geometric quantities along the immersion over subsets of $\RR^n$ are understood as integrals over their preimages under the immersion.

We assume that the initial surface satisfies the quadratic area bound
\begin{equation}\label{eq.area-bound}
	\mu_0(\imath_0^{-1}(B_R(x))) \leq DR^2, \qquad \text{for all } x \in \RR^n, \ R > 0
\end{equation}
for some constant $D < \infty$. As we will see in Section~\ref{sec.preliminaries}, this bound is preserved along the flow, possibly after replacing $D$ with a larger constant depending only on the initial $D$ (which we continue to denote by $D$). Note that if $\Mcal$ is compact, both the quadratic area bound~\eqref{eq.area-bound} and space-time properness are automatically satisfied.

\begin{definition}[Central blow-up sequence]
Let $\{M_t = \imath_t(\Mcal) \}_{t \in [0, T)}$ evolve by mean curvature flow. For $y \in \RR^n$ and $\lambda_k > 0$, define the parabolically rescaled immersions by
\begin{equation}
	\imath_t^{\lambda_k} := \lambda_k^{-1}(\imath_{T + \lambda_k^2t} - y), \qquad -T/\lambda_k^2 \leq t < 0.
\end{equation}
The corresponding rescaled flows are given by
\begin{equation*}
	M_t^{\lambda_k} = \imath_t^{\lambda_k}(\Mcal) =  \lambda_k^{-1}(M_{T + \lambda_k^2t} - y), \qquad -T/\lambda_k^2 \leq t < 0.
\end{equation*}
If $\lambda_k \to 0$, we call this a \emph{central blow-up sequence}. Its induced metric is 
\begin{equation*}
	g^{\lambda_k}(t) = \lambda_k^{-2}g(T + \lambda_k^2t).
\end{equation*}
\end{definition}

\begin{definition}[Self-shrinker]
A mean curvature flow $\{N_t\}_{t < 0}$ is a \emph{self-shrinker} if $N_t = \sqrt{-t}N_{-1}$. For an immersion parametrising $N_{-1}$, the corresponding self-shrinker equation is
\begin{equation*}
	\vec H + \frac{x^\perp}{2} = 0,
\end{equation*}
where $x^\perp$ denotes the normal component of the position vector. For branched conformal immersions, the self-shrinker equation is understood in its conformal coordinate formulation.
\end{definition}

Ilmanen's theorem described above provides a proper branched immersion $\jmath : \Ncal^2 \to \RR^n$ parametrising the tangent self-shrinker with its multiplicity. If the tangent flow is zero, we take $\Ncal = \emptyset$. Our goal is to improve the convergence to this self-shrinker.

Here and in the following, we denote by $\Disc_r = \{z \in \mathbb C : \abs{z} < r\}$ the coordinate disc of radius $r$ and write $\Disc = \Disc_1$ for the unit disc.

\begin{definition}[Extrinsic $\WW$ and intrinsic $L^p_{\mathrm{loc}}$ convergence]\label{def.convergence}
Let $\Omega \subset \RR^n$ be open, let $\imath^k : \Mcal^k \to \Omega$ be a sequence of proper immersions and let $\jmath : \Ncal \to \Omega$ be a proper branched conformal immersion whose branch values are contained in a locally finite set $\Qcal \subset \Omega$. Write $g^k = (\imath^k)^*g_{\RR^n}$ and $g_\Ncal = \jmath^*g_{\RR^n}$. We denote the corresponding second fundamental forms, mean curvature vectors and induced area measures by $A^k$, $\vec H^k$ and $d \mu^k$, and by $A_\Ncal$, $\vec H_\Ncal$ and $d \mu_\Ncal$, respectively. For a branched conformal immersion, the curvature measure is understood as the usual extrinsic curvature density on the regular part, extended by zero across the branch points.
\begin{enumerate}[(i)]
\item \emph{Extrinsic $\WW$ convergence away from $\Qcal$} means strong $W^{2, 2}_{\mathrm{loc}}$ convergence of the immersions in conformal coordinates. More precisely, for every compact set $K \subset \Omega \setminus \Qcal$, there exist finitely many conformal coordinate embeddings $\phi_a^k : \Disc \to \Mcal^k$ and $\phi_a : \Disc \to \Ncal \setminus \jmath^{-1}(\Qcal)$ such that
\begin{equation*}
	\imath^k \circ \phi_a^k \to \jmath \circ \phi_a \qquad\text{strongly in }W^{2, 2}_{\mathrm{loc}}(\Disc; \RR^n).
\end{equation*}
There exists $r \in (0, 1)$ such that the sets $\phi_a^k(\Disc_r)$ cover $(\imath^k)^{-1}(K)$ for all sufficiently large $k$, while the sets $\phi_a(\Disc_r)$ cover $\jmath^{-1}(K)$. The transition maps between the approximating coordinate charts are eventually defined on every compact subset of the corresponding limiting overlaps and converge smoothly there. Moreover, if $L_a, L_b \subset \Disc$ are compact and $\phi_a(L_a) \cap \phi_b(L_b) = \emptyset$, then $\phi_a^k(L_a) \cap \phi_b^k(L_b) = \emptyset$ for all sufficiently large $k$.

\item \emph{Intrinsic $L^p_{\mathrm{loc}}$ convergence away from $\Qcal$} means that there exists an exhaustion of $\Ncal \setminus \jmath^{-1}(\Qcal)$ by relatively compact open sets $U_j$ and, for every $j$ and all sufficiently large $k$, smooth embeddings $\Phi_j^k : U_j \to \Mcal^k$ such that
\begin{equation*}
	\begin{aligned}
		\imath^k \circ \Phi_j^k & \to \jmath &&\text{strongly in }W^{2, 2}_{\mathrm{loc}}(U_j; \RR^n), \\
		(\Phi_j^k)^*g^k & \to g_\Ncal &&\text{in }L^p_{\mathrm{loc}}(U_j) \text{ for all } 1 \leq p < \infty.
	\end{aligned}
\end{equation*}
These embeddings are compatible in the sense that $\Phi_{j + 1}^k \vert_{U_j} = \Phi_j^k$ whenever both maps are defined. Moreover, for every compact set $K \subset \Omega \setminus \Qcal$, there exists $j$ such that $(\imath^k)^{-1}(K) \subset \Phi_j^k(U_j)$ for all sufficiently large $k$.
\end{enumerate}
\end{definition}

Our first main theorem is an improved convergence result away from a concentration set $\Qcal$.

\begin{theorem}[Ilmanen's theorem with improved convergence]\label{thm.main1}
Let $\{M_t = \imath_t(\Mcal)\}_{t \in [0, T)}$ be a mean curvature flow with finite genus satisfying the area bound \eqref{eq.area-bound}. For every central blow-up sequence, there exist a subsequence and times $t_k \to -1$ such that the normalised immersions $\imath^k : \Mcal \to \RR^n$ given by
\begin{equation}\label{eq.normalised}
	\imath^k := \frac{\imath_{t_k}^{\lambda_k}}{\sqrt{-t_k}} = \frac{\imath_{T + \lambda_k^2t_k} - y}{\lambda_k \sqrt{-t_k}}
\end{equation}
converge to a proper branched conformal self-shrinker $\jmath : \Ncal \to \RR^n$ parametrising the tangent flow at time $-1$, including its multiplicity. The convergence is in the following sense: there exists a locally finite set $\Qcal \subset \RR^n$ containing all branch values of $\jmath$ such that the convergence away from $\Qcal$ is extrinsic $\WW$ and intrinsic $L^p_{\mathrm{loc}}$ in the sense of Definition~\ref{def.convergence}. Moreover, for this subsequence, the curvature measures converge locally weakly as Radon measures,
\begin{equation}\label{eq.curvature-convergence}
	\alpha^k := (\imath^k)_*(\abs{A^k}^2\,d \mu^k) \rightharpoonup \alpha := \jmath_*(\abs{A_\Ncal}^2\,d \mu_\Ncal) + \sum_{q \in \Qcal}a_q \delta_q,
\end{equation}
where $a_q = \alpha(\{q\}) \in 4\pi\NN$ for every $q \in \Qcal$.
\end{theorem}

We remark that the choice of $t_k$ is part of the conclusion; the theorem does not assert convergence for the prescribed times $t_k = -1$. While Theorem~\ref{thm.main1} identifies the curvature lost in the limit through the atomic masses $a_q$, it does not yet describe the geometry responsible for this loss of curvature. Our second main result shows that, upon rescaling at suitable centres and scales near each concentration point, one obtains complete minimal surfaces whose total curvatures account precisely for the corresponding atomic mass.

\begin{theorem}[Bubbling analysis and energy identity]\label{thm.main2}
On a further subsequence of the sequence in Theorem~\ref{thm.main1}, the following holds simultaneously at every $q \in \Qcal$.
\begin{enumerate}[(i)]
\item There are finitely many nonflat complete proper branched conformal minimal immersions
\begin{equation}
	G_{q, \ell} : \Sigma_{q, \ell} \to \RR^n, \qquad 1 \leq \ell \leq N_q,
\end{equation}
with finite total curvature. We call them bubbles. Each bubble is obtained as a connected component of the limit of a sequence of rescaled immersions $(\imath^k - x^k)/r^k$, where $x^k \to q$ and $r^k > 0$ with $r^k \to 0$. The convergence is extrinsic $\WW$ away from finitely many concentration points, across which the limiting minimal immersions extend as branched conformal immersions. Each nonflat connected component of the parametrising surface is counted as a separate bubble, and equivalent rescaling sequences are counted only once.
		
\item For a minimal immersion $G : \Sigma \to \RR^n$, write $E(G) = \int_\Sigma \abs{A_G}^2\,d \mu_G$. Then we have the energy quantisation $E(G_{q, \ell}) \in 4 \pi \NN$ for all $q \in \Qcal$ and all $1 \leq \ell \leq N_q$. If $n = 3$, we actually have $E(G_{q, \ell}) \in 8 \pi \NN$. 
	
\item For every $q \in \Qcal$, the curvature concentration in \eqref{eq.curvature-convergence} satisfies
\begin{equation}
	a_q = \sum_{\ell = 1}^{N_q} E(G_{q, \ell}).
\end{equation}
\end{enumerate}
\end{theorem}

The energy identity in Theorem~\ref{thm.main2} shows that there is no additional curvature defect between the scales of the tangent shrinker and the minimal bubbles. In this sense, the bubbling analysis gives a complete description of the concentration of total curvature along the selected time slices. Note that the curvature measure limit $\alpha$ is fixed by Theorem~\ref{thm.main1}, that is, before the bubble extraction. Its atomic masses $a_q = \alpha(\{q\})$ are therefore unchanged by later subsequences, although the individual bubbles may depend on those choices. 

In the proof, we initially define the concentration set by
\begin{equation}\label{eq.concentration-set}
	\Qcal := \{q \in \RR^n : \alpha(\{q\}) \geq \varepsilon_{\mathrm c}/2\},
\end{equation}
where $\varepsilon_{\mathrm c}$ is the smallness constant in the local compactness theorem (Theorem~\ref{thm.compactness}) below. The local compactness argument shows that $\Qcal$ is precisely the set of atoms of $\alpha$, while the subsequent quantisation result shows that every such atom has mass at least $4 \pi$. In particular, the definition of $\Qcal$ is independent of the choice of a sufficiently small $\varepsilon_{\mathrm c}$.

The two main theorems have a variety of corollaries. The first provides quantitative bounds on the concentration set, cf.~Ilmanen \cite[Section~4]{Ilmanen2026}.

\begin{corollary}[Quantitative bounds on the concentration set]\label{cor.concentration}
Let $\alpha$ be a weak limit of the curvature measures as in \eqref{eq.curvature-convergence}. Then the locally finite concentration set $\Qcal$ equals $\{q \in \RR^n : \alpha(\{q\}) > 0\}$. Moreover, for every compact $K \subset \RR^n$,
\begin{equation}\label{eq.atom-count}
	\#(\Qcal \cap K) \leq \frac{\alpha(K)}{4 \pi}.
\end{equation}
If $n = 3$, the denominator improves to $8 \pi$. Moreover, for any $R > 0$, we have
\begin{equation}\label{eq.atom-growth}
	\#(\Qcal \cap B_R(0)) \leq C(n, D) \bigl(R^2 + 1 + g(\Mcal)\bigr).
\end{equation}
\end{corollary}

For the tangent shrinker $\jmath : \Ncal \to \RR^n$ and a minimal bubble $G : \Sigma \to \RR^n$, we define the spatial density and the density at infinity, respectively, by
\begin{equation*}
	\vartheta(q) := \lim_{\varrho \searrow 0}\frac{\mu_\Ncal(\jmath^{-1}(B_\varrho(q)))}{\pi \varrho^2}, \qquad
	\vartheta_\infty(G) := \lim_{R \nearrow \infty}\frac{\mu_G(G^{-1}(B_R(0)))}{\pi R^2}.
\end{equation*}
Both limits exist and are finite by the monotonicity formula for varifolds and the quadratic area bounds. By classical area monotonicity and end theory for minimal surfaces, we obtain the following geometric consequence.

\begin{corollary}[Density comparison and catenoidal bubbles]\label{cor.density}
For the selected subsequence of Theorem~\ref{thm.main2}, every bubble at $q \in \Qcal$ satisfies
\begin{equation}\label{eq.density-bubble}
	2 \leq \vartheta_\infty(G_{q,\ell}) \leq \vartheta(q).
\end{equation}
More generally, the sum of the densities at infinity of all limiting components of a secondary rescaling at $q$, including the flat ones, is bounded above by $\vartheta(q)$. Consequently, $\Qcal \subset \{q : \vartheta(q) \geq 2\}$. In particular, if the tangent shrinker is smooth, embedded and of multiplicity one, then $\Qcal = \emptyset$ and the strong convergence holds on every compact subset of $\RR^n$.

Furthermore, if $\vartheta(q) = 2$, every selected rescaling at $q$ yields precisely one limiting component, which is an unbranched proper embedding with density two at infinity, and the selected rescalings are pairwise separate. If additionally $n = 3$, every bubble at $q$ is, up to a Euclidean similarity, a catenoid, and hence
\begin{equation}\label{eq.catenoid-mass}
	a_q = 8\pi N_q.
\end{equation}
\end{corollary}

In particular, curvature concentration can occur only at points where the spatial density of the tangent shrinker is at least two. The converse, however, is false: as the examples in Appendix~\ref{sec.examples} illustrate, even arbitrarily high multiplicity of the tangent flow need not lead to the existence of any curvature concentration points.

For Lagrangian mean curvature flow in $\mathbb C^2$, the classification of special Lagrangian surfaces by Lambert--Lotay--Schulze \cite[Theorem~6.8]{LambertLotaySchulze2021} gives a further description of the bubbles at density-two concentration points.

\begin{corollary}[Lagrangian bubbles at density-two concentration points]\label{cor.lagrangian}
Assume the hypotheses of Theorem~\ref{thm.main2}, with $n = 4$, and identify $\RR^4$ with $\mathbb{C}^2$ equipped with its standard Euclidean metric and symplectic form $\omega_0$. Suppose that every immersion $\imath_t$ is Lagrangian, that is, $\imath_t^*\omega_0 = 0$ for all $t \in [0, T)$. Let $q \in \Qcal$ satisfy $\vartheta(q) = 2$. Then every bubble at $q$ is a complete properly embedded special Lagrangian surface of genus zero. Up to a Euclidean similarity, its image is either
\begin{enumerate}[(i)]
\item a Lawlor neck, with two ends and total curvature $8\pi$; or
\item the complex parabola
\begin{equation*}
	\mathcal P = \{(z, z^2) : z \in \mathbb{C}\} \subset \mathbb{C}^2, 
\end{equation*}
with one end and total curvature $4\pi$.
\end{enumerate}
Here Euclidean similarities may contain arbitrary orthogonal transformations; they need not preserve $\omega_0$. If $N_1(q)$ and $N_2(q)$ denote the numbers of bubbles of the two respective types, then
\begin{equation}\label{eq.lagrangian-mass}
	N_q = N_1(q) + N_2(q), \qquad a_q = 8\pi N_1(q) + 4\pi N_2(q).
\end{equation}
\end{corollary}

Under the orthogonal map $\Psi(x_1 + iy_1, x_2 + iy_2) = (x_1 + ix_2,\, y_1 - iy_2)$, the complex parabola $\mathcal P$ is the image of the special Lagrangian gradient graph $\{x + i\nabla h(x) : x \in \RR^2\}$ with $h(x) = \tfrac13\operatorname{Re}(x_1 + ix_2)^3$, and $\{w_1w_2 = 1\}$ is the image of the Lagrangian catenoid $\{x + ix/\abs{x}^2 : x \in \RR^2\setminus\{0\}\}$, the Lawlor neck asymptotic to $\RR^2 \cup i\RR^2$. Example~\ref{ex.lagrangian} shows that bubbling actually occurs.

Finally, we establish a global Gaussian-weighted version of the energy identity and a genus inequality that bounds the number of bubbles of positive genus.

\begin{corollary}[Gaussian-weighted curvature identity and genus inequality]\label{cor.genus}
Set $w(x) = e^{-\abs{x}^2/4}$. For the subsequence in Theorem~\ref{thm.main2}, and for sufficiently large $k$, all integrals and the series below are finite, and
\begin{equation}\label{eq.gaussian}
	\lim_{k \to \infty} \int_{\Mcal} w(\imath^k) \abs{A^k}^2 d \mu^k = \int_{\Ncal} w(\jmath) \abs{A_\Ncal}^2 d \mu_\Ncal + \sum_{q \in \Qcal} w(q) \sum_{\ell = 1}^{N_q} E(G_{q, \ell}).
\end{equation}
In particular, the weighted bubble sum is finite even when $\Qcal$ is infinite.

Moreover, the total genera satisfy
\begin{equation}\label{eq.genus}
	g(\Mcal) \geq g(\Ncal) + \sum_{q \in \Qcal} \sum_{\ell = 1}^{N_q} g(\Sigma_{q, \ell}).
\end{equation}
In particular, the number of bubbles of positive genus is at most $g(\Mcal) - g(\Ncal)$.
\end{corollary}

The main analytic ingredient in the proofs of both our convergence and bubbling theorems is the following local compactness result for immersions with locally small total curvature that approximately satisfy either the minimal surface equation or the self-shrinker equation. Since this result is independent of mean curvature flow and might therefore also be useful elsewhere, we state it here in its general form.

\begin{theorem}[Local compactness theorem]\label{thm.compactness}
There is $\varepsilon_{\mathrm c} = \varepsilon_{\mathrm c}(n) > 0$ with the following property. Let $\Omega \subset \RR^n$ be open and let $\imath^k:\Mcal^k \to \Omega$ be proper smooth immersions of oriented surfaces without boundary, with uniformly bounded area on the preimages of compact subsets of $\Omega$. Assume that for every $x \in \Omega$ there exists $s > 0$ with $\overline{B_{2s}(x)} \subset \Omega$ such that
\begin{equation*}
	\int_{(\imath^k)^{-1}(B_{2s}(x))}\abs{A^k}^2\,d\mu^k
	\leq \varepsilon_{\mathrm c}
\end{equation*}
for all sufficiently large $k$. Assume furthermore that either
\begin{equation*}
	\int_{(\imath^k)^{-1}(K)}\abs{\vec H^k}^2\,d\mu^k \to 0
\end{equation*}
or
\begin{equation*}
	\int_{(\imath^k)^{-1}(K)}
	\abs*{\vec H^k + \frac{(\imath^k)^\perp}{2}}^2\,d\mu^k \to 0
\end{equation*}
for every compact subset $K \subset \Omega$.

Then, after passing to a subsequence, the immersions $\imath^k$ converge in the sense of Definition~\ref{def.convergence}, with $\Qcal = \emptyset$, to a proper smooth conformal immersion $\jmath:\Ncal \to \Omega$ satisfying the minimal surface equation or the self-shrinker equation, respectively. The limiting parametrising surface $\Ncal$ may be empty.
\end{theorem}

\textbf{Ideas of the proofs and relation to previous results.}
The two main technical parts of this article are the local compactness theory developed in Section~\ref{sec.compactness} and the bubbling analysis and energy identity in Section~\ref{sec.main2}. In preparation for these, we recall in Section~\ref{sec.preliminaries} some basic facts about Brakke flows, Huisken's monotonicity formula and the construction of tangent flows. We also collect other important facts that underlie our analysis, such as a weighted form of Ilmanen's Gauss--Bonnet estimate and a consequence of Simon's annular graphical decomposition.

The proof of our local compactness theorem (Theorem~\ref{thm.compactness}) makes use of conformal coordinates. Related compactness results in the setting of the Willmore functional have been established by Kuwert--Sch\"atzle \cite{Kuwert2012}, Kuwert--Li \cite{Kuwert2010} and Rivi\`ere \cite{Riviere2014}. Our conformal radius argument is inspired by Sun--Zhou \cite{SunZhou2021}, but we prove the required estimate independently in Proposition~\ref{prop.conformal-radius}, including a bound for the conformal factor and without an area hypothesis. The main analytic ingredient is the classical conformal factor estimate of M\"uller--\v{S}ver\'ak \cite{Muller1995}, for which we give a direct elementary proof in Appendix~\ref{app.conformal-factor} that is sufficient for our application. In particular, our proof does not need the Hardy space estimates or the lifting of the projective Gauss map used in their work. We exploit the approximate minimal surface or self-shrinker equation to obtain strong  $W^{2, 2}_{\mathrm{loc}}$ convergence. An important feature of our construction is that we work with conformal coordinate discs chosen using ambient balls and study the convergence of their transition maps. This allows us to construct the limiting parametrising surface and to account for the full multiplicity of the varifold limit.

With this local compactness theory at hand, we prove Theorem~\ref{thm.main1} in Section~\ref{sec.main1}. The selection of time slices and the corresponding curvature estimates follow Ilmanen's work \cite[Theorem~3, Lemma~6 and strengthened Theorem~1]{Ilmanen2026}. It then remains to extend the limiting parametrisation across the concentration points to complete the proof of our improved convergence theorem. Ilmanen also announced a total curvature quantisation result in multiples of $4 \pi$ at concentration points. We establish this quantisation independently of the bubbling analysis.

The second main part of our analysis, developed in Section~\ref{sec.main2}, is devoted to the extraction of complete minimal bubbles and the proof of the energy identity. Whereas Chen--Li \cite{ChenLi2014} establish bubble-tree compactness and an area identity for branched conformal immersions of closed surfaces, our energy identity expresses the entire local defect in $\int |A|^2\,d\mu$ as a sum of the total curvatures of complete minimal bubbles. A key feature of our approach is that we establish the quantisation of curvature concentration independently of the bubbling analysis. This provides a particularly direct mechanism for ruling out curvature loss on connecting annuli: if curvature were lost in such a region, despite the curvature on each dyadic subannulus being small, one could find an intermediate rescaling at which the limiting curvature measure consists of a single atom of non-quantised mass, a contradiction. In particular, our argument does not require any control of the topology of the preimages of the connecting annuli under the immersions, which is especially useful in the immersed and higher-codimensional setting. 

A related energy identity for sequences of conformal immersions was previously established by Baker and the second author in the unpublished manuscript \cite{BakerNguyenEnergy}. Here we give a self-contained proof of the energy identity in the setting of mean curvature flow. Related descriptions of finer singularity scales have been obtained for Lagrangian mean curvature flow. For zero-Maslov, rational Lagrangian surfaces in a Calabi--Yau surface, Lotay--Schulze--Sz\'ekelyhidi \cite{LotaySchulzeSzekelyhidi2022} establish tangent-flow uniqueness and a Lawlor-neck description when a tangent flow consists of two transverse multiplicity-one planes. Li--Sz\'ekelyhidi \cite{LiSzekelyhidi2024} construct nontrivial special Lagrangian currents as Type~II blow-up limits in arbitrary dimension, under additional hypotheses on the flow and its tangent cone, and obtain Lawlor necks in the transverse two-plane case. Our results apply to general immersed surfaces in arbitrary codimension and establish an exact local identity accounting for all curvature lost on selected time slices through complete minimal bubbles.

Bubbling analysis, energy identities and curvature quantisation also play a central role in the work of the first author and Sharp \cite{BuzanoSharp2018} on closed embedded minimal hypersurfaces of dimension at most six with bounded area and index. In the case of surfaces, the first author, together with Ambrozio, Carlotto and Sharp, also establish a weighted genus inequality \cite[Theorem~4]{ABCS2022} closely related to \eqref{eq.genus}. Their proof uses an identity for the Euler characteristic and an estimate relating the multiplicity to the ends of the bubbles. In contrast, our genus inequality follows by embedding suitable compact subsets of the limiting surface and the bubbles disjointly into the original parametrising surface.

In the setting of oriented gradient Ricci shrinkers with bounds on the entropy and local curvature energy, the first author and Yudowitz establish a local energy identity, where the bubbles are Ricci-flat and asymptotically locally Euclidean \cite[Theorem~1.2]{BuzanoYudowitz2023}. In their work, an improved Kato inequality is used to control the curvature on the connecting annuli. Here, instead, we use the quantisation of curvature concentration, established independently of the bubbling analysis, to rule out curvature loss on the connecting annuli (see Lemma~\ref{lem.no-neck}).

The geometric consequences of our main theorems are established in Section~\ref{sec.cor}. In particular, we compare the area growth of the minimal bubbles with the spatial density of the tangent shrinker at the corresponding concentration points, classify the nonflat bubbles at points of density two in $\RR^3$ and for Lagrangian flows in $\mathbb C^2$, and establish the global Gaussian-weighted curvature identity as well as a joint genus bound for the limiting surface and the bubbles.

Finally, Appendix~\ref{sec.examples} collects examples of central blow-ups with higher multiplicity in the immersed or high-codimension setting, as well as an explicit Lagrangian mean curvature flow exhibiting bubbling, while Appendix~\ref{app.conformal-factor} contains the elementary proof of the conformal factor estimate used in Section~\ref{sec.compactness}.

\textbf{AI Disclosure.}
The work on this paper originated as one of the research objectives of the authors' joint EPSRC grant ``Advances in Mean Curvature Flow: Theory and Applications'' (EP/S012907/1). All the principal results, mathematical ideas and methods of proof have been developed by the authors over the intervening years. During the final stages of preparing the manuscript, publicly available LLMs were used to assist with literature searches, proof checking and improving the exposition. More specifically, they assisted in identifying some of the examples in Appendix~\ref{sec.examples} and in drafting the streamlined proof presented in Appendix~\ref{app.conformal-factor}. The authors have carefully checked the resulting material and take full responsibility for the content of the paper.

\textbf{Acknowledgements.} 
The authors were supported by the EPSRC grant EP/S012907/1; the second author was additionally supported by the EPSRC grant EP/Y017862/1. We dedicate this article to the memory of Tom Ilmanen, whose pioneering work on singularities in mean curvature flow laid the foundations for the present paper.

\section{Preliminaries}\label{sec.preliminaries}

In this section, we mainly follow Ilmanen's work \cite{Ilmanen2026}, recalling some key facts about Brakke flows, tangent flows and a weighted Gauss--Bonnet estimate that we use. Our approach replaces the graphical regularity step in Ilmanen's argument by elliptic regularity in conformal coordinates, avoiding the need for Allard's regularity theorem and the individual sheet estimates used in his proof. We retain the annular estimate needed for curvature quantisation.

We write $B_r(x)$ for open Euclidean balls of radius $r$ around $x$ and $B_r = B_r(0)$. For an immersion $\imath : \Mcal^2 \to \RR^n$, we use the induced metric $g = \imath^*g_{\RR^n}$, area measure $\mu$, second fundamental form $A$ and mean curvature vector $\vec H =\operatorname{tr}_g A$. The norm $\abs{A}$ is always taken with respect to the induced metric. Ambient functions in domain integrals are evaluated at $\imath(p)$. For an ambient function $\phi$, $D \phi$ denotes its Euclidean derivative, and $\nabla_\Mcal$ denotes the gradient for the induced metric. Superscripts $\top$ and $\perp$ denote projection onto the tangent and normal spaces along the immersion, respectively.

\subsection{Brakke flows and tangent flows}

\begin{definition}[Rectifiable Radon measures]
A \emph{locally rectifiable Radon measure} on $\RR^n$ is a measure of the form $\nu = \vartheta \Hcal^2 \restrict E$, where $E$ is a countably $2$-rectifiable set and $\vartheta$ is positive and locally integrable with respect to $\Hcal^2 \restrict E$. It is called \emph{integer rectifiable} if $\vartheta$ is integer-valued $\Hcal^2 \restrict E$-almost everywhere. Recall that countable $2$-rectifiability of $E$ means that, up to an $\Hcal^2$-null set, $E$ is covered by countably many Lipschitz images of subsets of $\RR^2$. At $\nu$-almost every point $x$, there is an \emph{approximate tangent plane $P_x$} such that
\begin{equation*}
	\lambda^{-2}(T_{x, \lambda})_*\nu \rightharpoonup \vartheta(x)\Hcal^2 \restrict P_x,
	\qquad T_{x, \lambda}(z) = \frac{z - x}{\lambda},
\end{equation*}
as $\lambda \searrow 0$, locally as Radon measures. Note that, for every Borel set $E' \subset \RR^n$,
\begin{equation*}
	\bigl(\lambda^{-2}(T_{x, \lambda})_*\nu \bigr)(E') = \lambda^{-2}\nu(x + \lambda E').
\end{equation*}
We denote by $S(x)$ the orthogonal projection onto the approximate tangent plane $P_x$ and by $S^\perp(x) =\operatorname{Id}-S(x)$ the corresponding normal projection. 
\end{definition}

\begin{definition}[Rectifiable varifolds]
Let $\nu$ be a locally rectifiable Radon measure as defined above. The \emph{rectifiable $2$-varifold} associated with $\nu$ is the measure $V$ on $\RR^n \times G(2, n)$ given by
\begin{equation*}
	\int_{\RR^n \times G(2, n)} f(x, P)\,dV(x, P) = \int_{\RR^n} f(x, P_x)\,d \nu(x)
\end{equation*}
for $f \in C_c(\RR^n \times G(2, n))$, where $G(2, n)$ denotes the Grassmannian of unoriented two-dimensional linear subspaces of $\RR^n$. Its \emph{weight measure} is $\norm{V} = \nu$. $V$ is an \emph{integral varifold} when $\nu$ is integer rectifiable. For $X \in C_c^1(\RR^n; \RR^n)$, its first variation is
\begin{equation}\label{eq.first-variation}
	\delta V(X) = \int_{\RR^n} \operatorname{div}_{S(x)}X(x)\,d \nu(x) = -\int_{\RR^n} \vec H \cdot X\,d \nu,
\end{equation}
where $\operatorname{div}_{S(x)}X =\operatorname{tr}(S(x)DX)$. The second equality defines the \emph{generalised mean curvature vector $\vec H$} whenever $\delta V$ is a vector-valued Radon measure absolutely continuous with respect to $\nu$. For integral varifolds with locally bounded first variation, the generalised mean curvature is perpendicular to the approximate tangent plane at $\nu$-almost every point \cite{Brakke1978}.
\end{definition}

If $\delta V$ is absolutely continuous with respect to $\nu$, then by Cauchy--Schwarz we have
\begin{equation*}
	\norm{\delta V}(K) = \int_K \abs{\vec H}\,d \nu
	\leq \nu(K)^{1/2}\left(\int_K \abs{\vec H}^2\,d \nu \right)^{1/2}
\end{equation*}
for every compact set $K \subset \RR^n$. Thus, uniform local area and $L^2$ mean curvature bounds imply uniform local bounds on the first variation. Allard's compactness theorem \cite{Allard1972} states that a sequence of integral varifolds with uniformly locally bounded weights and first variations has a subsequence converging to an integral varifold. Varifold convergence means local weak convergence as measures on $\RR^n \times G(2, n)$. These are standard concepts and results in geometric measure theory. For further details, we refer to Chapters~3, 4 and~8 of \cite{Simon1983}.

\begin{definition}[Brakke flow]
We use the integrated formulation in \cite[Section~2]{Ilmanen2026}. An \emph{integral Brakke flow} on an interval $I$ is a measurable family of Radon measures $\{\nu_t\}_{t \in I}$ with $\sup_{t \in J}\nu_t(K) < \infty$ for every compact set $K \subset \RR^n$ and every compact subinterval $J \subset I$, satisfying the integer rectifiability condition for almost every $t$ as well as the following inequality for every nonnegative $\phi \in C_c^2(\RR^n)$ and every $t_1 \leq t_2$ in $I$:
\begin{equation}\label{eq.Brakke-ineq}
	\int_{\RR^n} \phi\,d \nu_{t_2} - \int_{\RR^n} \phi\,d \nu_{t_1} 
	\leq \int_{t_1}^{t_2}\int_{\RR^n} \bigl(-\phi \abs{\vec H}^2 + D \phi \cdot \vec H \bigr)\,d \nu_t\,dt.
\end{equation}
Here measurability means that $t \mapsto \int \psi\,d \nu_t$ is measurable for every $\psi \in C_c(\RR^n)$. At a given time, the inner integral is set to $-\infty$ if $\nu_t$ is not rectifiable on $\{\phi > 0\}$, if the first variation of its associated varifold is not a locally bounded measure absolutely continuous with respect to $\nu_t$ on $\{\phi > 0\}$, or if $\int \phi \abs{\vec H}^2\,d \nu_t = \infty$. For nonnegative test functions that depend smoothly on time and have compact spatial support on $[t_1, t_2]$, the corresponding inequality has $\phi(\cdot, t_i)$ at the endpoints on the left-hand side and the additional integrand $\partial_t \phi$ on the right-hand side.
\end{definition}

For a smooth flow, write $\nu_t = (\imath_t)_*\mu_t$ for its ambient area measure; thus $\nu_t(E') = \mu_t(\imath_t^{-1}(E'))$ for every Borel set $E' \subset \RR^n$. The smooth area evolution formula, together with space-time properness, gives \eqref{eq.Brakke-ineq} with equality for these ambient measures.

For $(y, s) \in \RR^n \times \RR$ and $t < s$, define Huisken's two-dimensional backwards heat kernel
\begin{equation*}
	\varrho_{y, s}(x, t) = \frac{1}{4 \pi(s - t)}\exp \left(-\frac{\abs{x - y}^2}{4(s - t)}\right).
\end{equation*}

\begin{theorem}[Huisken's Monotonicity Formula]\label{thm.Huisken-mono}
Let $\imath_t : \Mcal \to \RR^n$, $0 \leq t < T < \infty$, be a smooth mean curvature flow without boundary, proper in space-time as defined in the introduction, and suppose that $\nu_0(B_r(x)) \leq Dr^2$ for some $D < \infty$ and every $x \in \RR^n$, $r > 0$. Then for $0 \leq t_1 \leq t_2 < \min\{s, T\}$, we have
\begin{equation}\label{eq.Huisken-mono}
	\begin{aligned}
		&\int_{\Mcal}\varrho_{y, s}(\imath_{t_2}, t_2)\,d \mu_{t_2} - \int_{\Mcal}\varrho_{y, s}(\imath_{t_1}, t_1)\,d \mu_{t_1}\\
		&\qquad \leq -\int_{t_1}^{t_2}\int_{\Mcal}\varrho_{y, s}(\imath_t, t)
		\abs*{ \vec H + \frac{(\imath_t - y)^\perp}{2(s - t)} }^2\,d \mu_t\,dt.
	\end{aligned}
\end{equation}
\end{theorem}

\begin{proof}
For smooth flows of closed hypersurfaces, the monotonicity formula was established by Huisken \cite[Theorem~3.1]{Huisken1990}.
Ilmanen extended it to Brakke flows in arbitrary codimension \cite[Lemma~7]{Ilmanen2026}, allowing in particular for noncompact surfaces under the assumed quadratic area bound at the initial time. Since the ambient area measures $\nu_t$ of our smooth flow define an integral Brakke flow, \eqref{eq.Huisken-mono} follows by expressing Ilmanen's formula on the parametrising surface.
\end{proof}

The quadratic area bound now propagates at all radii with a universal change in its constant. By the fundamental theorem of calculus, Tonelli's theorem and the initial area bound, we obtain
\begin{equation*}
\begin{aligned}
	\int_{\RR^n}\varrho_{x, t + r^2}(z, 0)\,d \nu_0(z)
	& = \frac{1}{4 \pi(t + r^2)}\int_{\RR^n}\int_{\abs{z - x}}^\infty \frac{u}{2(t + r^2)}e^{-u^2/(4(t + r^2))}\,du\,d \nu_0(z)\\
	& = \frac{1}{8 \pi(t + r^2)^2}\int_0^\infty u e^{-u^2/(4(t + r^2))}\nu_0(B_u(x))\,du\\
	& \leq \frac{D}{8 \pi(t + r^2)^2}\int_0^\infty u^3e^{-u^2/(4(t + r^2))}\,du = \frac{D}{\pi}.
\end{aligned}
\end{equation*}
Monotonicity and $\varrho_{x, t + r^2}(z, t) \geq (4 \pi r^2)^{-1}e^{-1/4}$ for $\abs{z - x} \leq r$ therefore imply
\begin{equation*}
	\nu_t(B_r(x)) \leq 4e^{1/4}Dr^2, \qquad \text{for all } 0 \leq t < T, \ x \in \RR^n, \ r > 0.
\end{equation*}
We absorb this universal factor into $D$ from now on.

For $\lambda > 0$ and a Borel set $E' \subset \RR^n$, define the parabolically rescaled measures about $(y, T)$ by
\begin{equation}\label{eq.rescaled-measure}
	\nu_t^{(y, T), \lambda}(E') = \lambda^{-2}\nu_{T + \lambda^2t}(y + \lambda E'),
	\qquad -T/\lambda^2 \leq t < 0.
\end{equation}

The following result is a consequence of Brakke's compactness theorem \cite{Brakke1978} and Huisken's monotonicity formula.

\begin{lemma}[Tangent flows]\label{lem.tangent-flow}
For the smooth flow in Theorem~\ref{thm.Huisken-mono}, fix $y \in \RR^n$ and a central blow-up sequence with $\lambda_k \to 0$. After passing to a subsequence, the rescaled flows converge to an integral Brakke flow $\{\nu_t^\infty\}_{t < 0}$, called a tangent flow at $(y, T)$, in the sense that
\begin{equation*}
	\nu_t^{(y, T), \lambda_k} \rightharpoonup \nu_t^\infty
\end{equation*}
locally as Radon measures for every fixed $t < 0$. The tangent flow is self-similarly shrinking, that is,
\begin{equation*}
	\nu_t^\infty(E') = a^{-2}\nu_{a^2t}^\infty(aE')\qquad \text{for all $a > 0$ and $t < 0$}
\end{equation*}
for every Borel set $E' \subset \RR^n$. The measure $\nu_{-1}^\infty$ is integer rectifiable and the first variation of its associated varifold is absolutely continuous with respect to $\nu_{-1}^\infty$. Its generalised mean curvature satisfies the self-shrinker equation
\begin{equation*}
	\vec H + \frac{S_{-1}^\perp(x)x}{2} = 0
\end{equation*}
at $\nu_{-1}^\infty$-almost every point $x$.
\end{lemma}

\begin{proof}
Apply \cite[Lemma~8]{Ilmanen2026}, using the propagated area bound proved above. Self-similarity transfers integrality, the first variation statement and the shrinker equation from almost every negative time to time $-1$. 
\end{proof}

\subsection{Weighted Gauss--Bonnet estimate}

Huisken's monotonicity formula allows us to obtain bounds for the integral of the squared mean curvature on suitably chosen time slices, whereas our compactness and bubbling arguments require bounds on the total curvature $\int_\Mcal \abs{A}^2\,d \mu$. To relate these quantities, we use a weighted form of Ilmanen's localised Gauss--Bonnet argument \cite[Theorem~3 and Section~1]{Ilmanen2026}, working on the parametrising surface.

Let $\imath : \Mcal \to \RR^n$ be a smooth immersion of an oriented surface transverse to a smooth hypersurface $N \subset \RR^n$, and let $\gamma$ be a connected component of $\imath^{-1}(N)$. Along $\imath \vert_\gamma$, let $\tau$ be a unit tangent, $\mathbf n$ a unit conormal in the surface and $e_1$ a unit normal to $N$. Choose a two-plane $P \subset \tau^\perp$ containing $\mathbf n$ and $e_1$; if they are parallel, any such plane will do. We also use $P$ and $P^\perp$ for the orthogonal projections onto this plane and its orthogonal complement. Define the transverse angle $\theta \in (0, \pi/2]$ by $\sin \theta = \abs{\mathbf n \cdot e_1}$.

\begin{lemma}[Ilmanen's projection identity]
Let $\vec k = D_\tau \tau$ be the ambient curvature vector of $\imath \vert_\gamma$. Denote the second fundamental forms of the surface and hypersurface by $A = A_\Mcal$ and $A_N$. Then
\begin{equation*}
	\sin^2 \theta \abs{P \vec k}^2 + \abs{P^\perp \vec k}^2
	= \abs{A(\tau, \tau) - A_N(\tau, \tau)}^2.
\end{equation*}
\end{lemma}
\begin{proof}
This is \cite[Lemma~5]{Ilmanen2026}, written with the geometric quantities taken along the immersion.
\end{proof}

For $N = \partial B_r$, one has $\abs{A_N(\tau, \tau)} = 1/r$, so
\begin{equation}\label{eq.boundary-curvature}
	\abs{\vec k} \leq \frac{\abs{A(\tau, \tau)} + 1/r}{\abs{\sin \theta}}.
\end{equation}

For a compact oriented subsurface $\Omega \subset \Mcal$ with smooth boundary, write $c(\Omega)$ for its number of components, $g(\Omega)$ for its total genus, $h(\Omega)$ for its number of boundary components and $\chi(\Omega)$ for its Euler characteristic. Then $\chi(\Omega) = 2c(\Omega) - 2g(\Omega) - h(\Omega)$. For a possibly noncompact oriented surface, total genus is the supremum of the genera of its compact subsurfaces. With $k_g = \langle \vec k, \mathbf n_{\mathrm{in}}\rangle$, where $\mathbf n_{\mathrm{in}}$ is the inward unit conormal, the Gauss equation and Gauss--Bonnet give
\begin{equation}\label{eq.GB-boundary}
\begin{aligned}
	\int_\Omega \abs{A}^2\,d \mu
	& = \int_\Omega \abs{\vec H}^2\,d \mu - 4 \pi \chi(\Omega) + 2 \int_{\partial \Omega}k_g\,ds\\
	& = \int_\Omega \abs{\vec H}^2\,d \mu - 8 \pi c(\Omega) + 8 \pi g(\Omega) + 4 \pi h(\Omega) 
	+ 2 \int_{\partial \Omega}k_g\,ds.
\end{aligned}
\end{equation}
Here $ds$ is induced arclength; the geodesic curvature of the boundary of a planar disc integrates to $2 \pi$. All topological quantities are computed on the parametrising surface, independently of ambient self-intersections.

\begin{lemma}[Weighted Gauss--Bonnet estimate]\label{lem.weighted-GB}
Let $U \subset \RR^n$ be open and let $\imath : \Mcal \to U$ be a proper smooth immersion of an oriented surface without boundary and with total genus at most $g_* < \infty$. Let $\phi \in C_c^\infty(\RR^n)$ be nonnegative and radial about the origin, with $\operatorname{supp}\phi \Subset U$. Then, for $0 < \varepsilon < 1$,
\begin{equation}\label{eq.weighted-GB}
\begin{aligned}
	(1 - \varepsilon)\int_\Mcal \phi(\imath)\abs{A}^2\,d \mu
	& \leq \int_\Mcal \phi(\imath)\abs{\vec H}^2\,d \mu + 8 \pi g_*\norm{\phi}_\infty\\
	& \quad+4 \int_\Mcal \frac{\abs{D \phi(\imath)}}{\abs{\imath}}\,d \mu
	+ \frac{4}{\varepsilon} \int_\Mcal \frac{\abs{D \phi(\imath)}^2}{\phi(\imath)}\,d \mu.
\end{aligned}
\end{equation}
The last quotient is set to zero where $\phi = 0$, and $\abs{D \phi(x)}/\abs{x}$ is given its continuous extension at the origin.
\end{lemma}

\begin{proof}
We adapt the argument from Ilmanen \cite[Section~1]{Ilmanen2026} to radial weights $\phi$ that are not necessarily monotone decreasing. Write $x = \imath(p)$. For almost every $u \in (0, \norm{\phi}_\infty)$, the set $\Omega_u = \{\phi \circ \imath \geq u\} \subset \Mcal$ is a compact surface with smooth boundary and genus at most $g_*$. Fenchel's inequality gives
\begin{equation}\label{eq.Fenchel}
	\int_{\partial \Omega_u}\abs{\vec k}\,ds \geq 2 \pi h(\Omega_u).
\end{equation}
Applying \eqref{eq.GB-boundary} to these sets, using $\abs{k_g} \leq \abs{\vec k}$ and \eqref{eq.Fenchel}, and discarding the nonpositive component contribution yields
\begin{equation*}
	\int_{\Omega_u}\abs{A}^2\,d \mu \leq \int_{\Omega_u}\abs{\vec H}^2\,d \mu + 8 \pi g_*
	+ 4 \int_{\partial \Omega_u}\abs{\vec k}\,ds.
\end{equation*}
Integrating over $u$ replaces the area integrals over $\Omega_u$ by integrals with weight $\phi$. Every boundary curve lies on a sphere, and at a regular level $\abs{\nabla_\Mcal(\phi \circ \imath)} = \abs{D \phi}\sin \theta$. Thus \eqref{eq.boundary-curvature} and the coarea formula give
\begin{equation*}
	\int_\Mcal \phi \abs{A}^2\,d \mu \leq \int_\Mcal \phi \abs{\vec H}^2\,d \mu + 8 \pi g_*\norm{\phi}_\infty
	+4 \int_\Mcal \abs{D \phi}\bigl(\abs{A} + 1/\abs{x}\bigr)\,d \mu.
\end{equation*}
Since only absolute values enter this estimate, no monotonicity assumption on the radial function $\phi$ is needed. Finally, Young's inequality gives
\begin{equation*}
	4 \abs{D \phi} \abs{A} \leq \varepsilon \phi \abs{A}^2 + \frac{4 \abs{D \phi}^2}{\varepsilon \phi}.
\end{equation*}
As the weighted curvature integral is finite by smoothness and properness, we may move the term $\varepsilon \int_\Mcal \phi \abs{A}^2\,d \mu$ to the left-hand side, thus obtaining the claimed inequality \eqref{eq.weighted-GB}.

Note that nonnegativity and bounded second derivatives of $\phi$ ensure that $\abs{D \phi}^2/\phi$ is bounded on $\{\phi > 0\}$. At a zero of $\phi$ its derivative vanishes, hence we may set the last quotient to zero. Moreover, writing $\phi(x) = f(\abs{x})$, smoothness at the origin implies $f'(0) = 0$ and hence
\begin{equation*}
	\frac{\abs{D \phi(x)}}{\abs{x}} = \frac{\abs{f'(\abs{x})}}{\abs{x}} \to \abs{f''(0)} \qquad\text{as }x \to 0.
\end{equation*}
These facts justify the quotient conventions in the lemma and complete the proof.
\end{proof}

\begin{remark}
Ilmanen's local Gauss--Bonnet theorem \cite[Theorem~3]{Ilmanen2026} retains the nonpositive component contribution and uses the explicit cutoff function
\begin{equation*}
	\phi(x) = \begin{cases}
		1, & \abs{x} \leq 1, \\
		(R' - \abs{x})^2/(R' - 1)^2, & 1 < \abs{x} < R', \\
		0, & \abs{x} \geq R',
	\end{cases}
\end{equation*}
where $R' > 1$. Using smooth approximation and the quadratic area bound, the sum of the last two terms in \eqref{eq.weighted-GB} can then be estimated from above by
\begin{equation*}
	\frac{24D(R')^2}{\varepsilon(R' - 1)^2}.
\end{equation*}
Ilmanen also derives an estimate integrated in time \cite[Theorem~4]{Ilmanen2026}. Our choice of time slices, however, allows us to apply the weighted estimate directly, without the need for an additional time-integrated estimate.
\end{remark}

\subsection{Graphical decomposition}

Ilmanen combines Simon's graphical decomposition \cite[Lemma~2.1]{Simon1993} and area estimates for individual components with Allard's regularity theorem to obtain smoothness of the limit \cite[Theorem~10 and Corollary~11]{Ilmanen2026}. Using the conformal radius estimate in Proposition~\ref{prop.conformal-radius}, we instead obtain regularity directly from the equations in conformal coordinates. For the proof of curvature quantisation, however, we still need the following consequence of the annular graphical decomposition.

\begin{lemma}[Geodesic curvature of intersections with spheres]\label{lem.annular}
For $0 \leq \Lambda < \infty$, there are $\varepsilon_0 = \varepsilon_0(n, \Lambda) > 0$, $C = C(n, \Lambda) < \infty$ and $\beta = \beta(n) > 0$ with the following property. Let $\varrho > 0$ and let $\imath : \Mcal \to B_\varrho$ be a proper smooth immersion of an oriented surface without boundary and define the annulus $A_\varrho = B_\varrho \setminus B_{\varrho/2}$. Suppose that
\begin{equation*}
	\mu(\imath^{-1}(A_\varrho)) \leq \Lambda \varrho^2
\end{equation*}
and that, for some $0 < \varepsilon < \varepsilon_0$,
\begin{equation}\label{eq.annular-tilt}
	\int_{\imath^{-1}(A_\varrho)}\abs{A}^2\,d \mu \leq \varepsilon^2, \qquad
	\int_{\imath^{-1}(A_\varrho)}\frac{\abs{\imath^\perp}^2}{\abs{\imath}^4}\,d \mu < \varepsilon^2.
\end{equation}
Then there is a regular radius $\sigma \in (5 \varrho/8, 7 \varrho/8)$ such that, for $\Omega_\sigma = \imath^{-1}(\overline{B_\sigma})$,
\begin{equation}\label{eq.good-cut-conclusion}
	\abs*{\int_{\partial \Omega_\sigma}k_g\,ds - 2 \pi m} \leq C \varepsilon^\beta
\end{equation}
for some integer $m \geq 0$. The boundary is taken on the parametrising surface and its geodesic curvature is computed using the inward conormal.
\end{lemma}

\begin{proof}
By \cite[Lemma~2.1(a),(b)]{Kuwert2012}, one can choose a regular radius $\sigma \in (5 \varrho/8, 7 \varrho/8)$ and families $\Gamma_\sigma^i$ of boundary curves with positive integers $k_i$ such that
\begin{equation*}
	\abs*{\int_{\Gamma_\sigma^i}k_g\,ds - 2 \pi k_i} \leq C \varepsilon^\beta, \qquad \sum_i k_i \leq C.
\end{equation*}
By \cite[Lemma~2.1(c)]{Kuwert2012}, the radial projection bound in \eqref{eq.annular-tilt} ensures that these disjoint families account for the entire boundary of $\Omega_\sigma$. Summing their estimates gives \eqref{eq.good-cut-conclusion} with $m = \sum_i k_i$, since the number of families is bounded by $\sum_i k_i$; take $m = 0$ if the boundary is empty.
\end{proof}

\begin{remark}
The graphical decomposition was originally proved by Simon for embedded surfaces. Kuwert--Sch\"atzle explain how to extend it to immersed surfaces by a small perturbation in $\RR^{n + 3}$ and a subsequent adjustment of the graphical planes; see in particular \cite[Section~2]{Kuwert2012}.
\end{remark}

\section{Local compactness and curvature concentration}\label{sec.compactness}

To prove Theorem~\ref{thm.compactness}, we first establish compactness under bounds in conformal charts and then use a blow-up argument to obtain a uniform conformal radius estimate. Our approach is inspired by the isothermal radius argument of Sun--Zhou \cite{SunZhou2021}. As we were not able to follow all details of their proof, we develop an independent and self-contained argument, which has the additional advantage of not requiring an area hypothesis. We then construct the limiting parametrising surface, prove convergence away from curvature concentration points, and identify the limiting area and curvature measures.

\subsection{Compactness from controlled conformal charts}

We first study convergence in conformal coordinates. Consider a sequence of conformal immersions
\begin{equation*}
	f^k : \Disc \to \RR^n, \qquad (f^k)^*g_{\RR^n} = e^{2u^k}\abs{dz}^2,
\end{equation*}
with conformal factors satisfying
\begin{equation}\label{eq.chart-bounds}
	\norm{u^k}_{L^\infty(\Disc_r)} \leq C_r, \qquad \norm{Du^k}_{L^2(\Disc_r)} \leq C_r, \qquad \text{for every } 0 < r < 1.
\end{equation}
In conformal coordinates, derivatives and their norms are Euclidean unless otherwise stated. The norm of the second fundamental form is taken with respect to the induced metric.

\begin{lemma}[Strong convergence in conformal coordinates]\label{lem.strong-chart}
Let $f^k$ be conformal immersions on $\Disc$ with the local bounds \eqref{eq.chart-bounds}, locally uniformly bounded total curvature and bounded $f^k(0)$. If either $\vec H^k \to 0$ or $\vec H^k + \tfrac{1}{2}(f^k)^\perp \to 0$ in $L^2_{\mathrm{loc}}(d\mu^k)$, then, after passing to a subsequence, $f^k$ converge strongly in $W^{2, 2}_{\mathrm{loc}}$ to a smooth conformal immersion $f : \Disc \to \RR^n$ satisfying the minimal surface or self-shrinker equation, respectively. Moreover,
\begin{equation*}
	\abs{A^k}^2\,d\mu^k \longrightarrow \abs{A_f}^2\,d\mu_f \qquad\text{in }L^1_{\mathrm{loc}}(\Disc).
\end{equation*}
\end{lemma}

\begin{proof}
The Gauss formula and the formula for the Christoffel symbols in conformal coordinates give
\begin{equation*}
	\abs{D^2f^k}^2 = 4e^{2u^k}\abs{Du^k}^2 + e^{4u^k}\abs{A^k}^2.
\end{equation*}
Consequently, using \eqref{eq.chart-bounds} and $d\mu^k = e^{2u^k}dz$, we obtain for every $0 < r < 1$
\begin{equation*}
	\int_{\Disc_r}\abs{D^2f^k}^2\,dz
	\leq C_r\left(\int_{\Disc_r}\abs{Du^k}^2\,dz
	+ \int_{\Disc_r}\abs{A^k}^2\,d\mu^k\right).
\end{equation*}
Here the constant depends only on the bound for the conformal factor on $\Disc_r$. Since $\abs{Df^k}^2 = 2e^{2u^k}$, \eqref{eq.chart-bounds} and the boundedness of $f^k(0)$ also bound $f^k$ and $Df^k$ locally uniformly. Thus $f^k$ are bounded in $W^{2, 2}_{\mathrm{loc}}$. By Rellich--Kondrachov compactness, a subsequence converges weakly in $W^{2, 2}_{\mathrm{loc}}$ and strongly in $W^{1, p}_{\mathrm{loc}}$ for every finite $p$ to a map $f : \Disc \to \RR^n$, with $f^k \to f$ and $Df^k \to Df$ almost everywhere. In the self-shrinker case, setting $\mathcal R_f^k = \vec H^k + \tfrac{1}{2}(f^k)^\perp$, we have
\begin{equation}\label{eq.chart-Lap}
	\Delta f^k = e^{2u^k}\vec H^k
	= -\frac{1}{2}\abs{\partial_1f^k}^2f^k
	+ \frac{1}{2}\sum_{a = 1}^2 \langle \partial_af^k, f^k\rangle \partial_af^k
	+ e^{2u^k}\mathcal R_f^k.
\end{equation}
The first two terms on the right-hand side converge strongly in $L^2_{\mathrm{loc}}$ by dominated convergence and the locally uniform bounds for $f^k$ and $Df^k$. Moreover, for every $0 < r < 1$,
\begin{equation*}
	\int_{\Disc_r} \abs{e^{2u^k}\mathcal R_f^k}^2\,dz
	\leq C_r\int_{\Disc_r} \abs{\mathcal R_f^k}^2\,d\mu^k
	\to 0.
\end{equation*}
We therefore conclude that $\Delta f^k \to \Delta f$ strongly in $L^2_{\mathrm{loc}}$. In the minimal surface case, this follows directly from $\Delta f^k = e^{2u^k}\vec H^k$.

For $0 < r < r' < 1$, the interior elliptic estimate gives
\begin{equation*}
	\norm{f^k - f}_{W^{2, 2}(\Disc_r)} \leq C\left(\norm{\Delta f^k - \Delta f}_{L^2(\Disc_{r'})} 
	+ \norm{f^k - f}_{L^2(\Disc_{r'})}\right) \to 0.
\end{equation*}
Passing to the limit in \eqref{eq.chart-Lap} gives the corresponding equation for $f$ in the self-shrinker case, while $\Delta f = 0$ in the minimal surface case. In either case, the right-hand side is locally bounded, so interior elliptic regularity gives $f \in W^{2, q}_{\mathrm{loc}}$ for every finite $q$. Sobolev embedding and Schauder estimates then yield smoothness. Conformality and the immersion property follow from the convergence of $Df^k$ almost everywhere and \eqref{eq.chart-bounds}. Thus $f$ is a smooth conformal immersion satisfying the minimal surface or self-shrinker equation, respectively.

To prove the last statement, let $S^k$ be the orthogonal projection onto the tangent plane of $f^k$, so that
\begin{equation*}
	S^k = e^{-2u^k}\sum_{a = 1}^2\partial_af^k\otimes\partial_af^k.
\end{equation*}
The convergence of $Df^k$ almost everywhere and the bounds \eqref{eq.chart-bounds} imply that $e^{-2u^k}$ and $S^k$ converge almost everywhere to the corresponding expressions for $f$ and are locally uniformly bounded. On a conformal chart, the curvature density is
\begin{equation*}
	\abs{A^k}^2\,d\mu^k = e^{-2u^k}\sum_{a, b} \abs{(\operatorname{Id} - S^k)\partial_{ab}f^k}^2\,dz.
\end{equation*}
The strong $L^2_{\mathrm{loc}}$ convergence of $D^2f^k$ therefore gives $L^1_{\mathrm{loc}}$ convergence of these curvature densities to $\abs{A_f}^2\,d\mu_f$.
\end{proof}

We use the following compactness theorem both for the conformal radius estimate and for the limiting surface in Theorem~\ref{thm.compactness}. To allow immersions into open subsets of $\RR^n$ with possibly incomplete induced metrics $g^k$, we use \emph{auxiliary metrics} $\widehat{g}^k$ conformal to $g^k$.

\begin{lemma}[Compactness from controlled conformal charts]\label{lem.controlled-compactness}
Let $\imath^k : (\Sigma^k, g^k, p^k) \to \RR^n$ be smooth isometric immersions of connected oriented surfaces with $\imath^k(p^k)$ bounded. Let $\widehat g^k \geq g^k$ be smooth  auxiliary metrics conformal to $g^k$ and denote their distance functions by $d_k$. Assume that for every $R > 0$ and all sufficiently large $k$, the closed ball $\overline B_R^{d_k}(p^k) \subseteq \Sigma^k$ is compact. Suppose furthermore that for every $R > 0$ and all sufficiently large $k$, every point $x \in B_R^{d_k}(p^k)$ admits an orientation-preserving conformal chart $\phi^k : \Disc \to \Sigma^k$ centred at $x$ with
\begin{equation}\label{eq.bounds-auxilliary}
	c_R^2\abs{dz}^2 \leq (\phi^k)^*\widehat g^k \leq C_R^2\abs{dz}^2
\end{equation}
for some $0 < c_R \leq C_R < \infty$. In these charts, assume that the immersions $f^k := \imath^k \circ \phi^k$ satisfy \eqref{eq.chart-bounds} and have locally uniformly bounded total curvature, with all bounds independent of $k$ and $x$. Finally, suppose that either $\vec H^k$ or $\vec H^k + \tfrac{1}{2}(\imath^k)^\perp$ tends to zero in $L^2(d\mu^k)$ on every ball $B_R^{d_k}(p^k)$.

Then, after passing to a subsequence, $(\Sigma^k, d_k, p^k)$ converge in the pointed Gromov--Hausdorff sense to a complete proper length space $(X, d, p)$. Moreover,
\begin{enumerate}[(i)]
	\item $X$ is a smooth oriented surface with a countable conformal atlas consisting of charts $\phi_a : \Disc \to X$ obtained as locally uniform limits of conformal charts $\phi_a^k : \Disc \to \Sigma^k$. On compact subsets of the domains of the limiting transition maps, the corresponding transition maps on $\Sigma^k$ are defined for large $k$ and converge smoothly.
	\item There is a smooth conformal immersion $\jmath : X \to \RR^n$ satisfying the minimal surface or self-shrinker equation, respectively, such that $\imath^k \circ \phi_a^k \to \jmath \circ \phi_a$ strongly in $W^{2, 2}_{\mathrm{loc}}(\Disc)$ for all $a$.
	\item If two compact subsets of the coordinate discs have disjoint images in $X$, their images under the corresponding charts on $\Sigma^k$ are disjoint for large $k$.
\end{enumerate}
\end{lemma}

\begin{proof}
If $c^2\abs{dz}^2 \leq (\phi^k)^*\widehat g^k \leq C^2\abs{dz}^2$ on $\Disc$, length comparison gives
\begin{equation}\label{eq.chart-distance}
	c\min\{\abs{z - z'}, 2 - \abs{z} - \abs{z'}\}
	\leq d_k(\phi^k(z), \phi^k(z')) \leq C\abs{z - z'}.
\end{equation}
Indeed, a curve joining $\phi^k(z)$ and $\phi^k(z')$ has length at least $c\abs{z - z'}$ if it remains in the chart, and at least $c(2 - \abs{z} - \abs{z'})$ if it leaves the chart. The same argument gives
\begin{equation}\label{eq.distance-to-complement}
	d_k\bigl(\phi^k(z), \Sigma^k \setminus \phi^k(\Disc_a)\bigr) \geq c(a - \abs{z}), \qquad \abs{z} < a < 1.
\end{equation}
The analogous estimate holds for any coordinate subdisc compactly contained in $\Disc$. In particular,
\begin{equation*}
	B^{d_k}_{ca}(\phi^k(0)) \subset \phi^k(\Disc_a), \qquad \text{for all }0 < a < 1.
\end{equation*}
We claim that for every $R, \sigma > 0$ and all sufficiently large $k$, the balls $B_R^{d_k}(p^k) \subseteq \Sigma^k$ can be covered by a uniformly bounded number of balls of radius $\sigma$. Fix $R > 0$ and let $c = c_{2R + 2}$ and $C = C_{2R + 2}$ be as in \eqref{eq.bounds-auxilliary}. It suffices to consider $0 < \sigma < \min\{1, c/2\}$. By the above distance estimates, for every $x \in B_{2R + 2}^{d_k}(p^k)$ we have
\begin{equation*}
	B_{2\sigma}^{d_k}(x) \subset \phi^k(\Disc_{2\sigma/c}),
\end{equation*}
where $\phi^k$ is a conformal chart centred at $x$. By the upper bound in \eqref{eq.chart-distance}, $B_{2\sigma}^{d_k}(x)$ can be covered by at most $N$ balls of radius $\sigma$ centred in this ball, where $N$ depends only on $C/c$. Starting with $B_\sigma^{d_k}(p^k)$, we iterate this covering: since $d_k$ is a length distance, every point of $B_{(j + 1)\sigma}^{d_k}(p^k)$ lies within $2\sigma$ of one of the centres used to cover $B_{j\sigma}^{d_k}(p^k)$. Thus $B_R^{d_k}(p^k)$ is covered by at most $N^{m - 1}$ balls of radius $\sigma$, where $m = \lceil R/\sigma\rceil$. All centres lie within distance $2m\sigma \leq 2R + 2\sigma < 2R + 2$ of $p^k$, so the chart estimates apply throughout.

The assumed compactness of closed balls and these covering bounds allow us to apply Gromov's compactness theorem on balls of increasing radius, discarding finitely many indices at each stage. Taking a diagonal subsequence, we obtain pointed Gromov--Hausdorff convergence to a complete proper length space $(X, d, p)$.

It remains to prove (i)--(iii). For (i), isometrically embed $(\Sigma^k, d_k)$ and $(X, d)$ into a common metric space $(Z, d_Z)$ realising the pointed Gromov--Hausdorff convergence. Choose a countable dense set $\{x_a\}$ in $X$, including $p$, and points $x_a^k \in \Sigma^k$ converging to $x_a$ in $Z$. By \eqref{eq.chart-distance} and the Arzel\`a--Ascoli theorem, we may pass to a diagonal subsequence such that the conformal charts $\phi_a^k$ centred at $x_a^k$ converge locally uniformly in $Z$ to maps $\phi_a : \Disc \to X$. The same distance estimates show that $\phi_a$ is bi-Lipschitz on $\Disc_{1/2}$.

We claim that $\phi_a(\Disc_{1/2})$ is open in $X$. Indeed, given $z \in \Disc_{1/2}$, choose a coordinate disc centred at $z$ with closure contained in $\Disc_{1/2}$. By the above distance-to-complement estimate \eqref{eq.distance-to-complement}, the images of this disc under $\phi_a^k$ contain balls of a fixed positive radius about $\phi_a^k(z)$. Passing to the limit and using the compactness of the closure of the chosen coordinate disc, we see that $\phi_a(\Disc_{1/2})$ contains a neighbourhood of $\phi_a(z)$. In particular, the images of the limiting charts contain metric balls about their centres with radii bounded away from zero on bounded subsets of $X$. Since the points $x_a$ are dense in $X$, these images cover $X$.

Restricting the charts $\phi_a^k$ and $\phi_a$ to $\Disc_{1/2}$ and reparametrising by $\Disc$, we consider the transition maps
\begin{equation*}
	\tau_{ab}^k = (\phi_b^k)^{-1}\circ\phi_a^k, \qquad
	\tau_{ab} = \phi_b^{-1}\circ\phi_a,
\end{equation*}
where we retain the notation for the charts. Let $L$ be a compact subset of the domain of $\tau_{ab}$. By the locally uniform convergence of the charts, we have
\begin{equation*}
	d_k\big(\phi_a^k(z), \phi_b^k(\tau_{ab}(z))\big) \to 0
\end{equation*}
uniformly on a compact neighbourhood of $L$ in the domain of $\tau_{ab}$. Since the image of this neighbourhood under $\tau_{ab}$ is compactly contained in $\Disc$, the distance-to-complement estimate shows that $\tau_{ab}^k$ is defined there for large $k$. The lower distance bound then gives uniform convergence of $\tau_{ab}^k$ to $\tau_{ab}$ on this neighbourhood. Since the maps $\tau_{ab}^k$ are holomorphic, Cauchy's integral formula gives smooth convergence on $L$. Applying the same argument to the inverse transition maps, we conclude that the limiting transition maps are biholomorphic and hence define a smooth conformal structure on $X$.

To prove (ii), note that since $\widehat g^k \geq g^k$, the immersions $\imath^k$ are $1$-Lipschitz with respect to $d_k$. Together with the boundedness of $\imath^k(p^k)$, this gives a continuous limit map $\jmath : X \to \RR^n$ after passing to a subsequence. By the upper distance bound, the images of the conformal charts lie in bounded $d_k$-balls about $p^k$, so the assumed errors in the immersion equations tend to zero in these charts. Since $\imath^k \to \jmath$ and $\phi_a^k \to \phi_a$ locally uniformly, we have $\imath^k \circ \phi_a^k \to \jmath \circ \phi_a$ locally uniformly in $\Disc$. Applying Lemma~\ref{lem.strong-chart} in each chart and taking a diagonal subsequence, we obtain
\begin{equation*}
	f_a^k = \imath^k\circ\phi_a^k \to f_a = \jmath\circ\phi_a
	\qquad\text{strongly in }W^{2, 2}_{\mathrm{loc}}(\Disc)
\end{equation*}
for every $a$. In particular, $\jmath$ is a smooth conformal immersion satisfying the corresponding minimal surface or self-shrinker equation.

Property (iii) follows directly from the locally uniform convergence of the charts, since disjoint compact subsets of $X$ have positive $d$-distance from one another.
\end{proof}

\begin{remark}\label{rem.including-charts}
In the proof of Lemma~\ref{lem.controlled-compactness}, we may include any prescribed countable family of sequences of conformal charts whose centres remain at bounded $d_k$-distance from $p^k$ and which satisfy the required chart bounds uniformly in $k$ for each sequence. After restriction to $\Disc_{1/2}$ and reparametrisation by $\Disc$, the corresponding limiting charts then belong to the atlas of $X$.
\end{remark}

We next use the convergence of the conformal charts to construct embeddings of relatively compact subsets of the limiting surface into the original surfaces.

\begin{lemma}[Embeddings of relatively compact subsets]\label{lem.atlas-gluing}
In the setting of Lemma~\ref{lem.controlled-compactness}, let $W \Subset X$ be open. Then for all sufficiently large $k$ there exist smooth embeddings $\Phi^k : W \to \Sigma^k$ with the following properties:
\begin{enumerate}[(i)]
	\item In every conformal chart,
	\begin{equation*}
		(\phi_a^k)^{-1} \circ \Phi^k \circ \phi_a \to \operatorname{Id}
	\end{equation*}
	smoothly on compact subsets of $\phi_a^{-1}(W)$, where these maps are defined for large $k$.
	\item If $q^k \in \Sigma^k$ converges to $q \in W$, then $q^k \in \Phi^k(W)$ for large $k$ and $(\Phi^k)^{-1}(q^k) \to q$.
\end{enumerate}
In particular, the pulled-back complex structures converge smoothly, the immersions $\imath^k \circ \Phi^k$ converge to $\jmath$ strongly in $W^{2, 2}_{\mathrm{loc}}(W)$ and the corresponding curvature densities converge in $L^1_{\mathrm{loc}}(W)$. If the induced metrics converge locally uniformly in the conformal charts, then
\begin{equation*}
	(\Phi^k)^*g^k \to \jmath^*g_{\RR^n}
\end{equation*}
locally uniformly on $W$.
\end{lemma}

\begin{proof}
Choose a relatively compact open neighbourhood $U$ of $\overline W$. Let $\phi_1, \ldots, \phi_m$ be conformal charts from Lemma~\ref{lem.controlled-compactness} whose images cover $\overline U$, and write $z_a = \phi_a^{-1}$ for the corresponding coordinate maps. Choose nonnegative smooth functions $\chi_a$ compactly supported in $\phi_a(\Disc)$ such that $\sum_a\chi_a > 0$ on a neighbourhood of $\overline U$. Define
\begin{equation}\label{eq.atlas-embedding}
	E(x) = \big(\chi_a(x), \chi_a(x)\operatorname{Re}z_a(x), \chi_a(x)\operatorname{Im}z_a(x)\big)_{a = 1}^m,
\end{equation}
where the products $\chi_a\operatorname{Re}z_a$ and $\chi_a\operatorname{Im}z_a$ are extended smoothly by zero outside $\phi_a(\Disc)$. Wherever $\chi_a > 0$, the coordinate $z_a$ can be recovered from $E$ by division by $\chi_a$. Hence $E : X \to \RR^{3m}$ is an embedding on the open set where $\sum_a\chi_a > 0$, which contains $\overline U$.

On $\Sigma^k$, define $\chi_a^k$ by
\begin{equation*}
	\chi_a^k \circ \phi_a^k = \chi_a \circ \phi_a,
\end{equation*}
extending them by zero outside $\phi_a^k(\Disc)$, and define $E^k : \Sigma^k \to \RR^{3m}$ as in \eqref{eq.atlas-embedding} using $\chi_a^k$ and $z_a^k = (\phi_a^k)^{-1}$. We claim that $E^k \circ \phi_c^k \to E \circ \phi_c$ smoothly on compact subsets for every conformal chart $\phi_c$ of $X$. To see this, consider a point $x \in \phi_c(\Disc)$ and the three components indexed by $b$ in \eqref{eq.atlas-embedding}. If $x \in \phi_b(\Disc)$, smooth convergence near $x$ follows from the convergence of the transition maps. Otherwise, a sufficiently small compact coordinate neighbourhood of $x$ is disjoint from the support of $\chi_b$. By Lemma~\ref{lem.controlled-compactness}, the corresponding sets on $\Sigma^k$ are also disjoint for large $k$, so all three components vanish there.

Cover $\overline W$ by the images of finitely many open coordinate subdiscs with closures contained in $U$, and let $V^k$ be the union of the corresponding images on $\Sigma^k$. Let $\pi : \mathcal U \to E(U)$ be the orthogonal projection from a tubular neighbourhood $\mathcal U$ of $E(U)$. By the smooth convergence of $E^k$ in conformal coordinates and the compactness of the closures of the chosen subdiscs, we have $E^k(V^k) \subset \mathcal U$ for large $k$ and may define
\begin{equation*}
	\pi^k := E^{-1}\circ\pi\circ E^k : V^k \to U.
\end{equation*}
In local coordinates, these maps converge smoothly to the identity, uniformly on the closures of the chosen subdiscs. In particular, $\pi^k$ is a local diffeomorphism for large $k$.

We claim that for large $k$ every point of $\overline W$ has precisely one preimage under $\pi^k$. Suppose first that there are distinct points $q^k, q^{\prime k} \in V^k$ with $\pi^k(q^k) = \pi^k(q^{\prime k}) \in \overline W$. Since $V^k$ is covered by finitely many coordinate subdiscs with compact limiting closures, we may assume that both sequences converge to points in $U$. The convergence of $\pi^k$ to the identity in local coordinates implies that these two limiting points coincide at some $x \in \overline W$. Choose one of the covering coordinate subdiscs containing $x$. By the distance estimate \eqref{eq.distance-to-complement}, both sequences eventually lie in the corresponding subdisc on $\Sigma^k$ and their coordinates converge to those of $x$. On a smaller convex coordinate disc about $x$, the derivative of the coordinate expression of $\pi^k$ converges uniformly to the identity, which implies injectivity there for large $k$, a contradiction. Conversely, the smooth convergence of $\pi^k$ to the identity in local coordinates and the inverse function theorem imply that every point of $\overline W$ has a fixed neighbourhood contained in $\pi^k(V^k)$ for large $k$. By compactness, $\overline W \subset \pi^k(V^k)$ for all sufficiently large $k$. This proves the claim.

Let $\Phi^k : W \to V^k \subset \Sigma^k$ be the inverse of $\pi^k$ over $W$. Smooth convergence of these inverses to the identity and convergence of the transition maps give (i) in every conformal chart.

To prove (ii), suppose that $q^k$ converges to $q \in W$ in the pointed Gromov--Hausdorff convergence. Since one of the covering coordinate subdiscs contains $q$ in its interior, the distance estimate \eqref{eq.distance-to-complement} gives $q^k \in V^k$ for large $k$. Moreover, $\pi^k(q^k) \to q$ and hence $\pi^k(q^k) \in W$ for large $k$. It follows that $q^k \in \Phi^k(W)$ and $(\Phi^k)^{-1}(q^k) = \pi^k(q^k) \to q$, proving (ii).

It remains to establish convergence of the pulled-back geometric quantities. In each conformal chart, set
\begin{equation*}
	h_a^k := (\phi_a^k)^{-1}\circ\Phi^k\circ\phi_a.
\end{equation*}
By (i), these maps converge smoothly to the identity on compact subsets of $\phi_a^{-1}(W)$. Since the complex structures are standard in the conformal charts, their pullbacks therefore converge smoothly.

Writing $f_a^k = \imath^k\circ\phi_a^k$ and $f_a = \jmath\circ\phi_a$, we have
\begin{equation*}
	\imath^k\circ\Phi^k\circ\phi_a = f_a^k\circ h_a^k.
\end{equation*} 
The smooth convergence $h_a^k \to\operatorname{Id}$ gives uniform $C^2$ and inverse Jacobian bounds on compact coordinate subdiscs. Since $f_a^k \to f_a$ strongly in $W^{2, 2}_{\mathrm{loc}}$ and $f_a$ is smooth, these bounds give $f_a^k\circ h_a^k \to f_a$ strongly in $W^{2, 2}_{\mathrm{loc}}$, using slightly larger subdiscs. By change of variables, the $L^1_{\mathrm{loc}}$ convergence of the curvature densities from Lemma~\ref{lem.strong-chart} also holds after pullback. Locally uniform convergence of the induced metrics in conformal charts likewise gives locally uniform convergence of the pulled-back metrics.
\end{proof}

\begin{remark}
Lemma~\ref{lem.atlas-gluing} also applies to a disjoint union of limiting surfaces, provided that images of compact subsets of coordinate discs belonging to different limiting surfaces are disjoint on the original surfaces for large $k$. Indeed, a relatively compact subset of the disjoint union meets only finitely many components. Since the embeddings constructed on each component take values in finitely many approximating coordinate subdiscs with compact limiting closures, their images are disjoint for large $k$.
\end{remark}

\subsection{A uniform conformal radius estimate}

Here we use the results of the preceding subsection to prove that small total curvature gives a uniform lower bound for the conformal radius. In contrast to the isothermal radius introduced by Sun--Zhou \cite{SunZhou2021}, we include a bound for the conformal factor directly in the definition of the radius. Our definition might thus be viewed as a conformal analogue of the harmonic radius used in Riemannian convergence theory, see e.g.~\cite{Anderson1990,AndersonCheeger1992}.

Fix a constant $\eta > 0$. For a smooth oriented Riemannian surface $(\Sigma, g)$, we define the \emph{conformal radius} at $p \in \Sigma$ by
\begin{equation*}
	\varrho_g(p) = \sup\big\{r > 0:\ \exists \,\phi:\Disc_r\hookrightarrow\Sigma, \
	\phi(0) = p, \ \phi^*g = e^{2u}\abs{dz}^2, \ \abs{u} \leq \eta\big\},
\end{equation*}
where the coordinate embeddings preserve orientation. The existence of local isothermal coordinates (which we can dilate so that the conformal factor vanishes at the centre and then restrict to a small disc $\Disc_r$) implies that $\varrho_g(p) > 0$. Translating the centre and restricting further gives a positive lower bound near $p$, and hence on compact subsets.

Directly from the definition, for every $\lambda > 0$ we have
\begin{equation}\label{eq.radius-scaling}
	\varrho_{\lambda^2g}(p) = \lambda\varrho_g(p).
\end{equation}
In the proof of the conformal radius estimate, we will use the following estimate for the conformal factor.

\begin{lemma}[Conformal factor estimate]\label{lem.conformal-factor}
Let $f:\Disc_R \to \RR^n$ be a smooth conformal immersion with induced metric $g = e^{2u}\abs{dz}^2$. If
\begin{equation*}
	E := \int_{\Disc_R}\abs{A}^2\,d\mu_g \leq \frac{\pi}{2},
\end{equation*}
then there exist $v \in W^{1, 2}_0(\Disc_R) \cap L^\infty(\Disc_R)$ and a harmonic function $h$ on $\Disc_R$ such that
\begin{equation*}
	u = v + h, \qquad
	\norm{v}_{L^\infty(\Disc_R)} + \norm{Dv}_{L^2(\Disc_R)} \leq CE,
\end{equation*}
where $C$ is independent of $R$ and $n$.
\end{lemma}

The estimate follows from the work of M\"uller--\v{S}ver\'ak \cite{Muller1995}; see also the local formulation of Kuwert--Li \cite[Corollary~2.1]{Kuwert2010}. In Appendix~\ref{app.conformal-factor}, we give a short and direct proof of this lemma, based on Coulomb frames as in H\'elein's approach \cite[Chapter~5]{Helein2002} and on Wente's inequality, with constants independent of the ambient dimension. In particular, our proof uses neither Hardy space estimates nor lifting of the projective Gauss map.

Together with interior estimates for harmonic functions, Lemma~\ref{lem.conformal-factor} shows that a uniform bound for $u$ gives uniform $L^2$ bounds for $Du$ on smaller coordinate discs. Moreover, if the curvature integrals tend to zero and the conformal factors stay uniformly bounded, then, after passing to a subsequence, the conformal factors converge locally uniformly to a smooth harmonic function.

\begin{proposition}[Conformal radius without an area hypothesis]\label{prop.conformal-radius}
For $n \geq 3$ and $\eta > 0$ there exist $0 < \varepsilon_0 = \varepsilon_0(n, \eta) \leq \pi/2$ and $c = c(n, \eta) > 0$ with the following property. Let $\imath:(\Sigma, g) \to \Omega \subset \RR^n$ be a proper smooth isometric immersion of an oriented surface without boundary. If $p \in \Sigma$, $\overline{B_R(\imath(p))} \subset \Omega$ and
\begin{equation*}
	\int_{\imath^{-1}(B_R(\imath(p)))}\abs{A}^2\,d\mu_g \leq \varepsilon_0,
\end{equation*}
then the conformal radius at $p$ satisfies
\begin{equation*}
	\varrho_g(p) \geq cR.
\end{equation*}
More precisely, there exists an orientation-preserving conformal coordinate embedding $\phi:\Disc_{cR} \to \Sigma$, centred at $p$, such that $\phi^*g = e^{2u}\abs{dz}^2$ with $\abs{u} \leq \eta$. Its image lies in the component of $\imath^{-1}(B_R(\imath(p)))$ containing $p$.
\end{proposition}

\begin{proof}
First restrict to the component of $\imath^{-1}(B_R(\imath(p)))$ containing $p$ and compute the conformal radius on this restricted surface. The restriction is proper into the open ball. It suffices to prove a uniform positive lower bound for the ratio $\varrho_g(p)/R$ when the total curvature is sufficiently small. The idea of the proof is to argue by contradiction and use a point-picking and rescaling argument to normalise the conformal radius to one at a suitable base point. The preceding compactness results then yield convergence to a complete totally geodesic surface, which is necessarily a Euclidean plane. Using this convergence, we then construct conformal charts of radius two on the rescaled surfaces, contradicting the normalisation of the conformal radius.

\emph{Step 1: Point picking and rescaling.}
Suppose that no uniform positive lower bound for $\varrho_g(p)/R$ exists for sufficiently small total curvature. After translation and dilation, we then obtain a sequence of proper isometric immersions of connected oriented surfaces
\begin{equation*}
	\imath^k:(\Sigma^k, g^k) \to B_1(0) \subset \RR^n, \qquad \imath^k(p^k) = 0,
\end{equation*}
with
\begin{equation*}
	E_k := \int_{\Sigma^k}\abs{A^k}^2\,d\mu^k \to 0,
	\qquad b_k := \varrho_{g^k}(p^k) \to 0.
\end{equation*}
Choose $L_k \to \infty$ with $L_kb_k \to 0$. We now use the following point picking argument. Starting at $x = p^k$, whenever possible replace the current point $x$ by a point $x'$ with
\begin{equation*}
	\abs{\imath^k(x') - \imath^k(x)} < L_k\varrho_{g^k}(x),
	\qquad \varrho_{g^k}(x') < \tfrac{1}{2}\varrho_{g^k}(x).
\end{equation*}
The radii decrease geometrically, so the total ambient displacement is at most $2L_kb_k$. For large $k$, all selected points lie in the compact set $(\imath^k)^{-1}(\overline{B_{1/2}(0)})$, where $\varrho_{g^k}$ has a positive lower bound. Thus the procedure terminates at a point $q^k$ with
\begin{equation}\label{eq.radius-point-picking}
	a_k := \varrho_{g^k}(q^k) \leq b_k, \qquad \text{and }\, \varrho_{g^k}(x) \geq a_k/2\, \text{ for }\, \abs{\imath^k(x) - \imath^k(q^k)} < L_ka_k.
\end{equation}
Moreover, $\abs{\imath^k(q^k)} \leq 2L_kb_k$. Rescale the immersions and the induced metrics by setting
\begin{equation*}
	\widetilde\imath^k = a_k^{-1}(\imath^k - \imath^k(q^k)),
	\qquad h^k = a_k^{-2}g^k.
\end{equation*}
The rescaled ambient balls exhaust $\RR^n$ and contain $B_{L_k}(0)$ for large $k$. By \eqref{eq.radius-scaling} and \eqref{eq.radius-point-picking}, we have
\begin{equation}\label{eq.radius-normalisation}
	\varrho_{h^k}(q^k) = 1, \qquad \text{and }\, \varrho_{h^k}(x) \geq \tfrac{1}{2}\, \text{ for }\, \abs{\widetilde\imath^k(x)} < L_k.
\end{equation}
Denote the second fundamental form and mean curvature vector of the rescaled immersion $\widetilde\imath^k$ by $A_{h^k}$ and $\vec H_{h^k}$, respectively. By scale invariance of the total curvature, we have
\begin{equation}\label{eq.energy-to-zero}
	\int_{\Sigma^k}\abs{A_{h^k}}^2\,d\mu_{h^k} = E_k \to 0.
\end{equation}

\emph{Step 2: Convergence to a flat surface.}
For every fixed $R > 0$ and all sufficiently large $k$, the closed intrinsic ball $\overline B_R^{h^k}(q^k)$ is compact, since it is a closed subset of the compact preimage of $\overline B_R(0)$ under the proper rescaled immersion. By \eqref{eq.radius-normalisation}, every point in this intrinsic ball admits a conformal chart on $\Disc_{1/4}$ with $\abs{u} \leq \eta$. Reparametrising these discs by $\Disc$, we obtain uniform upper and lower bounds for the metric coefficients, and Lemma~\ref{lem.conformal-factor} gives the bounds \eqref{eq.chart-bounds} for large $k$. Since the total curvature tends to zero and
\begin{equation*}
	\int_{\Sigma^k}\abs{\vec {H}_{h^k}}^2\,d\mu_{h^k}
	\leq 2E_k \to 0,
\end{equation*}
we can apply Lemma~\ref{lem.controlled-compactness}, with the auxiliary metric equal to the induced metric $h^k$. We obtain a complete proper length space $(X, d, q)$ with a smooth conformal structure and a smooth minimal immersion $\jmath:X \to \RR^n$. We denote its second fundamental form by $A_\infty$.

By the convergence of the curvature densities in Lemma~\ref{lem.strong-chart} and \eqref{eq.energy-to-zero}, we have $A_\infty \equiv 0$. Moreover, by Lemma~\ref{lem.conformal-factor} and interior estimates for harmonic functions, the conformal factors $u_a^k$ in the charts of Lemma~\ref{lem.controlled-compactness} converge locally uniformly to functions $u_a$ after passing to a further diagonal subsequence. By the strong $W^{2, 2}_{\mathrm{loc}}$ convergence of the immersions in these charts, the limiting functions $u_a$ are the conformal factors of the induced metric
\begin{equation*}
	h_\infty := \jmath^*g_{\RR^n}.
\end{equation*}

\emph{Step 3: Identification of the limiting surface.}
The metric $h_\infty$ is complete. Indeed, all conformal charts used in Step~2 have the same radius and the same bounds for the conformal factors. After the restrictions and reparametrisations (from discs $\Disc_r$ to $\Disc$) used above and in Lemma~\ref{lem.controlled-compactness}, there is a fixed constant $\lambda > 0$ independent of $k$, such that
\begin{equation*}
	\abs{u_a^k - \log\lambda} \leq \eta, \qquad \abs{u_a - \log\lambda} \leq \eta.
\end{equation*}
The upper distance bound in \eqref{eq.chart-distance} and the lower bound for the limiting conformal factors therefore give
\begin{equation*}
	d(x, y) \leq e^{2\eta}d_{h_\infty}(x, y).
\end{equation*}
Thus every $h_\infty$-Cauchy sequence is also $d$-Cauchy and converges by completeness of $d$. Since the two metrics induce the same topology, $h_\infty$ is complete.

Since $X$ is connected and $A_\infty \equiv 0$, the immersion $\jmath$ takes values in a fixed affine two-dimensional plane. Being a local isometry from a complete connected surface, it is a covering map onto this plane. Since the plane is simply connected, $\jmath$ is an isometry onto it. Identifying this plane with $\RR^2$ by an orientation-preserving isometry taking $\jmath(q)$ to the origin, we obtain $(X, h_\infty, q) = (\RR^2, \abs{dz}^2, 0)$.

\emph{Step 4: Construction of a larger conformal chart.}
Apply Lemma~\ref{lem.atlas-gluing} on $\Disc_5 \Subset X$ to obtain embeddings $\Phi^k:\Disc_5 \to \Sigma^k$. By property (ii) of this lemma, $q^k$ lies in the image of $\Phi^k$ for large $k$ and $z^k := (\Phi^k)^{-1}(q^k) \to 0$. Hence
\begin{equation*}
	\Psi^k(z) := \Phi^k(z + z^k), \qquad z \in \Disc_4,
\end{equation*}
defines an embedding with $\Psi^k(0) = q^k$. By Lemma~\ref{lem.atlas-gluing} and the locally uniform convergence of the conformal factors established in Step~2, we have
\begin{equation}\label{eq.flat-core-metric}
	G^k := (\Psi^k)^*h^k \to \abs{dz}^2
	\quad\text{locally uniformly}, \qquad
	J^k \to J_0\quad\text{smoothly locally},
\end{equation}
where $J^k$ is the pulled-back complex structure and $J_0$ is the standard complex structure on $\RR^2$. The embeddings $\Psi^k$ are not necessarily conformal. We therefore construct conformal coordinates for the metrics $G^k$ that converge smoothly to the standard coordinates on $\RR^2$. To this end, consider the determinant-one metrics
\begin{equation*}
	\overline G^k = (\det G^k)^{-1/2}G^k.
\end{equation*}
Since $\overline G^k$ has the standard Euclidean area form, it can be expressed in terms of its complex structure by
\begin{equation*}
	\overline G^k(v, w) = (dx_1\wedge dx_2)(v, J^kw).
\end{equation*}
Thus the smooth convergence of $J^k$ in \eqref{eq.flat-core-metric} implies smooth convergence of $\overline G^k$ to the Euclidean metric on a neighbourhood of $\overline{\Disc}_3$.

Solve the Dirichlet problem
\begin{equation*}
	\Delta_{\overline G^k}X^k = 0\quad\text{in }\Disc_3,
	\qquad X^k = x_1\quad\text{on }\partial\Disc_3.
\end{equation*}
Elliptic Dirichlet estimates applied to $X^k - x_1$, together with the smooth convergence of $\overline G^k$, give $X^k \to x_1$ smoothly on $\overline{\Disc}_3$. Since $X^k$ is harmonic, the one-form $*_{\overline G^k}dX^k$ is closed. As $\Disc_3$ is simply connected, there exists a function $Y^k$ with
\begin{equation*}
	dY^k = *_{\overline G^k}dX^k, \qquad Y^k(0) = 0.
\end{equation*}
The smooth convergence of $\overline G^k$ and $X^k$ implies that $Y^k \to x_2$ smoothly on $\overline{\Disc}_3$. Consequently, the maps
\begin{equation*}
	Z^k = X^k - X^k(0) + iY^k
\end{equation*}
satisfy $Z^k(0) = 0$ and converge smoothly to the identity on $\overline{\Disc}_3$.

Since the Hodge star on one-forms is conformally invariant in dimension two, we have
\begin{equation*}
	dY^k = *_{\overline G^k}dX^k = *_{G^k}dX^k,
\end{equation*}
which gives the Cauchy--Riemann equations for $Z^k$ with respect to $G^k$. Moreover, the derivative of $Z^k$ is uniformly close to the identity, so $Z^k$ is an orientation-preserving conformal local diffeomorphism. Integration along segments proves injectivity on the convex disc $\Disc_3$. Since $Z^k$ converges uniformly to the identity on $\partial\Disc_3$, its degree about every point of $\Disc_{5/2}$ is one for large $k$. Hence $\Disc_{5/2} \subset Z^k(\Disc_3)$.

Consequently,
\begin{equation*}
	\psi^k := \Psi^k\circ(Z^k)^{-1}:\Disc_2 \to \Sigma^k
\end{equation*}
is a conformal embedding centred at $q^k$. The locally uniform convergence of $G^k$ in \eqref{eq.flat-core-metric} and the smooth convergence of $(Z^k)^{-1}$ to the identity on $\overline{\Disc}_2$ give
\begin{equation*}
	(\psi^k)^*h^k = e^{2\widetilde u^k}\abs{dz}^2,
	\qquad \widetilde u^k \to 0
	\quad\text{uniformly on }\Disc_2.
\end{equation*}
Thus $\abs{\widetilde u^k} \leq \eta$ for large $k$, contradicting the normalisation $\varrho_{h^k}(q^k) = 1$.

This proves the conformal radius bound on the restricted surface. Decreasing $c$ if necessary, we obtain a conformal chart on $\Disc_{cR}$.
\end{proof}

We now fix $\eta = \log 2$ and let $c = c(n, \log 2)$ be as above. Choose
\begin{equation*}
	0 < \varepsilon_{\mathrm c} = \varepsilon_{\mathrm c}(n)
	< \varepsilon_0(n, \log 2).
\end{equation*}

\begin{corollary}[Uniform conformal chart estimates]\label{cor.chart-estimates}
Let $\Omega \subset \RR^n$ be open and let $\imath^k:\Mcal^k \to \Omega$ be proper smooth immersions of oriented surfaces without boundary. Given $p^k \in \Mcal^k$, put $x^k = \imath^k(p^k)$. Suppose that $\overline{B_{2s}(x^k)} \subset \Omega$ for a fixed $s > 0$ and that
\begin{equation*}
	\int_{(\imath^k)^{-1}(B_{2s}(x^k))}\abs{A^k}^2\,d\mu^k
	\leq \varepsilon_{\mathrm c}.
\end{equation*}
Then there exist conformal coordinate embeddings $\phi^k:\Disc \to \Mcal^k$, centred at $p^k$, whose images lie in the component of $(\imath^k)^{-1}(B_{2s}(x^k))$ containing $p^k$, such that
\begin{equation}\label{eq.chart-inputs}
	\abs{u^k - \log(cs)} \leq \log 2
\end{equation}
on the whole coordinate disc. Here $u^k$ is the conformal factor of $f^k = \imath^k\circ\phi^k$. Moreover, the conformal factors $u^k$ satisfy \eqref{eq.chart-bounds}, with constants depending only on $n$, $s$ and $r$.
\end{corollary}

\begin{proof}
Proposition~\ref{prop.conformal-radius} gives a chart on $\Disc_{2cs}$ with conformal factor bounded by $\log 2$. Restricting it to $\Disc_{cs}$ and reparametrising by $\Disc$ gives \eqref{eq.chart-inputs}. Since the curvature integral on the chart is bounded by $\varepsilon_{\mathrm c}$, Lemma~\ref{lem.conformal-factor} and interior estimates for harmonic functions give the gradient bounds for $u^k$.
\end{proof}

\subsection{Proof of the local compactness theorem}

We can now prove Theorem~\ref{thm.compactness} by constructing the limiting parametrising surface and establishing both parts of Definition~\ref{def.convergence}.

\begin{proof}[Proof of Theorem~\ref{thm.compactness}]
The proof has four steps. We first introduce complete auxiliary metrics on the parametrising surfaces and then use the local area bounds to select finitely many conformal charts over each compact subset of the ambient space. We then assemble the limiting charts into a proper immersed surface, accounting for all sheets of the approximating immersions. Finally, we glue the local identifications to obtain compatible embeddings of an exhaustion of the limiting parametrising surface.

\emph{Step 1: Auxiliary metrics.}
Choose a smooth function $w:\Omega \to [1, \infty)$ such that $w^2g_{\RR^n}$ is complete on every connected component of $\Omega$. For example, if $\Omega \neq \RR^n$, we may choose a smooth function $w$ satisfying $w(x) \geq 1 +\operatorname{dist}(x, \RR^n \setminus \Omega)^{-1}$, whereas for $\Omega = \RR^n$ we take $w = 1$. Define the auxiliary metrics
\begin{equation*}
	\widehat g^k = (w\circ\imath^k)^2g^k
\end{equation*}
and denote the corresponding distance functions by $d_k$, setting the distance between points in different connected components of $\Mcal^k$ to $+\infty$.

The metrics $\widehat g^k$ are complete on every connected component of $\Mcal^k$. Indeed, since $\imath^k$ is an isometric immersion with respect to the metrics $\widehat g^k$ and $w^2g_{\RR^n}$, the image of a $d_k$-Cauchy sequence converges in $\Omega$. By properness of $\imath^k$, the original sequence has a convergent subsequence and hence converges. In particular, by Hopf--Rinow, the closed $d_k$-balls are compact.

Let $R > 0$ and $K \subset \Omega$ be compact. Since $K$ meets only finitely many connected components of $\Omega$, its closed $R$-neighbourhood with respect to the complete ambient metric $w^2g_{\RR^n}$ is compact by Hopf--Rinow. By length comparison, this neighbourhood contains the images under $\imath^k$ of all balls $B_R^{d_k}(q)$ with $\imath^k(q) \in K$.

By the local curvature bound assumption in Theorem~\ref{thm.compactness}, a finite covering argument and Corollary~\ref{cor.chart-estimates}, we obtain uniform conformal chart estimates on the preimages of compact subsets of $\Omega$, with the chart images under $\imath^k$ contained in fixed compact subsets of $\Omega$. Restrict these charts to $\Disc_{1/2}$ and reparametrise them by $\Disc$. Since $w$ is bounded on the compact ambient sets containing the chart images, for every compact set $K \subset \Omega$ there is a constant $C_K \geq 1$ such that, for all sufficiently large $k$, every point $q \in (\imath^k)^{-1}(K)$ admits a conformal chart $\widehat\phi^k:\Disc \to \Mcal^k$ centred at $q$ with
\begin{equation*}
	C_K^{-2}\abs{dz}^2 \leq (\widehat\phi^k)^*g^k \leq (\widehat\phi^k)^*\widehat g^k \leq C_K^2\abs{dz}^2.
\end{equation*}
The remaining chart bounds are preserved under restriction and reparametrisation. Thus, whenever we choose a sequence of points whose images lie in a fixed compact subset of $\Omega$, their connected components, equipped with the auxiliary metrics, satisfy the hypotheses of Lemma~\ref{lem.controlled-compactness}.

\emph{Step 2: Choice of conformal charts.}
Fix a compact exhaustion $K_j \subset\operatorname{int}K_{j + 1}$ of $\Omega$. We first observe that for each $j$ there exist $s_j, c_j > 0$ such that
\begin{equation}\label{eq.auxiliary-area-lower}
	\mu^k(B_s^{d_k}(q)) \geq c_js^2, \qquad\text{for }\imath^k(q) \in K_j, \quad 0 < s < s_j,
\end{equation}
for all sufficiently large $k$. Indeed, if $\widehat\phi^k$ is a conformal chart centred at $q$ as in Step~1, then for sufficiently small $s$ the image of the coordinate disc $\Disc_{s/C_{K_j}}$ lies in $B_s^{d_k}(q)$ and has area at least $\pi C_{K_j}^{-4}s^2$. Note that here we have measured distances with respect to the auxiliary metric $\widehat g^k$, but areas with respect to the induced metric $g^k$.

Recall that in Lemma~\ref{lem.controlled-compactness} we restrict the conformal charts once more to $\Disc_{1/2}$ and reparametrise them by $\Disc$. Choose
\begin{equation*}
	0 < \delta_j < \min\{s_j, 1/(8C_{K_j})\}.
\end{equation*}
Then the distance estimate \eqref{eq.distance-to-complement} gives
\begin{equation*}
	B_{\delta_j}^{d_k}(q) \subset \widehat\phi^k(\Disc_{1/8})
	= \phi^k(\Disc_{1/4}),
\end{equation*}
where $\widehat\phi^k$ is a chart centred at $q \in (\imath^k)^{-1}(K_j)$ as above and $\phi^k(z) = \widehat\phi^k(z/2)$.

For each $j$ and all sufficiently large $k$, choose a maximal $\delta_j$-separated set
\begin{equation*}
	\{p_{j, 1}^k, \ldots, p_{j, N_j^k}^k\}
	\subset (\imath^k)^{-1}(K_j),
\end{equation*}
that is, the distance between any two distinct points in this set is at least $\delta_j$. The balls of radius $\delta_j/3$ centred at these points are pairwise disjoint and, by \eqref{eq.auxiliary-area-lower}, have uniformly positive area. Moreover, their images under $\imath^k$ lie in a fixed compact subset of $\Omega$. The assumed area bounds therefore give a uniform bound for $N_j^k$. By maximality, we have
\begin{equation*}
	(\imath^k)^{-1}(K_j)
	\subset \bigcup_{\ell = 1}^{N_j^k}B_{\delta_j}^{d_k}(p_{j, \ell}^k).
\end{equation*}
Passing to a diagonal subsequence, we may assume that $N_j^k = N_j$ for every fixed $j$ and all sufficiently large $k$.

Denote the corresponding conformal charts centred at $p_{j, \ell}^k$ by $\widehat\phi_{j, \ell}^k$ and their restrictions and reparametrisations as above by $\phi_{j, \ell}^k$. By our choice of $\delta_j$, we then have
\begin{equation}\label{eq.selected-charts}
	(\imath^k)^{-1}(K_j)
	\subset \bigcup_{\ell = 1}^{N_j}\phi_{j, \ell}^k(\Disc_{1/4}).
\end{equation}

\emph{Step 3: Construction of the limiting surface.}
Passing to a further diagonal subsequence, we may assume that all pairwise distances $d_k(p_{j, \ell}^k, p_{j', \ell'}^k)$ converge in $[0, \infty]$. By the triangle inequality, the finiteness of this limit defines an equivalence relation on the sequences of selected points. For each equivalence class, apply Lemma~\ref{lem.controlled-compactness} to the connected components containing a representative sequence, using it as base points. Every sequence in the class remains at bounded distance and eventually lies in these components, so Remark~\ref{rem.including-charts} allows us to include all its charts $\widehat\phi_{j, \ell}^k$ in the limiting atlas. A diagonal subsequence handles the at most countably many classes simultaneously.

Let $\Ncal$ be the disjoint union of the resulting limiting surfaces and let $\jmath$ be the immersion obtained by combining their limiting immersions. By the compactness of the ambient sets containing the images of bounded $d_k$-balls, we have $\jmath(\Ncal) \subset \Omega$. Moreover, $\jmath$ satisfies the minimal surface or self-shrinker equation, respectively. Denote by $\phi_{j, \ell}:\Disc \to \Ncal$ the limiting charts corresponding to the reparametrised charts $\phi_{j, \ell}^k$.

We claim that
\begin{equation}\label{eq.limiting-charts}
	\jmath^{-1}(\operatorname{int}K_j)
	\subset \bigcup_{\ell = 1}^{N_j}
	\phi_{j, \ell}(\overline{\Disc}_{1/4}).
\end{equation}
Indeed, given a point $q \in \jmath^{-1}(\operatorname{int}K_j)$, choose points $q^k \in \Mcal^k$ converging to $q$ in the pointed Gromov--Hausdorff convergence used to construct the component of $\Ncal$ containing $q$. Since $\imath^k(q^k) \to \jmath(q)$, we have $\imath^k(q^k) \in K_j$ for large $k$. By \eqref{eq.selected-charts}, after passing to a subsequence there is a fixed index $\ell$ such that
\begin{equation*}
	q^k = \phi_{j, \ell}^k(z^k),
	\qquad z^k \in \Disc_{1/4}.
\end{equation*}
The distances from $q^k$ to $p_{j, \ell}^k$ are uniformly bounded, so the sequence $p_{j, \ell}^k$ belongs to the same equivalence class. Passing to a further subsequence with $z^k \to z \in \overline{\Disc}_{1/4}$, we obtain $q = \phi_{j, \ell}(z)$, proving the claim. In particular, the charts $\phi_{j, \ell}$ cover $\Ncal$.

For any compact $K \subset \Omega$, choose $j$ with $K \subset\operatorname{int}K_j$. By \eqref{eq.limiting-charts}, $\jmath^{-1}(K)$ is a closed subset of a finite union of compact coordinate images, proving properness.

For part~(i) of Definition~\ref{def.convergence}, strong $W^{2, 2}_{\mathrm{loc}}$ convergence in the charts $\phi_{j, \ell}^k$ and smooth convergence of the transition maps follow from Lemma~\ref{lem.controlled-compactness}. For compact $K \subset\operatorname{int}K_j$, \eqref{eq.selected-charts} and \eqref{eq.limiting-charts} show that the images of $\Disc_{1/2}$ cover both $(\imath^k)^{-1}(K)$ for large $k$ and $\jmath^{-1}(K)$.

The disjointness property follows from Lemma~\ref{lem.controlled-compactness} for charts in the same equivalence class. For different classes, the distances between the centres tend to infinity while the coordinate images have uniformly bounded $d_k$-diameters, so they are disjoint for large $k$. This proves part~(i).

If no selected point sequences exist, the preimages of all compact subsets of $\Omega$ are eventually empty, and Definition~\ref{def.convergence} holds with $\Ncal = U_j = \emptyset$ and empty embeddings $\Phi_j^k$. Henceforth assume $\Ncal \neq \emptyset$.

\emph{Step 4: Construction of compatible embeddings.}
Choose a countable collection of compact subdiscs in the conformal charts constructed in Step~3 such that the images of their interiors cover $\Ncal$. By properness of $\jmath$, we can choose an exhaustion of $\Ncal$ by relatively compact open sets $U_j \Subset U_{j + 1}$ such that $U_j$ contains $\jmath^{-1}(K_j)$ and the images of the first $j$ compact coordinate subdiscs.

For each fixed $m$, apply Lemma~\ref{lem.atlas-gluing} on $U_m$ to obtain embeddings
\begin{equation*}
	\Psi_m^k:U_m \to \Mcal^k
\end{equation*}
for all sufficiently large $k$, using also the remark for disconnected $\Ncal$. We claim that for every $j \leq m$ and all sufficiently large $k$,
\begin{equation*}
	(\imath^k)^{-1}(K_j) \subset \Psi_m^k(U_j).
\end{equation*}
Otherwise, there would exist a sequence of points $q^k \in (\imath^k)^{-1}(K_j)$ not contained in $\Psi_m^k(U_j)$. By \eqref{eq.selected-charts}, after passing to a subsequence these points lie in the images of a fixed compact coordinate subdisc and converge to some point $q \in \jmath^{-1}(K_j) \subset U_j$. By property~(ii) of Lemma~\ref{lem.atlas-gluing}, we have $q^k \in \Psi_m^k(U_m)$ for large $k$ and
\begin{equation*}
	(\Psi_m^k)^{-1}(q^k) \to q.
\end{equation*}
Since $q \in U_j$, we obtain $q^k \in \Psi_m^k(U_j)$ for large $k$, a contradiction.

We now choose $m(k) \to \infty$ sufficiently slowly such that the embeddings $\Psi_{m(k)}^k$ are defined, the above inclusions hold for every $j \leq m(k)$, and the coordinate expressions
\begin{equation*}
	(\phi_a^k)^{-1}\circ\Psi_{m(k)}^k\circ\phi_a
\end{equation*}
differ from the identity by at most $1/m(k)$ in $C^{m(k)}$ on the first $m(k)$ compact coordinate subdiscs. This is possible by property~(i) of Lemma~\ref{lem.atlas-gluing} and the preceding claim.

For $j \leq m(k)$, set
\begin{equation*}
	\Phi_j^k := \Psi_{m(k)}^k\vert_{U_j}.
\end{equation*}
These embeddings are compatible by construction and, for every fixed $j$ and all sufficiently large $k$, satisfy
\begin{equation}\label{eq.all-sheets}
	(\imath^k)^{-1}(K_j) \subset \Phi_j^k(U_j).
\end{equation}

The diagonal choice and smooth convergence of the transition maps give
\begin{equation*}
	(\phi_a^k)^{-1}\circ\Phi_j^k\circ\phi_a
	\to\operatorname{Id}
\end{equation*}
smoothly on compact subsets of $\phi_a^{-1}(U_j)$. As in the proof of Lemma~\ref{lem.atlas-gluing}, this gives strong $W^{2, 2}_{\mathrm{loc}}$ convergence of the immersions and $L^1_{\mathrm{loc}}$ convergence of the curvature densities under these embeddings.

The two-dimensional Sobolev embeddings also give strong $L^{2p}_{\mathrm{loc}}$ convergence of the first derivatives for every $1 \leq p < \infty$. Since the metric coefficients are scalar products of these derivatives, the induced metrics converge in $L^p_{\mathrm{loc}}$. Thus, for every fixed $j$,
\begin{equation}\label{eq.core-convergence}
\begin{aligned}
	\imath^k\circ\Phi_j^k
	& \to \jmath
	&&\text{strongly in }W^{2, 2}_{\mathrm{loc}}(U_j), \\
	(\Phi_j^k)^*g^k
	& \to \jmath^*g_{\RR^n}
	&&\text{in }L^p_{\mathrm{loc}}(U_j), \quad 1 \leq p < \infty.
\end{aligned}
\end{equation}
Together with compatibility and \eqref{eq.all-sheets}, this proves part~(ii) of Definition~\ref{def.convergence}. The convergence in \eqref{eq.core-convergence} concerns the induced metrics; the auxiliary metrics were only used to construct the surface and embeddings.
\end{proof}

\subsection{Convergence of curvature measures}

The following proposition applies the preceding construction when total curvature is locally bounded but need not be small. It gives convergence away from concentration points and identifies the limiting curvature measure, for use in Sections~\ref{sec.main1} and~\ref{sec.main2}.

\begin{proposition}[Compactness away from curvature concentration]\label{prop.regular-compactness}
Let $U \subset \RR^n$ be open and let $\imath^k:\Mcal^k \to U$ be proper smooth immersions of oriented surfaces without boundary, satisfying the area bound
\begin{equation*}
	\mu^k((\imath^k)^{-1}(B_s(x))) \leq Ds^2,
	\qquad\text{whenever }\overline{B_s(x)} \subset U.
\end{equation*}
Assume that the total curvatures are uniformly bounded on the preimages of compact subsets of $U$, and that either $\vec H^k$ or $\vec H^k + \tfrac{1}{2}(\imath^k)^\perp$ tends to zero in $L^2(d\mu^k)$ on these preimages.

After passing to a subsequence, fix a local weak limit
\begin{equation}\label{eq.curvature-limit}
	\alpha^k := (\imath^k)_*(\abs{A^k}^2\,d\mu^k)
	\rightharpoonup \alpha
\end{equation}
in $U$, and set
\begin{equation*}
	\Qcal = \{q \in U:\alpha(\{q\}) \geq \varepsilon_{\mathrm c}/2\},
	\qquad \Omega = U \setminus \Qcal.
\end{equation*}
Then $\Qcal$ is locally finite and, after passing to a further subsequence, the following hold:
\begin{enumerate}[(i)]
	\item The restricted immersions into $\Omega$ converge in the sense of Definition~\ref{def.convergence}, with no exceptional set in $\Omega$, to a proper smooth conformal immersion $\jmath:\Ncal \to \Omega$ satisfying the minimal surface or self-shrinker equation, respectively. The surface $\Ncal$ may be empty.

	\item The ambient area measures and varifolds converge locally in $U$ to those induced by $\jmath$, extended by zero across $\Qcal$. The limit satisfies the same quadratic area bound.

	\item The limiting curvature measure is given by
	\begin{equation}\label{eq.atomic-decomposition}
		\alpha = \beta + \sum_{q \in \Qcal}a_q\delta_q,
		\qquad a_q = \alpha(\{q\}),
	\end{equation}
	where $\beta = \jmath_*(\abs{A_\Ncal}^2\,d\mu_\Ncal)$ on $\Omega$ and is extended by zero across $\Qcal$. In particular, $\Qcal$ is precisely the set of positive atoms of $\alpha$.
\end{enumerate}
\end{proposition}

\begin{proof}
The local curvature bounds give \eqref{eq.curvature-limit}. Since $\alpha$ is finite on compact subsets and each point of $\Qcal$ carries mass at least $\varepsilon_{\mathrm c}/2$, $\Qcal$ is locally finite and relatively closed in $U$, so $\Omega$ is open.

To prove (i), note that for every $x \in \Omega$ there exists $s > 0$ such that
\begin{equation*}
	\overline{B_{2s}(x)} \subset \Omega,
	\qquad \alpha(\overline{B_{2s}(x)}) < \varepsilon_{\mathrm c}.
\end{equation*}
By weak convergence, we have $\alpha^k(\overline{B_{2s}(x)}) < \varepsilon_{\mathrm c}$ for all sufficiently large $k$. Thus the restricted immersions into $\Omega$ satisfy the hypotheses of Theorem~\ref{thm.compactness}, which proves (i).

We next prove (ii) and (iii), first working on $\Omega$. Let $K_i$ be the compact exhaustion of $\Omega$ chosen in the proof of Theorem~\ref{thm.compactness} and let $\Phi_i^k:U_i \to \Mcal^k$ be the corresponding compatible embeddings. Given $\varphi \in C_c(\Omega)$, choose $i$ such that $\operatorname{supp}\varphi \subset K_i$. By \eqref{eq.all-sheets} and the compatibility of the embeddings, we have
\begin{equation*}
	(\imath^k)^{-1}(K_i)
	\subset \Phi_i^k(U_i)
	= \Phi_{i + 1}^k(U_i)
\end{equation*}
for all sufficiently large $k$. Hence
\begin{equation*}
	\int_\Omega\varphi\,d\alpha^k
	= \int_{U_i}\varphi(\imath^k\circ\Phi_{i + 1}^k)
	\,(\Phi_{i + 1}^k)^*(\abs{A^k}^2\,d\mu^k).
\end{equation*}
Since $\overline U_i \subset U_{i + 1}$ is compact, the locally uniform convergence of the immersions and the $L^1_{\mathrm{loc}}$ convergence of the curvature densities under these embeddings give
\begin{equation*}
	\int_\Omega\varphi\,d\alpha
	= \int_{U_i}\varphi(\jmath)\abs{A_\Ncal}^2\,d\mu_\Ncal
	= \int_\Ncal\varphi(\jmath)\abs{A_\Ncal}^2\,d\mu_\Ncal,
\end{equation*}
where the last equality follows from $\jmath^{-1}(K_i) \subset U_i$. Thus $\alpha = \beta$ on $\Omega$. Extending $\beta$ by zero across $\Qcal$, we have $\beta \leq \alpha$ on $U$, and the remaining measure is supported on the locally finite set $\Qcal$. This gives the decomposition \eqref{eq.atomic-decomposition}. Since $\jmath$ is a proper smooth immersion, its fibres are finite and hence $\beta$ has no atoms. Consequently, all positive atoms of $\alpha$ lie in $\Qcal$, proving (iii).

For test functions in $C_c(\Omega \times G(2, n))$, the same argument gives convergence on $\Omega$ to the varifold induced by $\jmath$. Indeed, under $\Phi_{i + 1}^k$, tangent planes converge in measure by strong $W^{1, 2}_{\mathrm{loc}}$ convergence of the immersions, and area densities converge in $L^1_{\mathrm{loc}}$. In particular, the ambient area measures converge on $\Omega$.

The uniform local area bounds also give weakly convergent subsequences of the varifolds on $U$. Every limit satisfies the same quadratic area bound and hence gives no mass to the locally finite set $\Qcal$. The convergence on $\Omega$ therefore identifies each limit as the varifold induced by $\jmath$, extended by zero across $\Qcal$, proving (ii).
\end{proof}

\begin{remark}
The immersion $\jmath$ is proper into $\Omega = U \setminus \Qcal$. Section~\ref{subsec.completion} extends the limiting self-shrinker across $\Qcal$, and Section~\ref{subsec.secondary} applies the same result to the minimal surfaces from secondary rescalings. These extensions add no area or curvature mass.
\end{remark}

\section{Ilmanen's theorem with improved convergence}\label{sec.main1}

Here, we prove Theorem~\ref{thm.main1} by selecting time slices as in Ilmanen's argument, applying our new compactness result from Section~\ref{sec.compactness}, and extending the limiting parametrisation across concentration points. We then establish curvature quantisation independently of the bubbling analysis.

\subsection{Selection of time slices and curvature estimates}\label{subsec.time-selection}

Take a central blow-up sequence with parameters $\lambda_k \searrow 0$ about a point $(y,T)$. By Lemma~\ref{lem.tangent-flow}, we may pass to a subsequence along which the rescaled flows converge to a tangent flow $\{\nu_t^\infty\}_{t < 0}$. For large $k$, the rescaled flows are defined on $[-2, -1]$. We denote their induced area measures on $\Mcal$ by $\mu_t^k$ and their ambient area measures by $\nu_t^k = \nu_t^{(y, T), \lambda_k}$, as in \eqref{eq.rescaled-measure}. They satisfy $\nu_t^k(B_r(x)) \leq Dr^2$ for all $x$, $r$ and $t$. As before, curvature integrals over ambient sets are understood as integrals over their preimages under the immersion. Put
\begin{equation}
	\mathcal R_t^k = \vec H_t^k + \frac{x^\perp}{-2t}, \qquad \mathcal D^k = \int_{-2}^{-1}\int_{\RR^n} \varrho_{0, 0}(x, t)\abs{\mathcal R_t^k}^2\,d\nu_t^k(x)\,dt.
\end{equation}
For the original flow, write $F(t) = \int_{\RR^n}\varrho_{y, T}(x, t)\,d\nu_t(x)$. Parabolic invariance and Huisken's monotonicity formula from Theorem~\ref{thm.Huisken-mono} give
\begin{equation*}
	0 \leq \mathcal D^k \leq F(T - 2\lambda_k^2) - F(T - \lambda_k^2) \to 0,
\end{equation*}
since $F$ has a finite nonnegative limit as $t \nearrow T$. Following Ilmanen's time selection argument \cite[pp.~21--22]{Ilmanen2026}, first choose $\tau_k \searrow 0$ with $0 < \tau_k \leq 1$ and $\mathcal D^k/\tau_k \to 0$. Then, averaging on $[-1 - \tau_k, -1]$ gives $t_k$ in that interval with
\begin{equation}\label{eq.good-time}
	\int_{\RR^n} \varrho_{0, 0}(x, t_k)\abs{\mathcal R_{t_k}^k}^2\,d\nu_{t_k}^k(x) \leq \mathcal D^k/\tau_k.
\end{equation}

By construction, $t_k \to -1$. Set $s_k = \sqrt{-t_k}$ and dilate the immersion $\imath_{t_k}^{\lambda_k}$ by $s_k^{-1}$ to obtain the normalised immersion $\imath^k$ in \eqref{eq.normalised}. Write $w(x) = e^{-\abs{x}^2/4}$ and denote the self-shrinker residual of this normalised immersion by $\mathcal R^k = \vec H^k + \frac{1}{2}(\imath^k)^\perp$. With $x$ denoting the position before this dilation, we have
\begin{equation*}
	\mathcal R^k = s_k\mathcal R_{t_k}^k, \qquad d\mu^k = s_k^{-2}\,d\mu_{t_k}^k, \qquad w(x/s_k) = 4\pi s_k^2\varrho_{0, 0}(x, t_k).
\end{equation*}
The quadratic area bound is invariant under this dilation and thus holds for the normalised immersions $\imath^k$ with the same constant $D$. Since $1 \leq s_k^2 \leq 2$, \eqref{eq.good-time} gives the globally weighted estimate
\begin{equation}\label{eq.weighted-residual}
	d^k := \int_{\Mcal}w(\imath^k)\abs{\mathcal R^k}^2\,d\mu^k
	= 4\pi s_k^2\int_{\RR^n}\varrho_{0, 0}(x, t_k)\abs{\mathcal R_{t_k}^k}^2\,d\nu_{t_k}^k(x)
	\leq 8\pi\mathcal D^k/\tau_k \to 0.
\end{equation}
The same estimate gives local convergence: for every fixed $R > 0$, we have
\begin{equation}\label{eq.residual}
	\int_{(\imath^k)^{-1}(B_R)}\abs{\mathcal R^k}^2\,d\mu^k \leq e^{R^2/4}d^k \to 0.
\end{equation}

We now show that the area measures of the normalised immersions $\imath^k$ still converge to the slice of the tangent flow at time $-1$. To this end, we first compare the area measures of the rescaled flows at times $t_k$ and $-1$. Note that
\begin{equation*}
	\abs{\vec H_t^k}^2 \leq
	2\abs{\mathcal R_t^k}^2 + \frac{\abs{x}^2}{2t^2}.
\end{equation*}
Since $\varrho_{0, 0}$ has a positive lower bound on $\operatorname{supp}\phi \times [-2, -1]$ for any $\phi \in C_c^\infty(\RR^n)$, the area bound gives
\begin{equation*}
	\int_{t_k}^{-1}\int_{\operatorname{supp}\phi}
	\abs{\vec H_t^k}^2\,d\nu_t^k\,dt
	\leq C_\phi(\mathcal D^k + \tau_k).
\end{equation*}
Using $\abs{D\phi \cdot \vec H_t^k} \leq C_\phi(1 + \abs{\vec H_t^k}^2)$ on $\operatorname{supp}\phi$ in the area evolution formula, we obtain
\begin{equation*}
	\abs{\nu_{t_k}^k(\phi) - \nu_{-1}^k(\phi)}
	\leq C_\phi(\mathcal D^k + \tau_k) \to 0.
\end{equation*}
Since $s_k \to 1$, the functions $\phi(\cdot /s_k)$ converge uniformly to $\phi$ with supports in a fixed compact set. The area bound then gives
\begin{equation*}
	\int_{\RR^n}\phi\,d((\imath^k)_*\mu^k)
	= s_k^{-2}\nu_{t_k}^k(\phi(\cdot /s_k)) \to \nu_{-1}^\infty(\phi).
\end{equation*}
By approximation, we conclude that
\begin{equation*}
	(\imath^k)_*\mu^k \rightharpoonup \nu_{-1}^\infty
\end{equation*}
locally as Radon measures. 

The advantage of working with the selected times $t_k$ rather than the prescribed time $-1$ is that the residual estimate \eqref{eq.residual} gives control of the mean curvature and hence, via the weighted Gauss--Bonnet estimate, of the total curvature. For the selected normalised immersions, recall
\begin{equation*}
	\alpha^k = (\imath^k)_*(\abs{A^k}^2\,d\mu^k).
\end{equation*}

\begin{lemma}[Local bounds on the selected time slices]\label{lem.slice-bounds}
For every fixed $r > 0$,
\begin{equation}\label{eq.selected-energy}
	\limsup_{k \to \infty}\alpha^k(B_r)
	= \limsup_{k \to \infty}\int_{(\imath^k)^{-1}(B_r)} \abs{A^k}^2\,d\mu^k
	\leq C\bigl(Dr^2 + g(\Mcal) + D\bigr).
\end{equation}
Moreover, for every $q \in \RR^n$, $r > 0$ and $k$,
\begin{equation}\label{eq.no-H-atom}
	\int_{(\imath^k)^{-1}(B_r(q))}\abs{\vec H^k}^2\,d\mu^k
	\leq 2\int_{(\imath^k)^{-1}(B_r(q))}\abs{\mathcal R^k}^2\,d\mu^k
	+ \frac{1}{2}(\abs{q} + r)^2Dr^2.
\end{equation}
Consequently, if $x^k \to q$ and $r^k > 0$ with $r^k \to 0$, then
\begin{equation}\label{eq.moving-H}
	\int_{(\imath^k)^{-1}(B_{r^k}(x^k))}\abs{\vec H^k}^2\,d\mu^k \to 0.
\end{equation}
\end{lemma}
\begin{proof}
The identity $\vec H^k =\mathcal R^k - \tfrac{1}{2}(\imath^k)^\perp$ and the area bound immediately give \eqref{eq.no-H-atom}. Substituting $q = x^k$ and $r = r^k$ proves \eqref{eq.moving-H}: the residual integral tends to zero by \eqref{eq.residual}, since the moving balls lie in a fixed compact ball, and $(\abs{x^k} + r^k)^2D(r^k)^2 \to 0$.

For the total curvature bound, we combine our weighted Gauss--Bonnet estimate with Ilmanen's cutoff argument \cite[Lemma~6]{Ilmanen2026}. Choose a smooth radially nonincreasing cutoff $0 \leq \phi \leq 1$, equal to one on $B_r$, supported in $B_{2r}$ and satisfying $\abs{D\phi}^2 \leq C\phi/r^2$ (obtained by squaring a standard cutoff function).

Write $x = \imath^k$. Since $\phi$ is radially nonincreasing, $D\phi \cdot x^\top \leq 0$ and hence
\begin{equation*}
	\operatorname{div}_S(\phi x) = 2\phi + D\phi \cdot x^\top \leq 2\phi.
\end{equation*}
The first variation and Young's inequality give
\begin{align*}
	\int_{\Mcal}\phi\abs{\vec H^k}^2\,d\mu^k
	& = \int_{\Mcal}\phi\vec H^k \cdot \mathcal R^k\,d\mu^k + \frac{1}{2}\int_{\Mcal}\operatorname{div}_S(\phi x)\,d\mu^k\\
	& \leq \frac{1}{2}\int_{\Mcal}\phi\bigl(\abs{\vec H^k}^2 + \abs{\mathcal R^k}^2\bigr)\,d\mu^k + \int_{\Mcal}\phi\,d\mu^k.
\end{align*}
Absorbing the mean curvature term and using the area bound yields
\begin{equation*}
	\int_{\Mcal}\phi\abs{\vec H^k}^2\,d\mu^k \leq \int_{(\imath^k)^{-1}(B_{2r})}\abs{\mathcal R^k}^2\,d\mu^k + 8Dr^2.
\end{equation*}

We now apply Lemma~\ref{lem.weighted-GB} with the same weight $\phi$ and $\varepsilon = 1/2$. Both derivative terms are supported in $B_{2r} \setminus B_r$, where
\begin{equation*}
	\frac{\abs{D\phi}}{\abs{x}} + \frac{\abs{D\phi}^2}{\phi} \leq \frac{C}{r^2}.
\end{equation*}
Thus, by the area bound and the preceding mean curvature estimate, we obtain
\begin{equation*}
	\alpha^k(B_r) \leq C\left(\int_{(\imath^k)^{-1}(B_{2r})}\abs{\mathcal R^k}^2\,d\mu^k + Dr^2 + g(\Mcal) + D\right).
\end{equation*}
Hence, equation~\eqref{eq.residual} proves \eqref{eq.selected-energy}.
\end{proof}

We are now in a position to apply the compactness theory developed in Section~\ref{sec.compactness}. Indeed, Lemma~\ref{lem.slice-bounds}, the propagated area bound, and \eqref{eq.residual} verify the hypotheses of Proposition~\ref{prop.regular-compactness}. After passing to a subsequence, we therefore obtain a local weak limit $\alpha$ of the curvature measures $\alpha^k$, a locally finite concentration set $\Qcal$ as in \eqref{eq.concentration-set}, and a proper smooth self-shrinker $\jmath:\Ncal \to \RR^n \setminus \Qcal$. Away from $\Qcal$, the immersions $\imath^k$ converge to $\jmath$ extrinsically in $W^{2,2}_{\mathrm{loc}}$ and intrinsically in $L^p_{\mathrm{loc}}$ for every $1 \leq p < \infty$, in the sense of Definition~\ref{def.convergence}. Moreover, the curvature measures satisfy the decomposition \eqref{eq.atomic-decomposition}. We fix the limiting curvature measure $\alpha$ for the rest of the paper.

By the area comparison above, the limiting integral varifold has weight $\nu_{-1}^\infty$. Since an integral varifold is determined by its weight measure, $\jmath$ parametrises the tangent varifold away from $\Qcal$, including its full multiplicity.

To complete the proof of Theorem~\ref{thm.main1}, it remains to extend the limiting parametrisation across $\Qcal$ as a branched conformal immersion and to establish the quantisation of the atomic masses of $\alpha$.

\subsection{Extension across concentration points}\label{subsec.completion}

The following radial first variation identity is used both in the extension argument and in the quantisation proof.

\begin{lemma}[Radial first variation]\label{lem.radial-first-variation}
Let $V$ be a rectifiable two-varifold in an open neighbourhood of $\overline{B_\varrho(q)}$, with locally bounded first variation absolutely continuous with respect to $\nu = \norm{V}$. Let $\vec H \in L^1_{\mathrm{loc}}(\nu)$ be its generalised mean curvature. For $0 < \sigma < \varrho$, suppose that $\nu(\partial B_\sigma(q)) = \nu(\partial B_\varrho(q)) = 0$ and set
\begin{equation*}
	f(t) = \begin{cases}
		\sigma^{-2} - \varrho^{-2}, & 0 \leq t \leq \sigma, \\
		t^{-2} - \varrho^{-2}, & \sigma < t < \varrho, \\
		0, & t \geq \varrho.
	\end{cases}
\end{equation*}
Writing $S$ for the orthogonal projection onto the plane variable and $S^\perp = \operatorname{Id} - S$, we have
\begin{equation}\label{eq.puncture-monotonicity}
	\begin{aligned}
		\int_{(B_\varrho(q) \setminus B_\sigma(q)) \times G(2, n)} \frac{\abs{S^\perp(x - q)}^2}{\abs{x - q}^4}\,dV(x, S)
		& = \frac{\nu(B_\varrho(q))}{\varrho^2} - \frac{\nu(B_\sigma(q))}{\sigma^2} \\
		&\quad- \frac{1}{2}\int_{B_\varrho(q)} f(\abs{x - q})\vec H \cdot (x - q)\,d\nu(x).
	\end{aligned}
\end{equation}
\end{lemma}
\begin{proof}
Write $Y(x) = x - q$ and consider the vector field $X(x) = Y(x)f(\abs{Y(x)})$. For every orthogonal projection $S$ onto a two-plane, direct differentiation away from $q$ and the two boundary spheres gives
\begin{equation*}
	\operatorname{div}_S X = 2f(\abs{Y}) + f'(\abs{Y})\frac{\abs{SY}^2}{\abs{Y}}
	= \begin{cases}
		2(\sigma^{-2} - \varrho^{-2}), & \abs{Y} < \sigma,\\
		2\left(\frac{\abs{S^\perp Y}^2}{\abs{Y}^4} - \varrho^{-2}\right), & \sigma < \abs{Y} < \varrho,\\
		0, & \abs{Y} > \varrho.
	\end{cases}
\end{equation*}
The vector field $X$ is smooth near $q$ and Lipschitz with compact support. Mollification gives smooth compactly supported vector fields converging uniformly to $X$, with uniformly bounded derivatives converging to $DX$ away from the two boundary spheres. Since these spheres have zero $\nu$-measure and $\vec H \in L^1_{\mathrm{loc}}(\nu)$, we may pass to the limit in the first-variation identity \eqref{eq.first-variation}. Inserting the above expression for $\operatorname{div}_S X$ and rearranging gives \eqref{eq.puncture-monotonicity}.
\end{proof}

To extend the limiting parametrisation across the concentration points, we first show that the ends approaching each such point are conformally punctured discs, following Ilmanen's argument \cite[Section~4]{Ilmanen2026}. We then use the minimal surface or self-shrinker equation to obtain a smooth branched conformal extension across the punctures.

\begin{lemma}[Conformal ends and extension across an isolated point]\label{lem.completion}
Let $\jmath : \Sigma \to B_r(q) \setminus \{q\}$ be a proper smooth immersion of an oriented surface without boundary. Suppose that its total curvature is finite, $\abs{\vec H} \leq \Lambda$, and $\mu(\jmath^{-1}(B_s(q))) \leq Ds^2$ for $0 < s < r$. With respect to the induced conformal structure, there are only finitely many ends approaching $q$, each conformally equivalent to a punctured disc. Filling these punctures gives a Riemann surface $\overline\Sigma = \Sigma \cup P$ for a finite set $P$. 

If $\jmath$ is minimal or satisfies $\vec H + \frac{1}{2}\jmath^\perp = 0$, it extends to a proper smooth branched conformal immersion $\overline\jmath : \overline\Sigma \to B_r(q)$ satisfying the same equation, with $\overline\jmath^{-1}(q) = P$. In either of these two cases, near each added point there is a centred holomorphic coordinate $z$ in which
\begin{equation*}
	\partial_z\overline\jmath = z^m b(z), \qquad
	\overline\jmath^*g_{\RR^n} = \abs{z}^{2m}e^{2v}\abs{dz}^2,
\end{equation*}
where $m \geq 0$ is an integer (the branch order), $b$ is smooth with $b(0) \neq 0$, and $v$ is a smooth real-valued function satisfying $e^{2v} = 2\abs{b}^2$. In the minimal case, $b$ is holomorphic. Moreover,
\begin{equation}\label{eq.branch-expansion}
	\abs{\overline\jmath(z) - q} = \frac{e^{v(0)}}{m + 1}\abs{z}^{m + 1} + O(\abs{z}^{m + 2}).
\end{equation}
The induced area and extrinsic curvature measures on $\overline\Sigma$ are the extensions by zero of the corresponding measures on $\Sigma$, with the curvature convention of Definition~\ref{def.convergence}.
\end{lemma}

\begin{proof}
The proof has three steps.

\emph{Step 1: Conformal structure of the ends.}
Put $Y = \jmath - q$ and let $V$ be the varifold induced by $\jmath$, extended by zero at $q$. We first argue that the first-variation identity \eqref{eq.first-variation} holds on all of $B_r(q)$, with no additional contribution at $q$. Indeed, for each $s \in (0,r/2)$, choose a smooth cutoff function $0 \leq \chi_s \leq 1$ which vanishes on $B_s(q)$, equals one outside $B_{2s}(q)$ and satisfies $\abs{D\chi_s} \leq C/s$ with $C$ independent of $s$. Given a test vector field $X \in C_c^1(B_r(q);\RR^n)$, we may apply \eqref{eq.first-variation} to $\chi_s X$, since its support avoids $q$. Expanding the tangential divergence gives
\begin{equation*}
	\int_{B_r(q) \times G(2,n)} \chi_s \operatorname{div}_S X\,dV + \int_{B_r(q) \times G(2,n)} D\chi_s \cdot SX\,dV 
	= -\int_{B_r(q)} \chi_s \vec H \cdot X\,d\nu,
\end{equation*}
where $\nu = \norm{V}$. By the quadratic area bound, the second term on the left satisfies
\begin{equation*}
	\abs*{\int_{B_{2s}(q) \times G(2,n)} D\chi_s \cdot SX\,dV} \leq \frac{C}{s}\norm{X}_{L^\infty}\nu(B_{2s}(q)) 
	\leq 4CDs\norm{X}_{L^\infty}.
\end{equation*}
Letting $s \searrow 0$ and using dominated convergence for the remaining two terms, we obtain
\begin{equation*}
	\int_{B_r(q) \times G(2,n)} \operatorname{div}_S X\,dV = -\int_{B_r(q)} \vec H \cdot X\,d\nu.
\end{equation*}
We can therefore apply the radial first variation formula from Lemma~\ref{lem.radial-first-variation} to establish an integrability estimate for the normal component of $Y$. Choose a regular value $\varrho \in (0,r)$ of $\abs{Y}$ with $\Lambda\varrho < 1$. By Tonelli's theorem and the quadratic area bound,
\begin{equation*}
	\int_{B_\varrho(q)} \frac{1}{\abs{x-q}}\,d\nu
	= \frac{\nu(B_\varrho(q))}{\varrho} + \int_0^\varrho \frac{\nu(B_s(q))}{s^2}\,ds
	\leq 2D\varrho.
\end{equation*}
For any regular value $\sigma \in (0,\varrho)$ of $\abs{Y}$, the function $f$ in Lemma~\ref{lem.radial-first-variation} satisfies $0 \leq tf(t) \leq 1/t$ for $t > 0$. Thus, using $\abs{\vec H} \leq \Lambda$ and discarding the nonpositive inner area term in \eqref{eq.puncture-monotonicity}, we obtain
\begin{equation*}
	\int_{\jmath^{-1}(B_\varrho(q) \setminus B_\sigma(q))} \frac{\abs{Y^\perp}^2}{\abs{Y}^4}\,d\mu
	\leq \frac{\nu(B_\varrho(q))}{\varrho^2} + \frac{\Lambda}{2}\int_{B_\varrho(q)} \frac{1}{\abs{x-q}}\,d\nu
	\leq D + \Lambda D\varrho.
\end{equation*}
Letting $\sigma \searrow 0$ through regular values and using monotone convergence gives
\begin{equation}\label{eq.radial-finite}
	\int_{\jmath^{-1}(B_\varrho(q))} \frac{\abs{Y^\perp}^2}{\abs{Y}^4}\,d\mu \leq D + \Lambda D\varrho.
\end{equation}
Since $\varrho$ is a regular value of $\abs{Y}$, the set $\Sigma_\varrho = \jmath^{-1}(\overline{B_\varrho(q)} \setminus \{q\})$ is a smooth surface with boundary $\partial\Sigma_\varrho = \jmath^{-1}(\partial B_\varrho(q))$. By properness of $\jmath$, this boundary is compact and hence consists of finitely many circles. We claim that every connected component of $\Sigma_\varrho$ contains at least one of these circles. Otherwise, on a component without boundary, a sequence approaching the positive supremum of $\abs{Y}^2$ has its image in a compact annulus about $q$. By properness, this supremum is therefore attained at an interior point. This contradicts the maximum principle, since
\begin{equation*}
	\Delta_g\abs{Y}^2 = 4 + 2\vec H \cdot Y \geq 4 - 2\Lambda\varrho > 0,
\end{equation*}
where $g = \jmath^*g_{\RR^n}$. Thus $\Sigma_\varrho$ has only finitely many connected components.

We now invert the immersion about $q$, setting $\widehat\jmath = Y/\abs{Y}^2$. The induced metric is $\widehat g = \abs{Y}^{-4}g$, and the conformal transformation formula for the second fundamental form yields
\begin{equation*}
	\abs{A_{\widehat\jmath}}^2\,d\widehat\mu
	= \abs*{A_\jmath + 2g\frac{Y^\perp}{\abs{Y}^2}}_g^2\,d\mu
	\leq \left(2\abs{A_\jmath}^2 + 16\frac{\abs{Y^\perp}^2}{\abs{Y}^4}\right)d\mu.
\end{equation*}
By the assumed finiteness of the total curvature of $\jmath$ and estimate \eqref{eq.radial-finite}, the inverted immersion $\widehat\jmath$ therefore has finite total curvature on $\Sigma_\varrho$.

Attach a smooth disc to each boundary circle of $\Sigma_\varrho$ and extend the inverted metric $\widehat g$ smoothly over the attached discs. The resulting surface without boundary is complete: every escaping curve eventually leaves the attached discs and, by properness of $\jmath$, satisfies $\abs{Y} \to 0$. Its image under $\widehat\jmath$ therefore tends to infinity, so the curve has infinite length with respect to $\widehat g$. Moreover, the negative part of the Gaussian curvature is integrable, since the attached discs are compact and the Gauss equation gives
\begin{equation*}
	K_{\widehat g}^- := \max\{-K_{\widehat g},0\} \leq \frac{1}{2}\abs{A_{\widehat\jmath}}^2
\end{equation*}
on $\Sigma_\varrho$. Hence, by Huber's conformal theorem \cite{Huber1958} (see also \cite[Theorems~1 and~2]{Zhou2022} and \cite[Theorem~2.5.1]{Muller1995}), each connected component of the resulting surface is conformally equivalent to a compact Riemann surface with finitely many punctures.

Since $\widehat g$ is conformal to $g$ on $\Sigma_\varrho$ and the attached discs affect only a compact region, these punctures correspond precisely to the ends of $\Sigma$ approaching $q$. There are thus only finitely many such ends, each conformally equivalent to a punctured disc. Filling these punctures establishes the asserted conformal completion $\overline\Sigma = \Sigma \cup P$.

\emph{Step 2: Removable singularities and branch orders.}
For a minimal immersion, the bounded harmonic coordinate functions extend over each puncture. For a self-shrinker, use the ambient metric
\begin{equation*}
	\overline g = e^{-\abs{x}^2/4}g_{\RR^n}.
\end{equation*}
The conformal change formula gives $\vec H_{\overline g} = e^{\abs{\jmath}^2/4}(\vec H + \frac{1}{2}\jmath^\perp)$, so $\jmath$ is a conformal harmonic map for this target metric. Its Dirichlet energy is finite by the Euclidean area bound. To apply the removable singularity theorem for compact targets, identify a neighbourhood of $\overline{B_r(q)}$ with an open subset of a sufficiently large flat torus and extend $\overline g$ to a smooth metric on the torus using a cutoff. The finite energy removable singularity theorem \cite[Theorem~3.6]{SacksUhlenbeck1981} then gives a smooth harmonic extension. In both the minimal and the self-shrinker case, the value at the puncture is $q$ and conformality extends by continuity. The corresponding harmonic map equation holds smoothly across the added point.

To determine the branch order, we write $Z = \partial_z\overline\jmath$ in the standard Euclidean coordinates on $\RR^n$. The harmonic-map equation takes the form
\begin{equation*}
	\partial_{\bar z}Z = \mathcal B Z, \qquad
	\mathcal B^\alpha_{\ \beta} = -\Gamma^\alpha_{\beta\gamma}(\overline\jmath)\overline{Z^\gamma},
\end{equation*}
where $\mathcal B$ is a smooth complex matrix field. Our aim is to reduce this equation to the holomorphic case by constructing a smooth invertible matrix field $Q$ satisfying $\partial_{\bar z}Q = \mathcal B Q$.

On a sufficiently small disc $\Disc_d$ centred at the puncture, consider the Cauchy transform
\begin{equation*}
	Th(z) = \frac{1}{\pi}\int_{\Disc_d}\frac{h(\xi)}{z - \xi}\,d\xi,
\end{equation*}
where $d\xi$ denotes Euclidean area measure. This operator satisfies $\partial_{\bar z}Th = h$ in the distributional sense and $\norm{Th}_{L^\infty} \leq 4d\norm{h}_{L^\infty}$. Choosing $d$ sufficiently small that $4d\norm{\mathcal B}_{L^\infty} < 1/3$, the contraction mapping theorem yields a solution of
\begin{equation*}
	Q = \operatorname{Id} + T(\mathcal B Q)
\end{equation*}
with $\norm{Q - \operatorname{Id}}_{L^\infty} < 1/2$, where we use the operator norm on matrices. By elliptic regularity, $Q$ is smooth in $\Disc_d$, and the uniform bound ensures that it is invertible. Consequently,
\begin{equation*}
	\partial_{\bar z}(Q^{-1}Z) = Q^{-1}(\partial_{\bar z}Z - \mathcal B Z) = 0,
\end{equation*}
so $Q^{-1}Z$ is holomorphic. Since $\jmath$ is an immersion on the punctured disc, this function is not identically zero. Factoring out its zero at the origin (if any), we obtain
\begin{equation*}
	\partial_z\overline\jmath = z^m b(z)
\end{equation*}
for some integer $m \geq 0$ and a smooth function $b$ with $b(0) \neq 0$. In the minimal case, $\partial_z\overline\jmath$ itself is holomorphic, and hence so is $b$. By conformality, $b \cdot b = 0$ (with the complex bilinear dot product), and the induced metric takes the asserted form with $e^{2v} = 2\abs{b}^2$.

Integrating along radial segments yields
\begin{equation*}
	\overline\jmath(z) - q = \frac{2}{m + 1}\operatorname{Re}\bigl(z^{m + 1}b(0)\bigr) + O(\abs{z}^{m + 2}).
\end{equation*}
Since the real and imaginary parts of $b(0)$ are orthogonal and have equal length by conformality, taking norms gives \eqref{eq.branch-expansion}.

\emph{Step 3: Properness of the extension.}
Filling the punctures of $\Sigma_\varrho$ gives a compact surface with boundary, since it is obtained from the finitely many compactified capped components by removing the interiors of the attached discs. Consequently, every sequence whose images approach $q$ has a subsequence converging to an added point. Together with properness away from $q$, this proves properness of $\overline\jmath$, with $\overline\jmath^{-1}(q) = P$.

The induced area measure assigns zero mass to the finite set $P$, and the same holds for the curvature measure by the convention in Definition~\ref{def.convergence}. Since the immersion is unchanged on $\Sigma$, both measures are preserved under completion.
\end{proof}

We can now apply Lemma~\ref{lem.completion} to extend the limiting self-shrinker across $\Qcal$. Since $\Qcal$ is locally finite, we can choose a locally finite family of pairwise disjoint balls centred at the concentration points, each of radius at most one. In each such ball, the total curvature of the limiting immersion is finite by Proposition~\ref{prop.regular-compactness}, the quadratic area bound is inherited from the approximating immersions, and the self-shrinker equation gives the local mean curvature bound $\abs{\vec H} \leq \abs{x}/2$. Thus all hypotheses of Lemma~\ref{lem.completion} are satisfied.

Gluing the local extensions yields a proper smooth branched conformal self-shrinker, for which we retain the notation $\jmath : \Ncal \to \RR^n$. By construction, all branch values lie in $\Qcal$. Since the completion preserves the area and extrinsic curvature measures, the extended immersion still parametrises the full tangent varifold, and the curvature measure decomposition \eqref{eq.atomic-decomposition} holds on all of $\RR^n$ with
\begin{equation*}
	\beta = \jmath_*(\abs{A_\Ncal}^2\,d\mu_\Ncal).
\end{equation*}
The convergence away from $\Qcal$ established in Section~\ref{subsec.time-selection} is unaffected by the completion.

\subsection{Quantisation of curvature concentration}\label{subsec.atoms}

To complete the proof of Theorem~\ref{thm.main1}, it remains to show that the atomic masses of the limiting curvature measure are integer multiples of $4\pi$. The idea is to surround each concentration point by a small sphere along which the integral of the geodesic curvature is approximately an integer multiple of $2\pi$, and then apply the Gauss--Bonnet formula. Since this argument does not require the completion of the limiting immersion, we formulate the result more generally for use also in Section~\ref{sec.main2}.

\begin{lemma}[Quantisation of atomic curvature masses]\label{lem.atom}
Let $U \subset \RR^n$ be an open neighbourhood of $q$ and let $\imath^k : \Mcal^k \to U$ be proper smooth immersions of oriented surfaces without boundary, with uniform local quadratic area bounds and uniform local total curvature bounds. Suppose that the associated integral varifolds converge to an integral varifold $V$ with absolutely continuous first variation and locally bounded generalised mean curvature. Suppose further that the curvature measures
\begin{equation*}
	\alpha^k := (\imath^k)_*(\abs{A^k}^2\,d\mu^k)
\end{equation*}
converge locally weakly to a Radon measure $\alpha$ on $U$ and that
\begin{equation}\label{eq.atom-H-hypothesis}
	\lim_{r \searrow 0}\limsup_{k \to \infty}\int_{(\imath^k)^{-1}(B_r(q))}\abs{\vec H^k}^2\,d\mu^k = 0.
\end{equation}
Then $\alpha(\{q\}) \in 4\pi(\NN \cup \{0\})$.
\end{lemma}

\begin{proof}
Write $a = \alpha(\{q\})$ and $\nu = \norm{V}$. We first identify a sequence of shrinking annuli about $q$ on which both the total curvature and the radial normal term in Lemma~\ref{lem.annular} tend to zero.

Choose radii $r_j \searrow 0$ with $\overline{B_{r_j}(q)} \subset U$ such that
\begin{equation*}
	\alpha(\partial B_{r_j}(q)) = \alpha(\partial B_{r_j/2}(q)) = \nu(\partial B_{r_j}(q)) = \nu(\partial B_{r_j/2}(q)) = 0.
\end{equation*}
Since only countably many radii are excluded, such a sequence exists. Setting $\mathcal{A}_j = B_{r_j}(q) \setminus B_{r_j/2}(q)$, we obtain by continuity from above of the Radon measure $\alpha$ that
\begin{equation*}
	\alpha(\mathcal{A}_j) \leq \alpha(B_{r_j}(q)) - \alpha(\{q\}) \to 0.
\end{equation*}
To estimate the radial normal term, let $D$ be a local quadratic area bound and $\Lambda$ a bound for the generalised mean curvature of $V$ near $q$. Applying Lemma~\ref{lem.radial-first-variation} with $\varrho = r_1$ and $\sigma = r_j$ for $j > 1$, and arguing as in the derivation of \eqref{eq.radial-finite}, we obtain
\begin{equation*}
	\int_{(B_{r_1}(q) \setminus \{q\}) \times G(2,n)}\frac{\abs{S^\perp(x-q)}^2}{\abs{x-q}^4}\,dV(x,S) \leq D + \Lambda Dr_1,
\end{equation*}
where we have chosen $r_1$ sufficiently small. In particular,
\begin{equation*}
	\int_{\mathcal{A}_j \times G(2,n)}\frac{\abs{S^\perp(x-q)}^2}{\abs{x-q}^4}\,dV(x,S) \to 0.
\end{equation*}

For each fixed $j$, our choice of radii ensures that the curvature measures of the two balls and the annulus converge to their corresponding $\alpha$-masses. Similarly, the radial integrand, extended by zero outside $\mathcal{A}_j$, is bounded and continuous except on the two boundary spheres, which have zero $\nu$-measure. Thus the corresponding radial integrals converge by weak varifold convergence.

Combining these convergence statements with \eqref{eq.atom-H-hypothesis}, we can choose a strictly increasing sequence of indices $k_j$ such that, as $j \to \infty$,
\begin{equation*}
	\alpha^{k_j}(B_{r_j/2}(q)) \to a, \qquad \alpha^{k_j}(B_{r_j}(q)) \to a,
\end{equation*}
and
\begin{align*}
	E_j & := \int_{(\imath^{k_j})^{-1}(\mathcal{A}_j)}\abs{A^{k_j}}^2\,d\mu^{k_j} \to 0,\\
	T_j & := \int_{(\imath^{k_j})^{-1}(\mathcal{A}_j)}\frac{\abs{(\imath^{k_j}-q)^\perp}^2}{\abs{\imath^{k_j}-q}^4}\,d\mu^{k_j} \to 0,\\
	H_j & := \int_{(\imath^{k_j})^{-1}(B_{r_j}(q))}\abs{\vec H^{k_j}}^2\,d\mu^{k_j} \to 0.
\end{align*}

We now apply Lemma~\ref{lem.annular} to the immersions $\imath^{k_j}-q$, restricted to the preimages of $B_{r_j}(q)$. These are proper smooth immersions into $B_{r_j}$ of surfaces without boundary. By the quadratic area bound, their areas on the annuli are bounded by $Dr_j^2$. Setting
\begin{equation*}
	\varepsilon_j = \max\{\sqrt{E_j},\sqrt{T_j}\} + j^{-1},
\end{equation*}
we have $\varepsilon_j \to 0$, and hence all hypotheses of Lemma~\ref{lem.annular} are satisfied for sufficiently large $j$. We thus obtain regular radii $\sigma_j \in (5r_j/8,7r_j/8)$ such that the compact subsurfaces
\begin{equation*}
	\Omega_j = (\imath^{k_j})^{-1}(\overline{B_{\sigma_j}(q)})
\end{equation*}
have smooth boundary and satisfy
\begin{equation*}
	\int_{\partial\Omega_j}k_g\,ds = 2\pi m_j + o(1)
\end{equation*}
for some integers $m_j \geq 0$.

Applying the Gauss equation and the Gauss--Bonnet formula in the form of \eqref{eq.GB-boundary}, and using $H_j \to 0$, we obtain
\begin{align*}
	\int_{\Omega_j}\abs{A^{k_j}}^2\,d\mu^{k_j}
	& = \int_{\Omega_j}\abs{\vec H^{k_j}}^2\,d\mu^{k_j} - 4\pi\chi(\Omega_j) + 2\int_{\partial\Omega_j}k_g\,ds\\
	& = 4\pi\bigl(m_j-\chi(\Omega_j)\bigr) + o(1).
\end{align*}
On the other hand, since $r_j/2 < \sigma_j < r_j$, we have
\begin{equation*}
	\alpha^{k_j}(B_{r_j/2}(q)) \leq \int_{\Omega_j}\abs{A^{k_j}}^2\,d\mu^{k_j} \leq \alpha^{k_j}(B_{r_j}(q)).
\end{equation*}
Both bounds tend to $a$. Consequently, $a$ is a limit of integer multiples of $4\pi$ and, since $a \geq 0$, we conclude that $a \in 4\pi(\NN \cup \{0\})$.
\end{proof}

Note that the subsequence chosen in the proof of Lemma~\ref{lem.atom} serves only to determine the mass of an atom of the already fixed limiting measure $\alpha$.

\begin{proof}[Proof of Theorem~\ref{thm.main1}]
In Section~\ref{subsec.time-selection}, we selected times $t_k \to -1$ and obtained a limiting self-shrinker parametrising the tangent flow away from the concentration set $\Qcal$, together with the convergence in Definition~\ref{def.convergence} and the curvature measure decomposition \eqref{eq.atomic-decomposition}. In Section~\ref{subsec.completion}, we extended this parametrisation across $\Qcal$ to a proper smooth branched conformal self-shrinker, without changing the area and curvature measures.

It remains to establish the quantisation of the atomic masses $a_q = \alpha(\{q\})$ for $q \in \Qcal$. For the normalised immersions $\imath^k$, the estimates \eqref{eq.no-H-atom} and \eqref{eq.residual} verify the vanishing mean curvature condition \eqref{eq.atom-H-hypothesis}. Moreover, the limiting tangent varifold has locally bounded generalised mean curvature by Lemma~\ref{lem.tangent-flow}. Lemma~\ref{lem.atom} therefore gives $a_q \in 4\pi\NN$ for every $q \in \Qcal$. Since $\Qcal$ is precisely the set of positive atoms of $\alpha$ by Proposition~\ref{prop.regular-compactness}, it is independent of the choice of a sufficiently small concentration threshold.
\end{proof}

\section{Bubbling analysis and energy identity}\label{sec.main2}

Here, we prove Theorem~\ref{thm.main2} by extracting finitely many bubbles at each concentration point and arranging their scales into a bubble tree. Quantisation of curvature atoms from Section~\ref{subsec.atoms} shows that the connecting annuli do not contribute to the total curvature, proving the energy identity.

\subsection{Secondary rescalings and bubble energies}\label{subsec.secondary}

We first study arbitrary rescalings near a concentration point. The preceding compactness and quantisation results yield complete minimal limits whose total curvatures are bounded by the mass of the curvature atom.

\begin{proposition}[Compactness of secondary rescalings]\label{prop.secondary-compactness}
Let $q \in \Qcal$, let $x^k \to q$ and $r^k > 0$ with $r^k \to 0$, and set $\widetilde\imath^k = (\imath^k - x^k)/r^k$. After passing to a subsequence, the curvature measures $\widetilde\alpha^k = (\widetilde\imath^k)_*(\abs{\widetilde A^k}^2\,d\widetilde\mu^k)$ converge locally weakly to a Radon measure $\widetilde\alpha$ satisfying
\begin{equation}\label{eq.frame-budget}
	\widetilde\alpha(\RR^n) \leq a_q.
\end{equation}
The rescaled immersions converge away from the finite concentration set $\widetilde\Qcal = \{p : \widetilde\alpha(\{p\}) \geq \varepsilon_{\mathrm c}/2\}$, in the sense of Definition~\ref{def.convergence}, to a proper smooth branched conformal minimal immersion $G : \Sigma \to \RR^n$ parametrising the full stationary varifold limit. Moreover,
\begin{equation*}
	\widetilde\alpha = G_*(\abs{A_G}^2\,d\mu_G) + \sum_{p \in \widetilde\Qcal}\widetilde a_p\delta_p, \qquad \widetilde a_p = \widetilde\alpha(\{p\}) \in 4\pi\NN.
\end{equation*}
The immersion $G$ has finite total curvature and finitely many branch points. Each connected component is complete in its induced length metric and defines a stationary varifold. The limiting domain may be empty. Finally, if a weak limit $\widetilde\alpha$ has already been fixed, the conclusions hold after passing to a further subsequence without changing this limit.
\end{proposition}

\begin{proof}
The quadratic area bound and the integrals of the squared mean curvature and squared second fundamental form are invariant under rescaling. For every fixed $R > 0$, we have
\begin{equation*}
	\int_{(\widetilde\imath^k)^{-1}(B_R)} 
	\abs{\vphantom{\vec{\widetilde H}}\smash[t]{\vec{\widetilde H}}\vphantom{H}^k}^2 \,d\widetilde\mu^k 
	= \int_{(\imath^k)^{-1}(B_{Rr^k}(x^k))}\abs{\vec H^k}^2\,d\mu^k \to 0
\end{equation*}
by \eqref{eq.moving-H}. The local total curvature bounds likewise pass to the rescaled immersions, so after passing to a subsequence (if necessary), we may assume that $\widetilde\alpha^k \rightharpoonup \widetilde\alpha$ locally.

For every fixed $R,\delta > 0$, we have $B_{Rr^k}(x^k) \subset B_\delta(q)$ for sufficiently large $k$. By weak convergence of the rescaled and original curvature measures,
\begin{equation*}
	\widetilde\alpha(B_R) \leq \liminf_{k \to \infty}\widetilde\alpha^k(B_R)
	\leq \limsup_{k \to \infty}\alpha^k(\overline{B_\delta(q)})
	\leq \alpha(\overline{B_\delta(q)}).
\end{equation*}
Letting $\delta \searrow 0$ and then $R \to \infty$ proves \eqref{eq.frame-budget}, and hence $\widetilde\Qcal$ is finite.

Proposition~\ref{prop.regular-compactness} yields a proper smooth minimal immersion away from $\widetilde\Qcal$ and the corresponding curvature measure decomposition. The vanishing mean curvature energy and the local area bound imply that the limiting varifold is stationary on all of $\RR^n$. Lemma~\ref{lem.atom} then gives the quantisation of the atomic masses $\widetilde a_p$.

Applying Lemma~\ref{lem.completion} with $\Lambda = 0$, as in Section~\ref{subsec.completion}, we can extend the limiting minimal immersion across the concentration points as a branched conformal minimal immersion $G : \Sigma \to \RR^n$. Since only finitely many points are added at each concentration point, $G$ has finitely many branch points. The extension preserves the area and curvature measures, and hence the total curvature is bounded by \eqref{eq.frame-budget}. The cutoff argument in the proof of Lemma~\ref{lem.completion} also gives stationarity of each connected component across the added points.

The local metric expression in Lemma~\ref{lem.completion} shows that the induced length metric generates the usual topology of $\Sigma$, including at branch points. Since ambient Euclidean distance is bounded by intrinsic distance, properness of $G$ implies that every intrinsic Cauchy sequence has a convergent subsequence and hence converges. Thus each connected component is complete.
\end{proof}

The following lemma extends the classical total curvature theorem of Chern and Osserman \cite{ChernOsserman1967} to minimal surfaces with finitely many branch points. See also White \cite{White1987} for a generalisation to non-minimal immersed surfaces.

\begin{lemma}[Total curvature of minimal bubbles]\label{lem.bubble-energy}
Let $G : \Sigma \to \RR^n$ be a connected component of a limiting minimal immersion obtained in Proposition~\ref{prop.secondary-compactness}. Then
\begin{equation*}
	E(G) \in 4\pi(\NN \cup \{0\}), \qquad E(G) \in 8\pi(\NN \cup \{0\}) \quad\text{if } n = 3.
\end{equation*}
In particular, every nonflat component has total curvature at least $4\pi$, or at least $8\pi$ if $n = 3$.
\end{lemma}

\begin{proof}
We first determine the global conformal structure of $\Sigma$. By Lemma~\ref{lem.completion}, the induced metric near each branch point has the form $\abs{z}^{2m}e^{2v}\abs{dz}^2$ with $v$ smooth. Since there are finitely many branch points, we replace $m\log\abs{z}$ near each of them by a smooth function, leaving the metric unchanged outside small coordinate discs. The resulting smooth metric is conformal to the induced metric on the regular part and remains complete. Moreover, its negative Gaussian curvature is integrable by the Gauss equation and the finiteness of the total curvature. Huber's conformal theorem \cite{Huber1958} therefore identifies $\Sigma$ conformally with a compact Riemann surface $\overline\Sigma$ minus finitely many points.

In a local conformal coordinate $z$ away from the branch points, the generalised Gauss map (see \cite[Section~II]{OShea1987}) is given by
\begin{equation*}
	\mathcal G = [\partial_z G] \in Q_{n-2} := \left\{[w] \in \mathbb{CP}^{n-1} : \sum_{\alpha=1}^n (w^\alpha)^2 = 0\right\},
\end{equation*}
where $Q_{n-2}$ is the complex projective quadric, which can be identified with the Grassmannian of oriented two-planes in $\RR^n$. The projective class $[\partial_z G]$ is independent of the choice of conformal coordinate. Since $G$ is harmonic, $\mathcal G$ is holomorphic away from the branch points. By Lemma~\ref{lem.completion}, near a branch point we have $\partial_z G = z^m b(z)$ with $b$ holomorphic and $b(0) \neq 0$. For $z \neq 0$, we therefore have $\mathcal G(z) = [z^m b(z)] = [b(z)]$. This gives a holomorphic extension of $\mathcal G$ across the branch point.

Let $\omega$ be the Fubini--Study form on $\mathbb{CP}^{n-1}$, normalised so that its integral over a projective line equals $2\pi$. With this normalisation, the induced metric on $Q_{n-2}$ agrees with the standard metric on the Grassmannian of oriented two-planes. Since the differential of the Gauss map is given by the second fundamental form, we have $\abs{d\mathcal G}^2 = \abs{A_G}^2$. Moreover, by holomorphicity of $\mathcal G$ and the Gauss equation for minimal surfaces,
\begin{equation*}
	\mathcal G^*\omega = \frac12\abs{d\mathcal G}^2\,d\mu_G = \frac12\abs{A_G}^2\,d\mu_G = -K_G\,d\mu_G.
\end{equation*}
In particular, finiteness of the total curvature of $G$ implies finiteness of the energy of its Gauss map.

Since $\mathcal G$ is holomorphic, it is harmonic, and by conformal invariance of its energy we may apply the removable-singularity theorem of Sacks and Uhlenbeck \cite[Theorem~3.6]{SacksUhlenbeck1981} at each puncture, obtaining a holomorphic extension $\mathcal G : \overline\Sigma \to Q_{n-2}$. Integrating the curvature identity, we obtain
\begin{equation*}
	E(G) = -2\int_\Sigma K_G\,d\mu_G = 2\int_{\overline\Sigma}\mathcal G^*\omega \in 4\pi(\NN \cup \{0\}).
\end{equation*}
Indeed, $H_2(\mathbb{CP}^{n-1};\mathbb Z)$ is generated by the homology class of a projective line, over which $\omega$ integrates to $2\pi$. Moreover, $E(G) > 0$ whenever $G$ is nonflat.

For $n = 3$, the projective quadric $Q_1$ is isometric to the unit sphere and hence has area $4\pi$. Consequently, $\int_{\overline\Sigma}\mathcal G^*\omega = 4\pi d$, where $d \geq 0$ is the degree of the holomorphic map $\mathcal G : \overline\Sigma \to Q_1$. This gives the improved quantisation $E(G) \in 8\pi(\NN \cup \{0\})$.
\end{proof}

By Proposition~\ref{prop.secondary-compactness} and Lemma~\ref{lem.bubble-energy}, every secondary limit has finitely many nonflat connected components: their total curvatures sum to at most $a_q$, while each contributes at least $4\pi$.

\subsection{Construction of the bubble tree}\label{subsec.bubble-tree}

The selection and separation of rescalings are closely related to the bubbling constructions of the first author with Sharp \cite[Section~3]{BuzanoSharp2018} and with Yudowitz \cite[Section~5]{BuzanoYudowitz2023}. In contrast to the embedded setting of \cite{BuzanoSharp2018}, the strong halfspace theorem does not rule out nested nonflat bubbles, even in $\RR^3$, since distinct connected components of a rescaled limit may have intersecting ambient images. 

We start with an extraction lemma that applies both to the original normalised immersions and to their secondary rescalings.

\begin{lemma}[Extraction of a bubble]\label{lem.bubble-extraction}
Let $\widehat\imath^k$ denote either the original immersions $\imath^k$ or a sequence of secondary rescalings at a concentration point $q \in \Qcal$, with curvature measures $\widehat\alpha^k \rightharpoonup \widehat\alpha$ locally. At any atom $p$ of $\widehat{\alpha}$, there exist centres $z^k \to p$ and scales $\kappa^k \to 0$ such that, after passing to a subsequence, $(\widehat\imath^k-z^k)/\kappa^k$ converges without curvature concentration to a complete proper smooth minimal immersion with at least one nonflat connected component.
\end{lemma}

\begin{proof}
Choose $\varrho > 0$ such that $\overline{B_{4\varrho}(p)}$ contains no other atom of $\widehat{\alpha}$, and a smooth radial nonincreasing cutoff $0 \leq \eta \leq 1$, equal to one on $B_1$ and zero outside $B_2$. For $0 < s \leq \varrho$, define
\begin{equation}\label{eq.first-scale}
	Q^k(s) = \max_{z \in \overline{B_\varrho(p)}} \int_{\RR^n}\eta\left(\frac{x-z}{s}\right)\,d\widehat\alpha^k(x).
\end{equation}
For each fixed $k$, smoothness and properness of the immersion imply that the total curvature on balls of radius $2s$ tends to zero as $s \searrow 0$, uniformly over the compact set of centres. Hence $Q^k(s) \to 0$ as $s \searrow 0$. Moreover, $Q^k$ is continuous and nondecreasing by continuity and radial monotonicity of the cutoff function.

Now fix $0 < \varepsilon_{\mathrm b} < \varepsilon_{\mathrm c}/4$. For every fixed $s \in (0,\varrho]$, weak convergence gives
\begin{equation*}
	\liminf_{k \to \infty}Q^k(s) \geq \int_{\RR^n}\eta\left(\frac{x-p}{s}\right)\,d\widehat\alpha(x) \geq \widehat\alpha(\{p\}) \geq 4\pi > \varepsilon_{\mathrm b}.
\end{equation*}
For sufficiently large $k$, we can therefore choose a scale $\kappa^k$ with $Q^k(\kappa^k) = \varepsilon_{\mathrm b}$ and a maximising centre $z^k$ for this scale. The preceding inequality implies $\kappa^k \to 0$. Moreover, $z^k \to p$, since any other accumulation point of the centres would be an atom of $\widehat{\alpha}$ of mass at least $\varepsilon_{\mathrm b}$.

Now, consider the curvature measures $\widetilde\alpha^k$ of the rescaled immersions $(\widehat\imath^k-z^k)/\kappa^k$ and pass to a local weak limit $\widetilde\alpha$. For every fixed $x \in \RR^n$, the point $z^k+\kappa^k x$ is an admissible centre in \eqref{eq.first-scale} for sufficiently large $k$. Consequently,
\begin{equation*}
	\widetilde\alpha(\{x\}) \leq \widetilde\alpha(B_1(x)) \leq \liminf_{k \to \infty}\widetilde\alpha^k(B_1(x)) \leq \varepsilon_{\mathrm b}.
\end{equation*}
The concentration set is therefore empty, and Proposition~\ref{prop.secondary-compactness} gives a complete proper smooth minimal limit. Since
\begin{equation*}
	\int_{\RR^n}\eta\,d\widetilde\alpha = \lim_{k \to \infty}\int_{\RR^n}\eta\,d\widetilde\alpha^k = \varepsilon_{\mathrm b} > 0,
\end{equation*}
at least one connected component is nonflat.
\end{proof}

For every $q \in \Qcal$, Lemma~\ref{lem.bubble-extraction} yields a first bubble when applied to the original sequence at $q$. It also allows us to extract further bubbles at concentration points of secondary rescalings. Indeed, if we apply the lemma at an atom $p$ of the limiting curvature measure of $\widehat\imath^k = (\imath^k-y^k)/s^k$, the resulting rescaling of the original immersions has centres and scales
\begin{equation*}
	x^k = y^k+s^kz^k, \qquad r^k = s^k\kappa^k,
\end{equation*}
where $z^k \to p$ and $\kappa^k \to 0$. In particular, the new scale satisfies $r^k/s^k \to 0$.

\emph{A maximal family of bubbles.}
Fix $q \in \Qcal$. A rescaling sequence at $q$ is specified by centres and scales $(x_v^k,r_v^k)$ with $x_v^k \to q$ and $r_v^k \to 0$. For any finite family, we pass to a subsequence along which all scale ratios converge in $[0,\infty]$ and all normalised centre differences either converge in $\RR^n$ or diverge in norm. Two rescaling sequences are called \emph{equivalent} if
\begin{equation*}
	\frac{r_w^k}{r_v^k} \to \lambda \in (0,\infty), \qquad \frac{x_w^k-x_v^k}{r_v^k} \to p \in \RR^n.
\end{equation*}
Equivalent rescalings differ in the limit only by translation and dilation and are counted only once. However, every nonflat connected component of a limiting immersion is counted as a separate bubble, even when their ambient images coincide.

There are two types of inequivalent rescaling sequences. We call them \emph{separate} if
\begin{equation*}
	\frac{\abs{x_w^k-x_v^k}}{r_v^k+r_w^k} \to \infty,
\end{equation*}
and \emph{nested} if, after interchanging $v$ and $w$ if necessary,
\begin{equation*}
	\frac{r_w^k}{r_v^k} \to 0, \qquad \frac{x_w^k-x_v^k}{r_v^k} \to p \in \RR^n.
\end{equation*}

In the nested case, we show that the curvature of the smaller rescaling contributes to a curvature atom at the larger scale. Write $\alpha^{v,k}$ and $\alpha^v$ for the curvature measures and their local weak limit at rescaling $v$, and similarly for $w$. Every fixed ball $B_R$ in the coordinates of $w$ is contained in $B_\delta(p)$ in the coordinates of $v$ for any $\delta > 0$ and sufficiently large $k$. Hence
\begin{equation*}
	\alpha^w(B_R) \leq \liminf_{k \to \infty}\alpha^{w,k}(B_R) \leq \limsup_{k \to \infty}\alpha^{v,k}(\overline{B_\delta(p)}) \leq \alpha^v(\overline{B_\delta(p)}).
\end{equation*}
Letting $\delta \searrow 0$ and then $R \nearrow \infty$ gives
\begin{equation}\label{eq.child-atom-lower}
	\alpha^v(\{p\}) \geq \alpha^w(\RR^n).
\end{equation}
In particular, $p$ is a concentration point of rescaling $v$ whenever the limit at rescaling $w$ has a nonflat component.

\begin{lemma}[Disjointness of compact subsets and the total curvature bound]\label{lem.disjoint-cores}
Consider a finite family of pairwise inequivalent rescaling sequences at $q$, each with at least one nonflat limiting component. Compact subsets of the limiting domains avoiding the preimages of their concentration points have pairwise disjoint embeddings into $\Mcal$ for sufficiently large $k$. Moreover, the sum of the total curvatures of all nonflat limiting components is bounded by $a_q$.
\end{lemma}

\begin{proof}
If two rescalings are separate, the ambient images of the embedded compact subsets are eventually disjoint. If they are nested, with $r_w^k/r_v^k \to 0$ and $(x_w^k-x_v^k)/r_v^k \to p$, then $p$ is a concentration point at rescaling $v$ by \eqref{eq.child-atom-lower}. The embedded compact subset at $w$ collapses to $p$ in the coordinates of $v$, while the compact subset at $v$ stays a positive distance from $p$. Thus their ambient images are again eventually disjoint. Distinct components at the same rescaling have disjoint embeddings by Definition~\ref{def.convergence}.

For each nonflat component $G_{v,\ell}$, choose a compact subset $L_{v,\ell}$ of its domain avoiding the preimages of the concentration points. Since the embedded subsets are pairwise disjoint and lie over $B_\delta(q)$ for any fixed $\delta > 0$ and sufficiently large $k$, convergence of the curvature densities gives
\begin{equation*}
	\sum_{v,\ell}\int_{L_{v,\ell}}\abs{A_{G_{v,\ell}}}^2\,d\mu_{G_{v,\ell}} \leq \limsup_{k \to \infty}\alpha^k(\overline{B_\delta(q)}) \leq \alpha(\overline{B_\delta(q)}).
\end{equation*}
Exhausting the total curvature of each component by such compact subsets and letting $\delta \searrow 0$, we obtain
\begin{equation}\label{eq.energy-budget}
	\sum_{v,\ell}E(G_{v,\ell}) \leq a_q,
\end{equation}
thus completing the proof.
\end{proof}

By Lemma~\ref{lem.bubble-energy} and \eqref{eq.energy-budget}, every such family contains at most $\lfloor a_q/(4\pi)\rfloor$ nonflat components. Choose a family attaining the maximal number over all finite families of inequivalent rescaling sequences and all subsequences of the original sequence. Fix the full limiting immersions and curvature measures of these selected rescalings. By maximality, no additional inequivalent rescaling can yield a nonflat component, even after passing to a further subsequence.

\emph{Construction of the bubble tree.}
We organise the selected rescalings into a tree, introducing intermediate scales where necessary to separate different groups of bubbles.

For a nonempty collection $C$ of selected rescalings, define
\begin{equation*}
	\varrho_C^k = \max\left\{\max_{w \in C}r_w^k,\ \max_{w,z \in C}\abs{x_w^k-x_z^k}\right\}.
\end{equation*}
After passing to a subsequence, at most one member of $C$ has radius comparable to $\varrho_C^k$, since otherwise two selected rescalings would be equivalent. If there is such a member, we use it as the current vertex and remove it from $C$. Otherwise, we introduce an \emph{intermediate} vertex with radius $\varrho_C^k$ and the centre of any member of $C$. In the latter case, at least two limiting centres in the new coordinates are distinct.

Writing $(x_v^k,r_v^k)$ for the resulting vertex, we partition the remaining members of $C$ according to the limits of their normalised centres $(x_w^k-x_v^k)/r_v^k$. Within each group, the maximal radius and maximal pairwise centre distance are both $o(r_v^k)$. We repeat the construction for each group to obtain the children of $v$.

The procedure terminates because at each step a selected rescaling is removed or the collection is partitioned into at least two proper nonempty subcollections. By construction, rescalings related as ancestor and descendant are nested, while rescalings on different branches, neither being an ancestor of the other, are separate. In particular, every intermediate rescaling is inequivalent to all selected rescalings.

Finally, we add a root vertex representing the original neighbourhood of $q$, with centre $x_0^k = q$ and reference scale $r_0^k = 1$. Its unique child is the vertex constructed from the collection of all selected rescalings. For every edge $v \to w$ of the resulting tree,
\begin{equation}\label{eq.tree-edges}
	\frac{r_w^k}{r_v^k} \to 0, \qquad \frac{x_w^k-x_v^k}{r_v^k} \to p_{vw} \in \RR^n,
\end{equation}
and distinct children of the same vertex have distinct limiting centres $p_{vw}$. This is a tree of rescalings, not necessarily a tree describing the topology of the surface.

\begin{lemma}[Concentration points at each vertex]\label{lem.vertex-atoms}
At each nonroot vertex, the concentration points are precisely the limiting centres of its children. The limiting immersions at the added intermediate vertices have only flat connected components.
\end{lemma}

\begin{proof}
Apply Proposition~\ref{prop.secondary-compactness} at the finitely many intermediate vertices. Their limiting components must all be flat by maximality of the family of selected rescaling sequences.

Every child $w$ of a nonroot vertex $v$ is either selected or has a selected descendant. This selected rescaling is nested in $v$, with limiting centre $p_{vw}$ in the coordinates of $v$, so \eqref{eq.child-atom-lower} gives a concentration point there.

Conversely, suppose that $p$ is a concentration point at $v$ distinct from all its limiting child centres. Lemma~\ref{lem.bubble-extraction} yields a nonflat bubble at a scale $o(r_v^k)$ whose centre converges to $p$ in the coordinates of $v$. The new rescaling is nested in $v$ and its ancestors, and separate from all descendants of $v$ and all rescalings on other branches. It is therefore inequivalent to every selected rescaling, contradicting maximality.
\end{proof}

\subsection{Vanishing curvature on connecting annuli}

The absence of curvature loss in neck regions was established in the context of minimal hypersurface bubbling by the first author and Sharp \cite[Section~4]{BuzanoSharp2018}. The proof here is considerably simpler, since we have already established the quantisation of curvature atoms in Lemma~\ref{lem.atom}. This allows us to deduce vanishing total curvature on a whole annulus from small curvature on each dyadic subannulus, even when the number of such subannuli tends to infinity. We then verify the required smallness condition between successive scales of the bubble tree.

\begin{lemma}[Vanishing total curvature on annuli]\label{lem.no-neck}
Let $\imath^k$ be proper smooth immersions of oriented surfaces without boundary into $B_{\varrho^k}(q^k)$, with a uniform quadratic area bound. Write $\alpha^k = (\imath^k)_*(\abs{A^k}^2\,d\mu^k)$ and assume that $\alpha^k(B_{\varrho^k}(q^k)) \leq C$ for some $C$ independent of $k$. Suppose that $0 < r^k < \varrho^k$ with $r^k/\varrho^k \to 0$ and that
\begin{equation}\label{eq.neck-H}
	\int_{(\imath^k)^{-1}(B_{\varrho^k}(q^k))}\abs{\vec H^k}^2\,d\mu^k \to 0.
\end{equation}
If the total curvature on dyadic subannuli tends uniformly to zero, that is,
\begin{equation}\label{eq.neck-shells}
	\varepsilon^k := \sup_{r^k \leq s \leq \varrho^k/2}\alpha^k(B_{2s}(q^k) \setminus B_s(q^k)) \to 0,
\end{equation}
then the total curvature on the entire annulus also tends to zero:
\begin{equation*}
	\alpha^k(B_{\varrho^k}(q^k) \setminus B_{r^k}(q^k)) \to 0.
\end{equation*}
\end{lemma}

\begin{proof}
Write $E^k(t) = \alpha^k(B_t(q^k))$ for the total curvature inside $B_t(q^k)$. Suppose for a contradiction that, after passing to a subsequence, $E^k(r^k) \to \beta_-$ and $E^k(\varrho^k) \to \beta_+$ with $\beta_{-} < \beta_{+}$. Choose
\begin{equation*}
	c \in (\beta_{-},\beta_{+}) \setminus 4\pi\mathbb Z.
\end{equation*}
For sufficiently large $k$, we have $E^k(r^k) < c < E^k(\varrho^k)$. Consider the sequence of radii $r^k, 2r^k, 4r^k, \ldots$, stopping before $\varrho^k$ and appending $\varrho^k$ as the final radius. By \eqref{eq.neck-shells}, the increase of $E^k$ between any two successive radii is at most $\varepsilon^k$. Choosing $s^k$ as the first of these radii for which $E^k(s^k) \geq c$, we obtain
\begin{equation*}
	c \leq E^k(s^k) \leq c + \varepsilon^k.
\end{equation*}
In particular, $E^k(s^k) \to c$.

Covering the radial interval $[t_1,t_2)$ by dyadic intervals starting at $t_1$, using $[\varrho^k/2,\varrho^k)$ for the last interval if necessary, we obtain from \eqref{eq.neck-shells}
\begin{equation}\label{eq.finite-annuli}
	0 \leq E^k(t_2)-E^k(t_1) \leq \bigl(1+\lceil\log_2(t_2/t_1)\rceil\bigr)\varepsilon^k
\end{equation}
whenever $r^k \leq t_1 < t_2 \leq \varrho^k$. In particular, this difference tends to zero whenever $t_2/t_1$ remains bounded. Since $E^k(s^k) \to c$ with $\beta_- < c < \beta_+$, it follows that
\begin{equation*}
	r^k/s^k \to 0, \qquad s^k/\varrho^k \to 0.
\end{equation*}
Applying \eqref{eq.finite-annuli} once more, we obtain $E^k(Rs^k) \to c$ for every fixed $R > 0$. Consequently, the curvature measures of the rescaled immersions $\widehat\imath^k = (\imath^k-q^k)/s^k$ converge locally weakly to $c\cdot \delta_0$.

The rescaled immersions are defined in expanding balls $B_{\varrho^k/s^k}$, with uniform local area and total curvature bounds and vanishing mean curvature energy by \eqref{eq.neck-H}. On a fixed ball about the origin, Allard's compactness theorem therefore gives an integral stationary varifold limit after passing to a subsequence. Lemma~\ref{lem.atom} then implies $c \in 4\pi\mathbb Z$, a contradiction.
\end{proof}

\begin{lemma}[Vanishing curvature on connecting annuli]\label{lem.edge-shells}
For every edge $v \to w$ of the bubble tree, we have
\begin{equation}\label{eq.edge-annuli}
	\lim_{R \nearrow \infty}\lim_{\delta \searrow 0}\limsup_{k \to \infty}\, \alpha^k(B_{\delta r_v^k}(x_w^k) \setminus B_{Rr_w^k}(x_w^k)) = 0.
\end{equation}
\end{lemma}

\begin{remark}
The function
\begin{equation*}
	E(R,\delta) := \limsup_{k \to \infty}\, \alpha^k(B_{\delta r_v^k}(x_w^k) \setminus B_{Rr_w^k}(x_w^k))
\end{equation*}
is nonnegative, nonincreasing in $R$ and nondecreasing in $\delta$. Hence
\begin{equation*}
	\lim_{R \nearrow \infty}\lim_{\delta \searrow 0}E(R,\delta) = \inf_{R,\delta>0}E(R,\delta),
\end{equation*}
and the two outer limits in \eqref{eq.edge-annuli} can be interchanged.
\end{remark}

\begin{proof}
We first show that the total curvature on intermediate dyadic annuli tends uniformly to zero, in the sense that
\begin{equation}\label{eq.edge-shells}
	\lim_{R \nearrow \infty}\lim_{\delta \searrow 0}\limsup_{k \to \infty}\sup_{Rr_w^k \leq s \leq \delta r_v^k/2}\alpha^k(B_{2s}(x_w^k) \setminus B_s(x_w^k)) = 0.
\end{equation}
Otherwise, after passing to a subsequence, we can choose intermediate scales $s^k$ with
\begin{equation*}
	r_w^k/s^k \to 0, \qquad s^k/r_v^k \to 0,
\end{equation*}
such that the total curvature on $B_{2s^k}(x_w^k) \setminus B_{s^k}(x_w^k)$ is bounded away from zero.

Applying Proposition~\ref{prop.secondary-compactness} to the immersions $(\imath^k-x_w^k)/s^k$, we obtain a limiting curvature measure $\widehat\alpha$ with $\widehat\alpha(\overline{B_2} \setminus B_1) > 0$. Thus either the limiting minimal immersion has a nonflat component or $\widehat\alpha$ has an atom away from the origin. In the latter case, Lemma~\ref{lem.bubble-extraction} yields a nonflat bubble at a scale $o(s^k)$ whose centre converges to a nonzero point in the intermediate coordinates.

Both alternatives contradict maximality of the selected family. Indeed, the intermediate rescaling is nested in $v$ and its ancestors, contains $w$ and its descendants as nested rescalings, and is separate from all other vertices. A further bubble extracted away from the origin in the intermediate coordinates is instead separate from $w$ and its descendants, but remains nested in $v$ and its ancestors and separate from all other vertices. In either case, we obtain a nonflat bubble at a rescaling inequivalent to all selected rescalings. This proves \eqref{eq.edge-shells}.

Suppose now that \eqref{eq.edge-annuli} fails. By \eqref{eq.edge-shells}, we can choose $R_j \nearrow \infty$, $\delta_j \searrow 0$ and indices $k_j \to \infty$ such that the annuli with inner and outer radii
\begin{equation*}
	r^j = R_jr_w^{k_j}, \qquad \varrho^j = \delta_jr_v^{k_j}
\end{equation*}
have total curvature bounded away from zero, while $r^j/\varrho^j \to 0$ and the total curvature on their dyadic subannuli tends uniformly to zero. Since $\varrho^j \to 0$ and $x_w^{k_j} \to q$, the mean curvature energy on the outer balls tends to zero by \eqref{eq.moving-H}. Together with the quadratic area bound and the local total curvature bounds, this verifies the hypotheses of Lemma~\ref{lem.no-neck}, giving a contradiction.
\end{proof}

\subsection{Proof of the bubbling theorem}

\begin{proof}[Proof of Theorem~\ref{thm.main2}]
Fix $q \in \Qcal$ and its bubble tree from Section~\ref{subsec.bubble-tree}. For each nonroot vertex $v$, write $G_v$ for the full completed limiting immersion at $v$ and $\alpha^v$ for the corresponding limiting curvature measure. Proposition~\ref{prop.secondary-compactness} and Lemma~\ref{lem.bubble-energy} give the asserted properties of the nonflat limiting components. It remains to establish the energy identity.

We first show that for every edge $v \to w$,
\begin{equation}\label{eq.child-atom-energy}
	\alpha^v(\{p_{vw}\}) = \alpha^w(\RR^n),
\end{equation}
where at the root we set $\alpha^0 = (x \mapsto x-q)_*\alpha$, so that $\alpha^0(\{0\}) = a_q$ and $p_{0w_0} = 0$ for the unique child $w_0$ of the root. Indeed, by \eqref{eq.tree-edges}, for fixed $R,\delta > 0$ and sufficiently large $k$, we have
\begin{equation*}
	B_{Rr_w^k}(x_w^k) \subset B_{\delta r_v^k}(x_w^k).
\end{equation*}
Choosing $R$ and $\delta$ such that the corresponding limiting spheres carry no curvature mass, weak convergence in the coordinates of $v$ and $w$, together with \eqref{eq.tree-edges}, gives
\begin{equation*}
	\lim_{k \to \infty}\alpha^k(B_{\delta r_v^k}(x_w^k) \setminus B_{Rr_w^k}(x_w^k))
	= \alpha^v(B_\delta(p_{vw})) - \alpha^w(B_R).
\end{equation*}
Letting $\delta \searrow 0$ and then $R \nearrow \infty$, Lemma~\ref{lem.edge-shells} yields \eqref{eq.child-atom-energy}.

By Proposition~\ref{prop.secondary-compactness} and Lemma~\ref{lem.vertex-atoms}, the total mass of the curvature measure at each nonroot vertex $v$ is given by
\begin{equation*}
	\alpha^v(\RR^n) = E(G_v) + \sum_{w\text{ child of }v}\alpha^v(\{p_{vw}\})
	= E(G_v) + \sum_{w\text{ child of }v}\alpha^w(\RR^n),
\end{equation*}
where we used \eqref{eq.child-atom-energy} in the last equality. Summing over all nonroot vertices, all curvature measure masses cancel except that of the unique child $w_0$ of the root. Applying \eqref{eq.child-atom-energy} once more, we obtain
\begin{equation}\label{eq.atom-energy}
	a_q = \alpha^{w_0}(\RR^n) = \sum_{v \ne 0}E(G_v) = \sum_{v,\ell}E(G_{v,\ell}),
\end{equation}
where $G_{v,\ell}$ are the nonflat connected components of $G_v$. Relabelling these components as $G_{q,\ell}$, $1 \leq \ell \leq N_q$, proves the theorem at the concentration point $q$.

Since $\Qcal$ is locally finite and hence countable, we can perform the bubble extraction successively at all concentration points on nested subsequences. A diagonal subsequence then preserves the construction at every concentration point. Substituting \eqref{eq.atom-energy} into \eqref{eq.atomic-decomposition}, we obtain
\begin{equation}\label{eq.energy}
	\alpha^k \rightharpoonup \alpha = \jmath_*(\abs{A_\Ncal}^2\,d\mu_\Ncal) + \sum_{q \in \Qcal}\left(\sum_{\ell=1}^{N_q}E(G_{q,\ell})\right)\delta_q.
\end{equation}
All the convergence properties of Theorem~\ref{thm.main1} are preserved for this diagonal subsequence.
\end{proof}

\section{Geometric consequences of the energy identity}\label{sec.cor}

Here, we prove Corollaries~\ref{cor.concentration}, \ref{cor.density}, \ref{cor.lagrangian} and~\ref{cor.genus}, using the subsequence chosen in Theorem~\ref{thm.main2}.

\subsection{Concentration points and density bounds}

\begin{proof}[Proof of Corollary~\ref{cor.concentration}]
Proposition~\ref{prop.regular-compactness} identifies $\Qcal$ with the positive atom set of $\alpha$ and proves its local finiteness. By Theorem~\ref{thm.main2}, we have $a_q \geq 4\pi$ for every $q \in \Qcal$, and $a_q \geq 8\pi$ if $n = 3$. Summing the atomic masses gives \eqref{eq.atom-count} and its improvement in dimension three. The quadratic bound in \eqref{eq.selected-energy} passes to $\alpha(B_R)$ by local weak convergence and gives \eqref{eq.atom-growth}.
\end{proof}

We next compare densities before and after rescaling.

\begin{lemma}[Density comparison under rescaling]\label{lem.frame-density}
Let $\widehat\imath^k$ be proper smooth immersions of surfaces without boundary into an open set $U \subset \RR^n$, with area measures $\widehat\nu^k = (\widehat\imath^k)_*\widehat\mu^k \rightharpoonup \widehat\nu$ locally in $U$. Suppose that the density $\vartheta^2(\widehat\nu,p)$ exists and is finite at a point $p \in U$ and that
\begin{equation*}
	\lim_{\delta \searrow 0}\limsup_{k \to \infty}\int_{(\widehat\imath^k)^{-1}(B_\delta(p))}
	\abs{\vphantom{\vec{\widehat H}}\smash[t]{\vec{\widehat H}}\vphantom{H}^k}^2 \,d\widehat\mu^k  = 0.
\end{equation*}
Let $x^k \to p$ and $r^k > 0$ with $r^k \to 0$. Then every local weak limit $\nu$ of the area measures of the rescaled immersions $(\widehat\imath^k-x^k)/r^k$ satisfies
\begin{equation}\label{eq.frame-density}
	\nu(B_R) \leq \pi\vartheta^2(\widehat\nu,p)R^2, \qquad \text{for all }R > 0.
\end{equation}
\end{lemma}

\begin{proof}
For a proper smooth immersion $\imath$ without boundary near $\overline{B_\varrho(x)}$, write
\begin{equation*}
	A_x(t) = t^{-2}\mu(\imath^{-1}(B_t(x))), \qquad h_x(t) = \int_{\imath^{-1}(B_t(x))}\abs{\vec H}^2\,d\mu.
\end{equation*}
Applying the radial first variation identity \eqref{eq.puncture-monotonicity}, completing a square on the annulus and using Cauchy--Schwarz on the inner and outer balls gives, as in \cite[Section~1]{Simon1993},
\begin{equation*}
	A_x(\sigma) \leq A_x(\varrho) + \frac{h_x(\varrho)}{16} + \frac{1}{2}\sqrt{A_x(\varrho)h_x(\varrho)}
	+ \frac{1}{2}\sqrt{A_x(\sigma)h_x(\varrho)}.
\end{equation*}
Applying Young's inequality to both square-root terms yields, for every $0 < \eta < 1$,
\begin{equation*}
	(1-\eta)A_x(\sigma) \leq (1+\eta)A_x(\varrho) + \left(\frac{1}{16}+\frac{1}{8\eta}\right)h_x(\varrho).
\end{equation*}
Choosing $\eta = \varepsilon/(2+\varepsilon)$, we obtain, for every $\varepsilon > 0$,
\begin{equation}\label{eq.critical-area}
	A_x(\sigma) \leq (1+\varepsilon)A_x(\varrho) + C_\varepsilon h_x(\varrho),
	\qquad \text{for all } 0 < \sigma < \varrho.
\end{equation}
Initially established for regular radii, the estimate extends to all open balls by approximation from below.

Fix $R > 0$ and choose $\delta > 0$ such that $\overline{B_{2\delta}(p)} \subset U$ and $\widehat\nu(\partial B_\delta(p)) = 0$. For sufficiently large $k$, we have $Rr^k < \delta$ and $B_\delta(x^k) \subset B_{2\delta}(p)$. Since $x^k \to p$ and $\widehat\nu(\partial B_\delta(p)) = 0$, weak convergence gives $\widehat\nu^k(B_\delta(x^k)) \to \widehat\nu(B_\delta(p))$. Applying \eqref{eq.critical-area} to $\widehat\imath^k$ with centre $x^k$ and radii $Rr^k$ and $\delta$, and using lower semicontinuity of the area of open balls under weak convergence as $k \to \infty$, we obtain
\begin{equation*}
	\frac{\nu(B_R)}{R^2}
	\leq (1+\varepsilon)\frac{\widehat\nu(B_\delta(p))}{\delta^2}
	+ C_\varepsilon\limsup_{k \to \infty}\int_{(\widehat\imath^k)^{-1}(B_{2\delta}(p))}
	\abs{\vphantom{\vec{\widehat H}}\smash[t]{\vec{\widehat H}}\vphantom{H}^k}^2 \,d\widehat\mu^k.
\end{equation*}
Letting $\delta \searrow 0$ through such radii and then $\varepsilon \searrow 0$ proves \eqref{eq.frame-density}.
\end{proof}

\begin{lemma}[Densities of completed minimal components]\label{lem.bubble-density}
Let $G : \Sigma \to \RR^n$ be a connected completed minimal component of a secondary limit supplied by Proposition~\ref{prop.secondary-compactness}. Its area varifold is stationary. At a point $y$ with preimages of branch orders $b_1,\ldots,b_s$, where a regular point has order zero,
\begin{equation}\label{eq.fibre-density}
	\vartheta^2(G_*\mu_G,y) = \sum_{i=1}^s(b_i+1).
\end{equation}
Its density at infinity is a positive integer, independent of the centre. If $G$ is nonflat, then $\vartheta_\infty(G) \geq 2$, and in the equality case $G$ is an unbranched proper embedding.
\end{lemma}

\begin{proof}
\emph{Density at finite points.}
Stationarity of each completed component was established in Proposition~\ref{prop.secondary-compactness}. The branch expansion \eqref{eq.branch-expansion} gives area $\pi(b+1)s^2+o(s^2)$ near a preimage of order $b$. By properness, for sufficiently small $s$ the entire preimage of $B_s(y)$ lies in neighbourhoods of the finitely many preimages of $y$. Adding their contributions gives \eqref{eq.fibre-density}.

\emph{Density at infinity.}
The compactification and Gauss-map extension in the proof of Lemma~\ref{lem.bubble-energy} give finitely many punctured-disc ends with limiting tangent planes. There is at least one end, since a compact harmonic map into Euclidean space is constant. Shrinking the ends to avoid the finite branch set, we can apply the end argument of Jorge and Meeks \cite[Theorem~2]{JorgeMeeks1983} to each end. In particular, for each end $e$, the rescaled spherical sections converge in $C^1$ to a great circle in the limiting tangent plane with some multiplicity $m_e \in \NN$. Thus the length of the section at radius $s$, counted on the parametrising surface, is $2\pi m_e s(1+o(1))$, and the tangential gradient of the ambient distance to the origin has norm $1+o(1)$ there, uniformly as $s \to \infty$. By the coarea formula, the area of the portion of the end inside $B_R$ is $m_e\pi R^2+o(R^2)$. Consequently,
\begin{equation}\label{eq.end-density}
	\vartheta_\infty(G) = \sum_{\text{ends }e}m_e \in \NN.
\end{equation}
Independence of the centre follows from the inclusions $B_{R-\abs{y}}(0) \subset B_R(y) \subset B_{R+\abs{y}}(0)$.

\emph{The equality case of monotonicity.}
By stationarity, $\vartheta^2(G_*\mu_G,y) \leq \vartheta_\infty(G)$. If equality holds, the area ratio about $y$ is constant at all radii, so \eqref{eq.puncture-monotonicity} gives $(G-y)^\perp = 0$ on the regular part. For the tangent vector field $Y = G-y$, we then have $A(X,Y) = (D_XY)^\perp = 0$. In dimension two, minimality forces $A = 0$ wherever $Y \ne 0$. Since the preimages of $y$ and the branch points form a finite set, continuity gives flatness on the entire regular part. The regular part is connected, since only finitely many branch points have been removed, and hence its constant tangent plane contains the whole image.

Thus, for a nonflat component, the density at every finite point is \emph{strictly smaller} than the density at infinity. Since both are integers and the density at a regular image point is at least one, we have $\vartheta_\infty(G) \geq 2$. If $G$ is nonflat with $\vartheta_\infty(G) = 2$, the density at every finite point is therefore at most one. By \eqref{eq.fibre-density}, there are neither branch points nor repeated image points, and properness gives an embedding.
\end{proof}

\begin{proof}[Proof of Corollary~\ref{cor.density}]
By \eqref{eq.no-H-atom}, Lemma~\ref{lem.frame-density} applies to any secondary rescaling at $q \in \Qcal$, with $\widehat\nu = \nu_{-1}^\infty$. Writing $G$ for its full completed limiting immersion and using the same notation $\vartheta_\infty(G)$ for its density at infinity, Proposition~\ref{prop.secondary-compactness} and Lemma~\ref{lem.frame-density} give
\begin{equation*}
	(G_*\mu_G)(B_R) \leq \pi\vartheta(q)R^2.
\end{equation*}
Dividing by $\pi R^2$ and letting $R \to \infty$, monotonicity of the area ratios of the stationary components, monotone convergence and Lemma~\ref{lem.bubble-density} yield
\begin{equation*}
	\vartheta_\infty(G) = \sum_{G'\text{ component of }G}\vartheta_\infty(G') \leq \vartheta(q).
\end{equation*}
In particular, the number of limiting components is finite, and every nonflat component satisfies \eqref{eq.density-bubble}.

Since every $q \in \Qcal$ gives rise to at least one bubble by Theorem~\ref{thm.main2}, we obtain $\Qcal \subset \{q : \vartheta(q) \geq 2\}$. On a smooth embedded multiplicity-one tangent slice the spatial density is at most one, so $\Qcal = \emptyset$ and Theorem~\ref{thm.main1} gives the asserted strong convergence.

Suppose now that $\vartheta(q) = 2$. For each selected rescaling $v$, write $G_v$ for its full completed limiting immersion. The preceding density bound and Lemma~\ref{lem.bubble-density} imply that $G_v$ consists of exactly one connected component, which is nonflat and is an unbranched proper embedding with density two at infinity.

If two selected rescalings were nested, let $v$ denote the larger rescaling, $w$ the smaller one, and $p$ the limiting centre of $w$ in the coordinates of $v$. The mean curvature energy in these coordinates tends to zero on every compact set by \eqref{eq.moving-H} and scale invariance. Applying Lemma~\ref{lem.frame-density} to the rescaling at $w$ in the coordinates of $v$ and letting $R \to \infty$ gives
\begin{equation*}
	2 = \vartheta_\infty(G_w) \leq \vartheta^2((G_v)_*\mu_{G_v},p) \leq 1,
\end{equation*}
since $G_v$ is an unbranched proper embedding. This contradiction excludes nesting. As inequivalent rescalings are either nested or separate, the selected rescalings are pairwise separate.

If additionally $n = 3$, each embedded finite total curvature end has multiplicity one \cite[Theorem~2]{JorgeMeeks1983}, so \eqref{eq.end-density} gives exactly two ends. Schoen's classification of complete minimal surfaces with finite total curvature and two embedded ends shows that each bubble is a catenoid \cite[Proposition~1 and Theorem~3]{Schoen1983}. Its energy is $8\pi$, so the local energy identity gives \eqref{eq.catenoid-mass}.
\end{proof}

In dimension three, the argument does not exclude several separate catenoidal bubbles at a density-two concentration point. For related catenoid classifications, see \cite[Section~3]{ABCS2022} in minimal-surface bubbling and \cite[Lemma~4.2]{SSW2026} in Willmore theory. Here the bound on a bubble's area growth comes from the spatial density at its concentration point.

\subsection{Lagrangian bubbles}

\begin{proof}[Proof of Corollary~\ref{cor.lagrangian}]
Fix a bubble $G : \Sigma \to \mathbb{C}^2$ at $q$. By Theorem~\ref{thm.main2} and Corollary~\ref{cor.density}, it is a connected complete proper unbranched minimal embedding with finite total curvature and
\begin{equation*}
	\vartheta_\infty(G) = 2.
\end{equation*}
Stationary monotonicity and independence of the density at infinity from the centre therefore give
\begin{equation*}
	\mu_G\bigl(G^{-1}(B_R(x))\bigr) \leq 2\pi R^2, \qquad\text{for every }x \in \mathbb{C}^2\text{ and }R>0.
\end{equation*}
In particular, $G$ has bounded area ratios.

We first verify that the Lagrangian condition passes to the bubble. Translations and dilations preserve this condition, so every rescaled immersion producing $G$ is Lagrangian. In each convergence chart away from the finite exceptional set, write these immersions as $f_k$, with limit $f$. Strong $W^{2, 2}_{\mathrm{loc}}$ convergence implies strong $L^4_{\mathrm{loc}}$ convergence of their first derivatives. Since $\omega_0$ has constant coefficients, we obtain
\begin{equation*}
	f_k^*\omega_0 \longrightarrow f^*\omega_0, \qquad\text{strongly in }L^2_{\mathrm{loc}}.
\end{equation*}
The left-hand side vanishes. Thus $G^*\omega_0 = 0$ away from the exceptional points, and smoothness of the completed embedding extends this equality across them.

Let $J_0$ be the standard complex structure. Locally, the Lagrangian angle $\theta$ satisfies $\vec H_G = J_0 \nabla \theta$. Minimality implies $d\theta = 0$. Hence the circle-valued Lagrangian phase is locally constant and, since $\Sigma$ is connected, globally constant. Thus $G$ is special Lagrangian. 

The algebraicity and blow-down results of Lambert--Lotay--Schulze \cite[Proposition~6.1, Lemma~6.2 and Proposition~6.3]{LambertLotaySchulze2021} show that, after a hyperk\"ahler rotation, $G(\Sigma)$ is an irreducible algebraic curve whose degree is its density at infinity. Its degree is therefore two, and its blow-down consists of two planes counted with multiplicity. Their classification \cite[Theorem~6.8]{LambertLotaySchulze2021} now gives exactly two nonflat possibilities: a two-ended quadratic surface of total curvature $8\pi$, or a parabolic surface of total curvature $4\pi$. Both have genus zero. The flat alternative in that theorem is excluded because $G$ is nonflat.

We spell out the Euclidean model identifications. In the complex structure in which a two-ended model is holomorphic, a translation puts it in the form
\begin{equation*}
	\{z \in \mathbb{C}^2 : \ell_1(z)\ell_2(z) = c\}, \qquad c\neq0, 
\end{equation*}
where $\ell_1, \ell_2$ are independent complex-linear forms, with their phases chosen in the normalisation of \cite[Examples~2.22 and~2.24]{LambertLotaySchulze2021}. Real nonzero $c$ then gives the exact members of the Lawlor 
family. The scalar rotation $z \mapsto e^{i\tau}z$ is an orthogonal transformation and sends the constant $c$ to $e^{2i\tau}c$. Choosing $\tau$ to make this constant real shows that every two-ended model is congruent to a Lawlor neck. This rotation need not preserve the original symplectic form $\omega_0$.

The parabolic models, in suitable orthonormal complex coordinates for the rotated complex structure, are
\begin{equation*}
	\{(cz, z^2) : z \in \mathbb{C}\}, \qquad c \in \mathbb{C} \setminus \{0\}, 
\end{equation*}
as in \cite[Example~2.23]{LambertLotaySchulze2021}. A diagonal unitary transformation makes $c$ real and positive. Dilation by $c^{-2}$ and the change of parameter $u = z/c$ then give $(u, u^2)$. Hyperk\"ahler rotation does not change the Euclidean metric, so this also proves the claimed Euclidean similarity in the original ambient space.

Finally, counting the bubbles of the two types and applying the energy identity in Theorem~\ref{thm.main2} gives \eqref{eq.lagrangian-mass}.
\end{proof}

\subsection{Gaussian-weighted curvature identity}

To pass from the local energy identity to the Gaussian identity, we control the curvature at infinity using Lemma~\ref{lem.weighted-GB}. Recall from \eqref{eq.weighted-residual} that $w(x) = e^{-\abs{x}^2/4}$ and
\begin{equation*}
	d^k = \int_\Mcal w(\imath^k)\abs{\mathcal R^k}^2\,d\mu^k \to 0.
\end{equation*}

\begin{proposition}[Weighted curvature bound and uniform tails]
For the selected slices, we have
\begin{equation}\label{eq.weighted-A}
	\int_{\RR^n} w\,d\alpha^k \leq C(d^k + g(\Mcal) + D).
\end{equation}
Moreover, for every $R \geq 2$,
\begin{equation}\label{eq.gaussian-tail}
	\int_{\abs{x} \geq 2R} w\,d\alpha^k \leq Cd^k + C(g(\Mcal) + D)e^{-R^2/8}.
\end{equation}
In particular,
\begin{equation}\label{eq.gaussian-tight}
	\lim_{R \nearrow \infty}\limsup_{k \to \infty}\int_{\abs{x} \geq R} w\,d\alpha^k = 0.
\end{equation}
\end{proposition}

\begin{proof}
Write $\nu^k = (\imath^k)_*\mu^k$ for the area measures of the normalised immersions. The quadratic area bound, by summation over unit-width annuli, gives
\begin{equation*}
	\int_{\RR^n}(1+\abs{x}^2)e^{-\abs{x}^2/8}\,d\nu^k(x) \leq CD.
\end{equation*}
Consequently, for every $R \geq 0$,
\begin{equation}\label{eq.moment-tail}
	\int_{\abs{x} \geq R}(1+\abs{x}^2)w(x)\,d\nu^k(x) \leq CD e^{-R^2/8}.
\end{equation}

As in Section~\ref{subsec.bubble-tree}, choose a smooth radial nonincreasing cutoff function $0 \leq \eta \leq 1$, equal to one on $B_1$ and zero outside $B_2$, and set $\eta_L(x) = \eta(x/L)$. We apply Lemma~\ref{lem.weighted-GB} with $\varepsilon = 1/2$ and $\phi = wu^2$. To obtain the global weighted curvature bound, we choose $u = \eta_L$ with $L \geq 2$. To estimate the curvature at infinity, we choose $u = (1-\eta_R)\eta_L$ with $R \geq 2$ and $L \geq 2R$. In both cases, we will eventually let $L \nearrow \infty$. In the first case set $S = \RR^n$, and in the second case set $S = \RR^n \setminus B_R$. In both cases $\phi$ vanishes outside $S$, the derivatives of $u$ are uniformly bounded and supported away from the origin, and $0 \leq u \leq 1$. Using $Dw = -xw/2$, we obtain
\begin{equation*}
	\frac{\abs{D\phi}^2}{\phi} + \frac{\abs{D\phi}}{\abs{x}} \leq C(1+\abs{x}^2)w
\end{equation*}
on $S$, with the quotient convention of Lemma~\ref{lem.weighted-GB}. Moreover, since $\vec H^k = \mathcal R^k - \frac{1}{2}(\imath^k)^\perp$, we have
\begin{equation*}
	\int_\Mcal \phi(\imath^k)\abs{\vec H^k}^2\,d\mu^k \leq 2d^k + \frac{1}{2}\int_S \abs{x}^2 w(x)\,d\nu^k(x).
\end{equation*}
The weighted Gauss--Bonnet estimate therefore gives
\begin{equation}\label{eq.gaussian-cutoff}
	\int_{\RR^n}\phi\,d\alpha^k \leq Cd^k + Cg(\Mcal)\norm{\phi}_\infty + C\int_S(1+\abs{x}^2)w(x)\,d\nu^k(x).
\end{equation}

For $u = \eta_L$, we have $\norm{\phi}_\infty \leq 1$. Applying \eqref{eq.moment-tail} with $R = 0$ and letting $L \nearrow \infty$ in \eqref{eq.gaussian-cutoff} proves \eqref{eq.weighted-A} by Fatou's lemma.

For $u = (1-\eta_R)\eta_L$, we have $\norm{\phi}_\infty \leq e^{-R^2/4}$. Applying \eqref{eq.moment-tail} and letting $L \nearrow \infty$ in \eqref{eq.gaussian-cutoff} proves \eqref{eq.gaussian-tail}, since $\eta_R = 0$ outside $B_{2R}$. Finally, \eqref{eq.gaussian-tight} follows from $d^k \to 0$.
\end{proof}

\begin{proof}[Proof of the Gaussian identity in Corollary~\ref{cor.genus}]
The local weak convergence $\alpha^k \rightharpoonup \alpha$ gives $w\alpha^k \rightharpoonup w\alpha$ locally. By \eqref{eq.weighted-A}, these measures have uniformly bounded total mass, and hence $\int_{\RR^n}w\,d\alpha < \infty$. For the cutoffs $\eta_R$ from the preceding proof, we have
\begin{equation*}
	\int_{\RR^n}w\eta_R\,d\alpha^k \to \int_{\RR^n}w\eta_R\,d\alpha.
\end{equation*}
The uniform tail estimate \eqref{eq.gaussian-tight} allows us to let $R \nearrow \infty$, obtaining convergence of the total masses. Integrating the measure identity \eqref{eq.energy} against $w$ therefore gives
\begin{equation*}
	\lim_{k \to \infty}\int_{\RR^n}w\,d\alpha^k = \int_\Ncal w(\jmath)\abs{A_\Ncal}^2\,d\mu_\Ncal + \sum_{q \in \Qcal}w(q)\sum_{\ell=1}^{N_q}E(G_{q,\ell}).
\end{equation*}
This proves \eqref{eq.gaussian}, including the finiteness of all its terms.
\end{proof}

\subsection{The genus inequality}

\begin{proof}[Proof of the genus inequality in Corollary~\ref{cor.genus}]
Recall that if $S_1,\ldots,S_m$ are pairwise disjoint compact subsurfaces of an orientable surface $M$, then $\sum_i g(S_i) \leq g(M)$. Moreover, removing a locally finite set of points does not change the genus of a surface. Indeed, any compact subsurface can be modified to avoid these points by slightly perturbing its boundary if necessary and removing finitely many small discs, without changing its genus.

By properness and Lemma~\ref{lem.completion}, the preimages of the concentration points are locally finite in $\Ncal$ and in the completed bubble domains. We can therefore choose compact subsurfaces of $\Ncal$ and of finitely many bubble domains avoiding the preimages of their respective concentration points.

For sufficiently large $k$, all these subsurfaces can be embedded disjointly into $\Mcal$. In fact, the embeddings at the original scale are given by Definition~\ref{def.convergence}, and their images under $\imath^k$ stay a positive distance from the chosen concentration points. The corresponding images of the embedded bubble subsurfaces, on the other hand, lie in shrinking balls about these points. At each concentration point, disjointness of the embeddings follows from Lemma~\ref{lem.disjoint-cores}.

Applying the topological inequality above and taking the supremum over the compact subsurfaces and finite collections of bubbles gives \eqref{eq.genus}. The bound on the number of bubbles of positive genus follows immediately.
\end{proof}

\appendix
\section{Examples of higher-multiplicity tangent flows and bubbling}\label{sec.examples}

The proof of Ilmanen's multiplicity-one conjecture by Bamler--Kleiner \cite{BamlerKleiner2024} applies to mean curvature flows of closed embedded surfaces in $\RR^3$. In this appendix, we discuss several examples illustrating the necessity of the embeddedness and codimension assumptions. In particular, in higher codimension there exist mean curvature flows of closed connected embedded surfaces whose tangent flows at the first singular time have arbitrarily large multiplicity. We also illustrate that higher multiplicity of a tangent flow need not imply concentration of total curvature, and give an explicit Lagrangian neck pinch for which bubbling occurs. We start with two examples that are due to Ilmanen.

\begin{example}[Immersed surfaces in codimension one and two]
In \cite[Example~1]{Ilmanen2026}, Ilmanen considers a planar immersed curve shortening flow $\{\gamma_t\}_{t \in [0, T)}$ that develops a cusp singularity at $(y, T)$, see \cite{Angenent1991, AngenentVelazquez1995}. For such a singularity, the tangent flow is a straight line with multiplicity two. Taking the product with a line, we obtain a mean curvature flow
\begin{equation*}
	M_t = \gamma_t \times \RR \subset \RR^3.
\end{equation*}
The tangent flow at $(y, 0, T)$ is then a flat plane with multiplicity two. There is no concentration of total curvature in this example. Indeed, translation invariance in the direction of the line factor implies that the limiting curvature measure $\alpha$ cannot have any atoms. Hence $\Qcal = \emptyset$. The same argument applies more generally to any product of a planar or higher-codimensional curve shortening flow with a line, provided that the hypotheses of Theorem~\ref{thm.main1} are satisfied.

Alternatively, taking the product with a shrinking circle, we obtain a \emph{closed} mean curvature flow immersed in $\RR^4$,
\begin{equation*}
	M_t = \gamma_t \times \mathbb{S}^1\Big(\sqrt{2(S-t)}\Big), \qquad 0 \leq t < \min\{S,T\}.
\end{equation*}
Depending on the extinction time $S$ of the circle, we obtain different tangent flows at the first singular time. If $S < T$, the tangent flow at a singly covered point of $\gamma_S \times \{0\}$ is a shrinking cylinder with multiplicity one, whereas at the transverse double point of $\gamma_S$ we obtain two shrinking cylinders intersecting along a common circle. If $S = T$, the tangent flow at $(y,0,T)$ is a shrinking cylinder with multiplicity two. Finally, if $S > T$, the circle factor is still regular at time $T$ and the tangent flow at any point of $\{y\} \times \mathbb{S}^1(\sqrt{2(S-T)})$ is again a flat plane with multiplicity two.
\end{example}

\begin{example}[Loss of embeddedness in higher codimension]
In \cite[Example~2]{Ilmanen2026}, Ilmanen describes how to obtain a tangent flow with multiplicity two from two initially disjoint curves in $\RR^3$ that meet tangentially under curve shortening flow. To get an explicit construction, consider the family of helices parametrised by
\begin{equation*}
	\gamma_t(s) = (a(t)\cos s, a(t)\sin s, s), \qquad s \in \RR,
\end{equation*}
where $a(t) > 0$. Since $\abs{\partial_s \gamma_t}^2 = 1 + a(t)^2$ is independent of $s$, the curve shortening flow equation is equivalent to
\begin{equation*}
	a'(t) = -\frac{a(t)}{1 + a(t)^2}.
\end{equation*}
In particular, $a(t)$ is strictly decreasing. Choosing $a(0) \in (1, 2)$, there exists a finite time $T > 0$ such that $a(T) = 1$.
Now consider the stationary straight line $L = \{(1, s, s) : s \in \RR\}$. For $t < T$, an intersection of $\gamma_t$ with $L$ would require
\begin{equation*}
	a(t)\cos s = 1, \qquad a(t)\sin s = s.
\end{equation*}
These equations imply that $s^2 = a(t)^2 - 1 < 3$ and $\sin s - s \cos s = 0$. Since the function $s \mapsto \sin s - s \cos s$ is strictly increasing on $(0, \pi)$ and odd, we must have $s = 0$, which in turn implies $a(t) = 1$, a contradiction. At time $T$, however, the helix and the line meet at $p = (1, 0, 0)$ and have the same tangent line there. It follows that
\begin{equation*}
	M_t = (\gamma_t \cup L) \times \RR \subset \RR^4
\end{equation*}
defines an embedded mean curvature flow for $t < T$ whose tangent flow at $(p, 0, T)$ is a static plane with multiplicity two.
Note that here the second fundamental form remains uniformly bounded as $t \nearrow T$. Hence, unlike the previous example, this is not a curvature singularity of the immersed mean curvature flow, but merely a loss of embeddedness. In particular, the flow can be continued beyond time $T$ as an immersed flow.
\end{example}

In the following examples, genuine finite-time singularities form.

\begin{example}[The Whitney sphere]
Recall that the Whitney immersion $W : \mathbb{S}^2 \to \mathbb{C}^2 \cong \RR^4$ is given by
\begin{equation*}
	W(x_1, x_2, x_3) = \frac{1 + ix_1}{1 + x_1^2}(x_2, x_3).
\end{equation*}
This defines a Lagrangian immersion with precisely one double point, corresponding to the north and south poles of $\mathbb{S}^2$. Viana \cite{Viana2021} proved that the (Lagrangian) mean curvature flow starting at the Whitney sphere collapses to the origin in finite time and that the tangent flow at the singularity is a static Lagrangian plane with multiplicity two. The singularity is of Type~II. Savas-Halilaj--Smoczyk \cite{SavasHalilajSmoczyk2019} showed that a Type~II rescaling instead yields the product of a grim reaper curve with a straight line. This example also illustrates the distinction between the central blow-up procedure considered in this article and rescalings at the scale of the maximum curvature near a Type~II singularity. While the former yields a self-shrinker, which in this example is a plane with multiplicity two, the latter need not yield a self-shrinker or a minimal surface.
\end{example}

\begin{example}[Closed embedded surfaces with arbitrarily large multiplicity]

Using the ancient curve shortening flows constructed by Altschuler--Altschuler--Angenent--Wu \cite[Section~3]{AAAW2013} and subsequently studied by Stryker--Sun \cite[Section~2]{StrykerSun2019}, one can construct closed connected embedded surfaces in $\RR^6$ whose tangent flows at the first singular time have arbitrarily large multiplicity. We quickly review their construction for completeness. Let $2 \leq p < q$ be coprime integers and consider the family of curves $\gamma_t : \mathbb{S}^1 \to \mathbb{C}^2 \cong \RR^4$ given by
\begin{equation*}
	\gamma_t(\theta) = (a(t)e^{ip \theta}, b(t)e^{iq \theta}),
\end{equation*}
where $a(t), b(t) > 0$. Note that the curves are embedded since $p$ and $q$ are coprime. Moreover,
\begin{equation*}
	\abs{\partial_\theta \gamma_t}^2 = p^2a(t)^2 + q^2b(t)^2
\end{equation*}
is independent of $\theta$. Hence the curve shortening flow reduces to the system of ordinary differential equations
\begin{equation*}
	a' = -\frac{p^2a}{p^2a^2 + q^2b^2}, \qquad b' = -\frac{q^2b}{p^2a^2 + q^2b^2}.
\end{equation*}
In particular,
\begin{equation*}
	\frac{b'}{b} = \frac{q^2}{p^2} \cdot \frac{a'}{a}, \qquad \frac{d}{dt}(a^2 + b^2) = -2.
\end{equation*}
Integrating these equations and normalising the extinction time to zero, we obtain
\begin{equation*}
	b = Ca^{q^2/p^2}, \qquad a^2 + C^2a^{2q^2/p^2} = -2t,
\end{equation*}
where $C > 0$. The latter equation uniquely determines a positive smooth function $a(t)$ for all $t < 0$, and hence gives an ancient solution to curve shortening flow.

Since $q > p$, we have $b(t)/a(t) \to 0$ as $t \nearrow 0$. It follows that
\begin{equation*}
	\frac{a(t)}{\sqrt{-t}} \to \sqrt{2}, \qquad \frac{b(t)}{\sqrt{-t}} \to 0.
\end{equation*}
Consequently, the rescaled curves converge smoothly as parametrised curves,
\begin{equation*}
	\frac{\gamma_t(\theta)}{\sqrt{-t}} \to (\sqrt{2}e^{ip \theta}, 0).
\end{equation*}
The tangent flow at the singularity is thus a shrinking circle with multiplicity $p$, as observed in \cite[Proposition~2.2]{StrykerSun2019}.

Taking the product of this curve shortening flow with a shrinking circle in an orthogonal two-plane, we obtain a mean curvature flow of embedded tori in $\mathbb{C}^3 \cong \RR^6$, parametrised by
\begin{equation*}
	\imath_t(\theta, \varphi) = (a(t)e^{ip \theta}, b(t)e^{iq \theta}, \sqrt{-2t}e^{i \varphi}).
\end{equation*}
For every $t < 0$, the map $\imath_t$ is an embedding of $\mathbb{S}^1 \times \mathbb{S}^1$. As $t \nearrow 0$, the surface collapses to the origin and
\begin{equation*}
	\frac{\imath_t(\theta, \varphi)}{\sqrt{-t}} \to (\sqrt{2}e^{ip \theta}, 0, \sqrt{2}e^{i \varphi})
\end{equation*}
smoothly. Thus the unique tangent flow at the singularity is a shrinking Clifford torus with multiplicity $p$. These singularities are of Type~I. Moreover, since the limiting parametrisation of the rescaled surfaces is a smooth immersion, their curvature measures converge without any loss of total curvature. In particular, $\Qcal = \emptyset$, even though the multiplicity of the tangent flow can be arbitrarily large. 

Similarly, taking the product with a straight line rather than a shrinking circle gives a complete connected embedded mean curvature flow in $\RR^5$,
\begin{equation*}
	M_t = \gamma_t \times \RR,
\end{equation*}
whose tangent flow at every point of the singular line is a shrinking cylinder with multiplicity $p$. Again, there is no concentration of total curvature along the central blow-up sequence.
\end{example}

\begin{example}[Bubbling in Lagrangian mean curvature flow]\label{ex.lagrangian}
We conclude with an explicit initial surface whose mean curvature flow exhibits bubbling along the selected slices, even though the limiting parametrisation has no branch points. Consider the embedded Lagrangian cylinder
\begin{equation*}
	F_0(s, \varphi) = \gamma_0(s)(\cos\varphi, \sin\varphi) \in \mathbb{C}^2, \qquad \gamma_0(s) = e^{-i\pi/8}(s + i)^{3/4}, \qquad (s, \varphi) \in \RR \times \mathbb{S}^1, 
\end{equation*}
where the power is defined using $\arg(s + i) \in (0, \pi)$. Its Lagrangian angle is
\begin{equation*}
	\theta_0(s) = \arg\bigl(\gamma_0(s)\gamma_0'(s)\bigr) = \tfrac12\arg(s + i)-\tfrac\pi4 \in (-\tfrac\pi4, \tfrac\pi4).
\end{equation*}
Thus $F_0$ is almost calibrated. It has genus zero and two graphical planar ends, and satisfies the quadratic area bound \eqref{eq.area-bound}. The two ends of its profile curve make an angle of $3\pi/4$. Let $\imath_t$ be the $O(2)$-equivariant Lagrangian mean curvature flow starting from $F_0$, obtained by evolving its profile curve. By Wood's results \cite[Theorems~4.5, 4.7 and~4.11]{Wood2024}, it develops a finite-time singularity at the origin. On every compact time interval before the first singular time, the flow has uniformly bounded curvature and hence bounded normal velocity. Together with properness of the initial immersion, this implies space-time properness of the flow. Its unique tangent flow at the singularity is the static union $P_1 \cup P_2$ of two transverse special Lagrangian planes, each with multiplicity one. In particular, the limiting parametrisation is unbranched: by the branch expansion~\eqref{eq.branch-expansion}, a branch point of positive order would contribute multiplicity at least two along a single tangent plane, which is incompatible with the two transverse multiplicity-one planes.

For any subsequence selected at this singularity as in Theorems~\ref{thm.main1} and~\ref{thm.main2}, we claim that $\Qcal = \{0\}$. By Corollary~\ref{cor.density}, it suffices to show that $\Qcal$ is non-empty. Suppose, to the contrary, that $\Qcal = \emptyset$. Then the limiting parametrisation consists of the disjoint union of two planes. Since the convergence in Definition~\ref{def.convergence} accounts for all sheets, the preimage of a sufficiently small ball centred at the origin must, for all sufficiently large indices, be contained in the union of two disjoint embedded discs in the cylinder $\RR \times \mathbb{S}^1$. On the other hand, this preimage is non-empty by convergence of the area measures and, by equivariance, contains the entire orbit circle through each of its points. By connectedness, any such orbit circle must lie entirely in one of the two discs and hence be contractible in the cylinder, contradicting the fact that orbit circles are essential in $\RR \times \mathbb{S}^1$. This proves the claim.

Theorem~\ref{thm.main2} therefore supplies at least one nonflat complete minimal bubble at the origin. Since the limiting planes are flat, the curvature measures of the normalised slices satisfy
\begin{equation*}
	\alpha^k \rightharpoonup a_0\delta_0, \qquad a_0\geq4\pi.
\end{equation*}
Thus curvature concentration and bubbling occur in an actual mean curvature flow, although its tangent flow has an unbranched parametrisation.
\end{example}

\section{An elementary proof of the conformal factor estimate}\label{app.conformal-factor}

We prove Lemma~\ref{lem.conformal-factor} by rotating the tangent frame into a Coulomb frame, as in \cite[Chapter~5]{Helein2002}, and using the following form of Wente's inequality, for which we give an elementary proof. Derivatives and function-space norms below are Euclidean; the norm of the second fundamental form uses the induced metric. We use the sign convention $\Delta = \partial_1^2 + \partial_2^2$ for the Euclidean Laplacian.

\begin{lemma}[Wente's inequality on a disc]
Let $a, b \in C^\infty(\overline{\Disc}_r;\RR^m)$ and write
\begin{equation*}
	J(a^\beta, b^\beta)
	= \partial_1a^\beta\partial_2b^\beta
	- \partial_2a^\beta\partial_1b^\beta.
\end{equation*}
The unique smooth solution $v$ of
\begin{equation*}
	-\Delta v = \sum_{\beta = 1}^m J(a^\beta, b^\beta)
	\qquad\text{in }\Disc_r, \qquad v = 0\quad\text{on }\partial\Disc_r
\end{equation*}
satisfies
\begin{equation}\label{eq.wente-disc}
	\norm{v}_{L^\infty(\Disc_r)} \leq \frac{1}{2\pi}
	\norm{Da}_{L^2(\Disc_r)}\norm{Db}_{L^2(\Disc_r)}.
\end{equation}
\end{lemma}

\begin{proof}
The Dirichlet Green function for $-\Delta$ on $\Disc_r$ with singularity at the origin is $(2\pi)^{-1}\log(r/\abs{z})$. In polar coordinates $(\varrho, \varphi)$, define
\begin{equation*}
	F(\varrho) = \int_0^{2\pi}
	\langle a(\varrho, \varphi), b_\varphi(\varrho, \varphi)\rangle
	\,d\varphi.
\end{equation*}
Differentiating and integrating by parts in $\varphi$, we obtain
\begin{equation*}
	F'(\varrho) = \int_0^{2\pi}
	\big(\langle a_\varrho, b_\varphi\rangle
	- \langle a_\varphi, b_\varrho\rangle\big)\,d\varphi.
\end{equation*}
In polar coordinates, we have
\begin{equation*}
	\sum_{\beta = 1}^m J(a^\beta, b^\beta) = \frac{1}{\varrho} 
	\big(\langle a_\varrho, b_\varphi\rangle - \langle a_\varphi, b_\varrho\rangle\big).
\end{equation*}
Consequently, the Green formula and integration by parts in $\varrho$ give
\begin{equation*}
	v(0) = \frac{1}{2\pi}\int_0^r\log(r/\varrho)F'(\varrho)\,d\varrho 
	= \frac{1}{2\pi}\int_0^r\frac{1}{\varrho} \int_0^{2\pi} \langle a - \overline a(\varrho), b_\varphi\rangle \, d\varphi\, d\varrho,
\end{equation*}
where $\overline a(\varrho)$ is the mean of $a$ on the circle of radius $\varrho$. The boundary term at zero vanishes because $F(\varrho) = O(\varrho^2)$, as seen by replacing $a$ with $a - a(0)$ in $F$.

Using the Poincar\'e inequality on the unit circle,
\begin{equation*}
	\int_0^{2\pi}\abs{a - \overline a(\varrho)}^2\,d\varphi
	\leq \int_0^{2\pi}\abs{a_\varphi}^2\,d\varphi,
\end{equation*}
and applying Cauchy--Schwarz first in $\varphi$ and then in $\varrho$, we obtain
\begin{equation*}
	\abs{v(0)} \leq \frac{1}{2\pi} \left(\int_0^r\int_0^{2\pi} \frac{\abs{a_\varphi}^2}{\varrho}\,d\varphi\,d\varrho\right)^{1/2}
	\left(\int_0^r\int_0^{2\pi} \frac{\abs{b_\varphi}^2}{\varrho}\,d\varphi\,d\varrho\right)^{1/2}
	\!\! \leq \frac{1}{2\pi} \norm{Da}_{L^2(\Disc_r)}\norm{Db}_{L^2(\Disc_r)}.
\end{equation*}
To extend the estimate at the origin to the whole disc, choose for any $p \in \Disc_r$ an orientation-preserving conformal automorphism $\Phi$ of $\Disc_r$ with $\Phi(0) = p$. The Laplacian and the Jacobians both transform by $\abs{\Phi'}^2$, so $v\circ\Phi$ solves the corresponding Dirichlet problem for $a\circ\Phi$ and $b\circ\Phi$. Conformal invariance of their Dirichlet energies then gives \eqref{eq.wente-disc} at $p$.
\end{proof}

\begin{proof}[Proof of Lemma~\ref{lem.conformal-factor}]
For $0 < s < R$, solve the Dirichlet problem
\begin{equation*}
	-\Delta v_s = Ke^{2u}\quad\text{in }\Disc_s,
	\qquad v_s = 0\quad\text{on }\partial\Disc_s.
\end{equation*}
Then $h_s = u - v_s$ is harmonic by the Liouville equation $-\Delta u = Ke^{2u}$, and both functions are smooth up to $\partial\Disc_s$. For the standard orientation $dx_1\wedge dx_2$, we use the Hodge star $*dx_1 = dx_2$ and $*dx_2 = -dx_1$. The positively oriented orthonormal tangent frame
\begin{equation*}
	e_1 = e^{-u}\partial_1f, \qquad
	e_2 = e^{-u}\partial_2f
\end{equation*}
has connection form
\begin{equation*}
	\omega_{12} = \langle de_1, e_2\rangle
	= -\partial_2u\,dx_1 + \partial_1u\,dx_2 = *du.
\end{equation*}
Since $h_s$ is harmonic, $d(*dh_s) = 0$, so simple connectedness of the disc gives a smooth function $\theta_s$ with $d\theta_s = -{*}dh_s$. Rotate the tangent frame by setting
\begin{equation*}
	E_1 = \cos\theta_s\,e_1 + \sin\theta_s\,e_2,
	\qquad
	E_2 = -\sin\theta_s\,e_1 + \cos\theta_s\,e_2.
\end{equation*}
The connection form of this new frame is
\begin{equation*}
	\omega_{12}^{(s)} = \langle dE_1, E_2\rangle
	= \omega_{12} + d\theta_s = *dv_s.
\end{equation*}
Taking the exterior derivative gives
\begin{equation*}
	\Delta v_s\,dx_1\wedge dx_2
	= d\omega_{12}^{(s)}
	= -\sum_{\beta = 1}^n dE_1^\beta\wedge dE_2^\beta,
\end{equation*}
and hence
\begin{equation*}
	-\Delta v_s = \sum_{\beta = 1}^n J(E_1^\beta, E_2^\beta).
\end{equation*}

The tangential parts of $dE_1$ and $dE_2$ are $\omega_{12}^{(s)} E_2$ and $-\omega_{12}^{(s)} E_1$, respectively. Identifying tangent vectors with their images under $Df$, their normal derivatives are given by
\begin{equation*}
	(\partial_i E_j)^\perp = e^u A(e_i, E_j).
\end{equation*}
Since both $(e_1, e_2)$ and $(E_1, E_2)$ are orthonormal frames, summing the squares of the tangential and normal parts gives
\begin{equation}\label{eq.rotated-frame-energy}
	\abs{DE_1}^2 + \abs{DE_2}^2
	= 2\abs{Dv_s}^2 + e^{2u}\abs{A}^2.
\end{equation}

Writing $E_s = \int_{\Disc_s}\abs{A}^2\,d\mu_g$, Wente's inequality and \eqref{eq.rotated-frame-energy} now yield
\begin{equation*}
	\norm{v_s}_{L^\infty(\Disc_s)} \leq \frac{1}{2\pi} \norm{DE_1}_{L^2(\Disc_s)}\norm{DE_2}_{L^2(\Disc_s)}
	\leq \frac{1}{2\pi} \left(\norm{Dv_s}_{L^2(\Disc_s)}^2 + \frac{E_s}{2}\right).
\end{equation*}
Testing $-\Delta v_s = Ke^{2u}$ with $v_s$ and using $\abs{K} \leq \frac{1}{2}\abs{A}^2$ from the Gauss equation gives
\begin{equation*}
	\int_{\Disc_s}\abs{Dv_s}^2\,dz
	= \int_{\Disc_s}v_s K\,d\mu_g
	\leq \frac{E_s}{2}\norm{v_s}_{L^\infty(\Disc_s)}.
\end{equation*}
Combining these estimates and using $E_s \leq E \leq \pi/2$ gives
\begin{equation*}
	\norm{v_s}_{L^\infty(\Disc_s)}
	\leq \frac{E_s}{4\pi - E_s}
	\leq \frac{E_s}{2\pi}.
\end{equation*}
The gradient estimate then gives
\begin{equation*}
	\norm{Dv_s}_{L^2(\Disc_s)}
	\leq \frac{E_s}{2\sqrt{\pi}}.
\end{equation*}

Extend $v_s$ by zero to $\Disc_R$. Along a sequence $s \nearrow R$, the uniform bounds give weak convergence in $W^{1, 2}_0(\Disc_R)$ and weak star convergence in $L^\infty(\Disc_R)$ to the same function $v$. Passing to the limit against compactly supported test functions gives
\begin{equation*}
	-\Delta v = Ke^{2u}
	\qquad\text{in }\Disc_R
\end{equation*}
in distributions. Thus $h = u - v$ is harmonic and, by weak lower semicontinuity,
\begin{equation*}
	\norm{v}_{L^\infty(\Disc_R)} + \norm{Dv}_{L^2(\Disc_R)} \leq \left(\frac{1}{2\pi} + \frac{1}{2\sqrt{\pi}}\right)E.\qedhere
\end{equation*}
\end{proof}

\bibliographystyle{abbrv}
\begingroup
\interlinepenalty=10000
\bibliography{buzangu-new}

\begin{thebibliography}{10}

\bibitem{Allard1972}
W.~K. Allard.
\newblock On the first variation of a varifold.
\newblock {\em Ann. of Math. (2)}, 95(3):417--491, 1972.
\newblock
  \href{https://doi.org/10.2307/1970868}{\nolinkurl{doi:10.2307/1970868}}.

\bibitem{AAAW2013}
D.~J. Altschuler, S.~J. Altschuler, S.~B. Angenent, and L.~F. Wu.
\newblock The zoo of solitons for curve shortening in {$\mathbb{R}^n$}.
\newblock {\em Nonlinearity}, 26(5):1189--1226, 2013.

\bibitem{ABCS2022}
L.~Ambrozio, R.~Buzano, A.~Carlotto, and B.~Sharp.
\newblock Geometric convergence results for closed minimal surfaces via
  bubbling analysis.
\newblock {\em Calc. Var. Partial Differential Equations}, 61(1), 2022.
\newblock Paper No. 25.
  \href{https://doi.org/10.1007/s00526-021-02135-x}{\nolinkurl{doi:10.1007/s00526-021-02135-x}}.

\bibitem{Anderson1990}
M.~T. Anderson.
\newblock Convergence and rigidity of manifolds under {Ricci} curvature bounds.
\newblock {\em Invent. Math.}, 102:429--445, 1990.

\bibitem{AndersonCheeger1992}
M.~T. Anderson and J.~Cheeger.
\newblock {$C^\alpha$}-compactness for manifolds with {Ricci} curvature and
  injectivity radius bounded below.
\newblock {\em J. Differential Geom.}, 35(2):265--281, 1992.

\bibitem{Angenent1991}
S.~Angenent.
\newblock On the formation of singularities in the curve shortening flow.
\newblock {\em J. Differential Geom.}, 33(3):601--633, 1991.

\bibitem{AngenentVelazquez1995}
S.~B. Angenent and J.~J.~L. Vel{\'a}zquez.
\newblock Asymptotic shape of cusp singularities in curve shortening.
\newblock {\em Duke Math. J.}, 77(1):71--110, 1995.

\bibitem{BakerNguyenEnergy}
C.~Baker and H.~T. Nguyen.
\newblock An energy identity for sequences of conformal immersions.
\newblock Unpublished manuscript.

\bibitem{BamlerKleiner2024}
R.~H. Bamler and B.~Kleiner.
\newblock On the multiplicity one conjecture for mean curvature flows of
  surfaces.
\newblock \href{https://arxiv.org/abs/2312.02106v3}{arXiv:2312.02106v3} (first
  posted in 2023), 2024.

\bibitem{Brakke1978}
K.~A. Brakke.
\newblock {\em The motion of a surface by its mean curvature}, volume~20 of
  {\em Mathematical Notes}.
\newblock Princeton University Press, Princeton, NJ, 1978.
\newblock
  \href{https://doi.org/10.1515/9781400867431}{\nolinkurl{doi:10.1515/9781400867431}}.

\bibitem{BuzanoSharp2018}
R.~Buzano and B.~Sharp.
\newblock Qualitative and quantitative estimates for minimal hypersurfaces with
  bounded index and area.
\newblock {\em Trans. Amer. Math. Soc.}, 370(6):4373--4399, 2018.
\newblock
  \href{https://doi.org/10.1090/tran/7168}{\nolinkurl{doi:10.1090/tran/7168}}.

\bibitem{BuzanoYudowitz2023}
R.~Buzano and L.~Yudowitz.
\newblock Bubble-tree convergence and local diffeomorphism finiteness for
  gradient {Ricci} shrinkers.
\newblock {\em Mathematische Zeitschrift}, 304, 2023.
\newblock Paper No. 7, 32 pp.
  \href{https://doi.org/10.1007/s00209-023-03272-z}{\nolinkurl{doi:10.1007/s00209-023-03272-z}}.

\bibitem{ChenLi2014}
J.~Chen and Y.~Li.
\newblock Bubble tree of branched conformal immersions and applications to the
  {Willmore} functional.
\newblock {\em Amer. J. Math.}, 136(4):1107--1154, 2014.
\newblock
  \href{https://doi.org/10.1353/ajm.2014.0023}{\nolinkurl{doi:10.1353/ajm.2014.0023}}.
  Authors' preprint: \href{https://arxiv.org/abs/1112.1818}{arXiv:1112.1818}.

\bibitem{ChernOsserman1967}
S.-S. Chern and R.~Osserman.
\newblock Complete minimal surfaces in {Euclidean} $n$-space.
\newblock {\em Journal d'Analyse Math\'ematique}, 19:15--34, 1967.
\newblock
  \href{https://doi.org/10.1007/BF02788707}{\nolinkurl{doi:10.1007/BF02788707}}.

\bibitem{Helein2002}
F.~H{\'e}lein.
\newblock {\em Harmonic maps, conservation laws and moving frames}, volume 150
  of {\em Cambridge Tracts in Mathematics}.
\newblock Cambridge University Press, Cambridge, second edition, 2002.

\bibitem{Huber1958}
A.~Huber.
\newblock On subharmonic functions and differential geometry in the large.
\newblock {\em Comment. Math. Helv.}, 32:13--72, 1958.
\newblock
  \href{https://doi.org/10.1007/BF02564570}{\nolinkurl{doi:10.1007/BF02564570}}.

\bibitem{Huisken1990}
G.~Huisken.
\newblock Asymptotic behavior for singularities of the mean curvature flow.
\newblock {\em J. Differential Geom.}, 31(1):285--299, 1990.
\newblock
  \href{https://doi.org/10.4310/jdg/1214444099}{\nolinkurl{doi:10.4310/jdg/1214444099}}.

\bibitem{Ilmanen2026}
T.~Ilmanen.
\newblock Singularities of mean curvature flow of surfaces.
\newblock Manuscript written in 1993--1994.
  \href{https://arxiv.org/abs/2601.21133}{arXiv:2601.21133}, 2026.

\bibitem{JorgeMeeks1983}
L.~P. Jorge and W.~H. Meeks, III.
\newblock The topology of complete minimal surfaces of finite total {Gaussian}
  curvature.
\newblock {\em Topology}, 22(2):203--221, 1983.
\newblock
  \href{https://doi.org/10.1016/0040-9383(83)90032-0}{\nolinkurl{doi:10.1016/0040-9383(83)90032-0}}.

\bibitem{Kuwert2010}
E.~Kuwert and Y.~Li.
\newblock {$W^{2,2}$}-conformal immersions of a closed {R}iemann surface into
  {$\mathbb{R}^n$}.
\newblock {\em Comm. Anal. Geom.}, 20(2):313--340, 2012.
\newblock
  \href{https://doi.org/10.4310/CAG.2012.v20.n2.a4}{\nolinkurl{doi:10.4310/CAG.2012.v20.n2.a4}}.

\bibitem{Kuwert2012}
E.~Kuwert and R.~Sch\"{a}tzle.
\newblock Closed surfaces with bounds on their {W}illmore energy.
\newblock {\em Ann. Sc. Norm. Super. Pisa Cl. Sci. (5)}, 11(3):605--634, 2012.
\newblock
  \href{https://doi.org/10.2422/2036-2145.201010_004}{\nolinkurl{doi:10.2422/2036-2145.201010_004}}.

\bibitem{LambertLotaySchulze2021}
B.~Lambert, J.~D. Lotay, and F.~Schulze.
\newblock Ancient solutions in {Lagrangian} mean curvature flow.
\newblock {\em Ann. Sc. Norm. Super. Pisa Cl. Sci. (5)}, 22(3):1169--1205,
  2021.
\newblock \href{https://arxiv.org/abs/1901.05383}{arXiv:1901.05383}.

\bibitem{LiSzekelyhidi2024}
Y.~Li and G.~Sz{\'e}kelyhidi.
\newblock Singularity formations in {Lagrangian} mean curvature flow.
\newblock To appear in Geom. Topol. \href{https://arxiv.org/abs/2410.22172}
  {arXiv:2410.22172}, 2024.

\bibitem{LotaySchulzeSzekelyhidi2022}
J.~D. Lotay, F.~Schulze, and G.~Sz{\'e}kelyhidi.
\newblock Neck pinches along the {Lagrangian} mean curvature flow of surfaces.
\newblock \href{https://arxiv.org/abs/2208.11054} {arXiv:2208.11054}, 2022.

\bibitem{Muller1995}
S.~M{\"u}ller and V.~{\v{S}}ver{\'a}k.
\newblock On surfaces of finite total curvature.
\newblock {\em J. Differential Geom.}, 42(2):229--258, 1995.
\newblock
  \href{https://doi.org/10.4310/jdg/1214457233}{\nolinkurl{doi:10.4310/jdg/1214457233}}.

\bibitem{OShea1987}
D.~B. O'Shea.
\newblock The {B}ernstein--{O}sserman--{X}avier theorems.
\newblock {\em Ast\'erisque}, 154--155:95--113, 1987.

\bibitem{Riviere2014}
T.~Rivi{\`e}re.
\newblock Variational principles for immersed surfaces with {$L^2$}-bounded
  second fundamental form.
\newblock {\em J. Reine Angew. Math.}, 695:41--98, 2014.

\bibitem{SacksUhlenbeck1981}
J.~Sacks and K.~Uhlenbeck.
\newblock The existence of minimal immersions of $2$-spheres.
\newblock {\em Annals of Mathematics}, 113(1):1--24, 1981.
\newblock
  \href{https://doi.org/10.2307/1971131}{\nolinkurl{doi:10.2307/1971131}}.

\bibitem{SavasHalilajSmoczyk2019}
A.~Savas-Halilaj and K.~Smoczyk.
\newblock Lagrangian mean curvature flow of {Whitney} spheres.
\newblock {\em Geom. Topol.}, 23(2):1057--1084, 2019.

\bibitem{SSW2026}
C.~Scharrer, M.~Schlierf, and A.~West.
\newblock Bubble classification of immersions at the boundary of the moduli
  space with {$8 \pi$} {Willmore} energy.
\newblock \href{https://arxiv.org/abs/2604.05932v1}{arXiv:2604.05932v1}, 2026.

\bibitem{Schoen1983}
R.~M. Schoen.
\newblock Uniqueness, symmetry, and embeddedness of minimal surfaces.
\newblock {\em J. Differential Geom.}, 18(4):791--809, 1983.
\newblock
  \href{https://doi.org/10.4310/jdg/1214438183}{\nolinkurl{doi:10.4310/jdg/1214438183}}.

\bibitem{Simon1983}
L.~Simon.
\newblock {\em Lectures on geometric measure theory}, volume~3 of {\em
  Proceedings of the Centre for Mathematical Analysis, Australian National
  University}.
\newblock Australian National University Centre for Mathematical Analysis,
  Canberra, 1983.

\bibitem{Simon1993}
L.~Simon.
\newblock Existence of surfaces minimizing the {W}illmore functional.
\newblock {\em Comm. Anal. Geom.}, 1(2):281--326, 1993.
\newblock
  \href{https://doi.org/10.4310/CAG.1993.v1.n2.a4}{\nolinkurl{doi:10.4310/CAG.1993.v1.n2.a4}}.

\bibitem{StrykerSun2019}
D.~Stryker and A.~Sun.
\newblock Construction of high codimension ancient mean curvature flows, 2019.
\newblock arXiv:1908.02688.

\bibitem{SunZhou2021}
J.~Sun and J.~Zhou.
\newblock Compactness of surfaces in {$\mathbb{R}^n$} with small total
  curvature.
\newblock {\em J. Geom. Anal.}, 31(8):8238--8270, 2021.
\newblock
  \href{https://doi.org/10.1007/s12220-020-00583-z}{\nolinkurl{doi:10.1007/s12220-020-00583-z}}.
  Preprint: \href{https://arxiv.org/abs/1904.02590v1}{arXiv:1904.02590v1};
  numbered citations refer to this preprint.

\bibitem{Viana2021}
C.~Viana.
\newblock A note on the evolution of the {Whitney} sphere along mean curvature
  flow.
\newblock {\em J. Geom. Anal.}, 31:4240--4252, 2021.

\bibitem{White1987}
B.~White.
\newblock Complete surfaces of finite total curvature.
\newblock {\em J. Differential Geom.}, 26(2):315--326, 1987.

\bibitem{Wood2024}
A.~Wood.
\newblock Singularities of equivariant {Lagrangian} mean curvature flow.
\newblock {\em Comm. Anal. Geom.}, 32(7):1905--1952, 2024.
\newblock \href{https://arxiv.org/abs/1910.06122}{arXiv:1910.06122}.

\bibitem{Zhou2022}
C.~Zhou.
\newblock A new proof of {Huber}'s theorem on differential geometry in the
  large.
\newblock \href{https://arxiv.org/abs/2201.11348v3}{arXiv:2201.11348v3}, 2022.

\end{thebibliography}
\endgroup

\end{document}